\documentclass[11pt]{article}
\usepackage[margin=1in]{geometry}
\usepackage[T1]{fontenc}
\usepackage[utf8]{inputenc}
\usepackage{lmodern}
\usepackage{amsmath,amssymb,amsthm,mathtools}
\usepackage{microtype,booktabs,graphicx,tikz,xcolor}
\usepackage{needspace}
\usepackage[font=small,labelfont=bf,margin=8pt]{caption}
\definecolor{sea}{RGB}{31,78,158}
\definecolor{ink}{RGB}{55,65,81}
\definecolor{ochre}{RGB}{192,57,43}
\definecolor{gridtone}{RGB}{209,220,225}
\colorlet{pine}{sea}
\colorlet{clay}{ochre}
\colorlet{navy}{ink}
\colorlet{teal}{sea}
\usepackage[colorlinks=true,linkcolor=blue,citecolor=blue,urlcolor=blue,
 pdftitle={Redundancy in Exponential Sampling on Nonspectral Sets},
 pdfauthor={}]{hyperref}
\allowdisplaybreaks[2]
\newtheorem{thm}{Theorem}[section]
\newtheorem{prop}[thm]{Proposition}
\newtheorem{lem}[thm]{Lemma}
\newtheorem{cor}[thm]{Corollary}
\theoremstyle{definition}

\theoremstyle{remark}

\numberwithin{equation}{section}
\newcommand{\R}{\mathbb R}
\newcommand{\C}{\mathbb C}
\newcommand{\Z}{\mathbb Z}
\newcommand{\E}{\mathbb E}
\newcommand{\Q}{\mathbb Q}
\newcommand{\N}{\mathbb N}
\newcommand{\HH}{\mathcal H}
\newcommand{\U}{\mathcal U}

\newcommand{\V}{\mathcal V}
\newcommand{\W}{\mathcal W}
\newcommand{\LL}{\mathcal L}
\newcommand{\En}{\mathcal E}
\newcommand{\one}{\mathbf 1}
\newcommand{\dd}{\,\mathrm d}
\newcommand{\ii}{\mathrm i}
\newcommand{\ee}{\mathrm e}

\newcommand{\wt}{\mathrm w}
\newcommand{\un}{\mathrm u}
\newcommand{\mul}{\mathrm m}
\newcommand{\hs}{\mathrm{HS}}
\newcommand{\norm}[1]{\lVert#1\rVert}
\newcommand{\abs}[1]{\lvert#1\rvert}
\newcommand{\ip}[2]{\langle #1,#2\rangle}
\newcommand{\ft}{\widehat}
\newcommand{\tr}{\operatorname{tr}}
\newcommand{\supp}{\operatorname{supp}}
\newcommand{\rank}{\operatorname{rank}}
\newcommand{\ran}{\operatorname{ran}}
\newcommand{\dist}{\operatorname{dist}}
\newcommand{\cond}{\operatorname{cond}}
\newcommand{\LP}{\operatorname{LP}}
\newcommand{\full}{\mathrm{full}}
\newcommand{\Fou}{\mathrm{Fou}}

\newcommand{\Dc}{\mathcal D}
\newcommand{\D}{\Dc_S}
\newcommand{\Du}{\Dc^{\un}_S}
\newcommand{\Dm}{\Dc^{\mul}_S}
\newcommand{\Ds}{\Dc^{\star}_S}
\newcommand{\ri}{\mathfrak{r}}
\newcommand{\kb}{\mathfrak{k}}
\newcommand{\tp}{\mathfrak{t}}
\newcommand{\fbnd}{\mathfrak{f}}
\newcommand{\latt}{\mathfrak{l}}

\newtheorem{question}[thm]{Question}
\newcommand{\lead}[1]{\par\smallskip\noindent\emph{#1}\enspace}
\newcommand{\J}{\mathcal J}
\newcommand{\Hp}{\mathbb C_+}
\newcommand{\di}{\operatorname{dist}}
\newcommand{\st}{\omega_*}
\newcommand{\ks}{K_m}
\newcommand{\lloss}{\ell_N}

\newcommand{\HS}{\mathrm{HS}}
\newcommand{\titlePartOne}{The stability--redundancy trade-off in exponential sampling}
\newcommand{\titlePartTwo}{Degradation and recovery on two equal intervals}
\newcommand{\titlePartThree}{The geometry of sampling at positive redundancy}
\newcommand{\paperpart}[2]{\par\bigskip
\begin{center}{\fontsize{13.8}{18}\selectfont\bfseries #1\quad #2\par}\end{center}\smallskip}

\title{Redundancy in Exponential Sampling\\ on Nonspectral Sets}
\author{Xinpeng Huang}
\date{}
\begin{document}
\maketitle
\vspace{-2.5em}

\begin{abstract}
A spectral set admits isometric exponential sampling at critical density. On a nonspectral set, isometry requires positive redundancy. Frame sparsification allows the redundancy to be made arbitrarily small, but the available stability estimates deteriorate as the density approaches the critical value.

We describe the optimal trade-off by a curve linking the minimum density required for isometry to the optimal Riesz basis ratio at critical density. For each prescribed level of stability, we characterize the minimum weighted sampling density as the smallest density budget at which an optimized Gram volume reaches one. The volume varies continuously with the underlying set, uniformly in the budget, even when this threshold jumps.

Two intervals of equal length provide a classical test case. We determine both endpoint costs at every separation. Although these costs jump as the gap varies, the Gram volume at critical density reveals a continuous pattern of degradation and recovery. Full recovery occurs periodically, with losses of diminishing amplitude between successive recoveries.

Fuglede's conjecture asks whether isometric sampling at zero redundancy is equivalent to tiling by translations. What remains of this correspondence at positive redundancy? For two equal intervals we show that the excess density required for isometry is at least the packing excess and at most twice as large. Both constants are sharp. We compare five affine invariants from sampling, Fourier linear programming and packing, and formulate a quantitative Fuglede problem for convex bodies.
\end{abstract}



\section{Introduction}\label{sec:intro}
Move one of two equal intervals along the real line. At certain separations their union admits an orthonormal basis of exponentials. An arbitrarily small displacement destroys this property. What happens to sampling as we move from one such configuration to the next?

A measurable set $S\subset\R^d$ of finite positive measure is \emph{spectral} if $L^2(S)$ admits an orthonormal basis of normalized exponentials. Fuglede \cite{Fuglede} asked whether spectrality is equivalent to tiling by translations. For two intervals, \L aba \cite{Laba} proved the equivalence and classified the spectral sets. For the family
\begin{equation}\label{model}
 S_h=[0,1/2)\cup[1/2+h,1+h),\qquad h\ge0,
\end{equation}
her classification gives
\[
 S_h\text{ is spectral}\quad\Longleftrightarrow\quad
 S_h\text{ tiles }\R\quad\Longleftrightarrow\quad 2h\in\Z .
\]
Spectrality is periodic in $h$. The cost of losing orthogonality changes from one period to the next.

\subsection{Two costs of losing orthogonality}
For $f\in L^2(S)$ write $\ft f(\lambda)=\int_S f(\xi)\ee^{-2\pi\ii\lambda\cdot\xi}\dd\xi$. We seek a locally finite set of sites $\Lambda$ and positive weights $w_\lambda$ such that
\begin{equation}\label{introframe}
 \alpha\norm f_2^2\le\sum_{\lambda\in\Lambda}w_\lambda
 |\ft f(\lambda)|^2\le\beta\norm f_2^2,\qquad f\in L^2(S),\quad 0<\alpha\le\beta<\infty .
\end{equation}
An orthonormal basis preserves the norm exactly and uses only the critical density $|S|$. On a nonspectral set, what does it cost to retain each of these properties separately?

For \emph{isometric sampling} we require $\alpha=\beta$. A common rescaling of the weights then gives exact norm preservation. Write $\ri(S)$ for the infimum of the lower sampling densities in units of $|S|$. The excess $\ri(S)-1$ counts the extra samples per degree of freedom.

For \emph{sampling by a basis} we minimize $\beta/\alpha$ over all weighted exponential Riesz bases. Write $\kb(S)$ for this optimal ratio. The corresponding condition number is $\sqrt{\kb(S)}$. Either cost is infinite if its admissible class is empty.

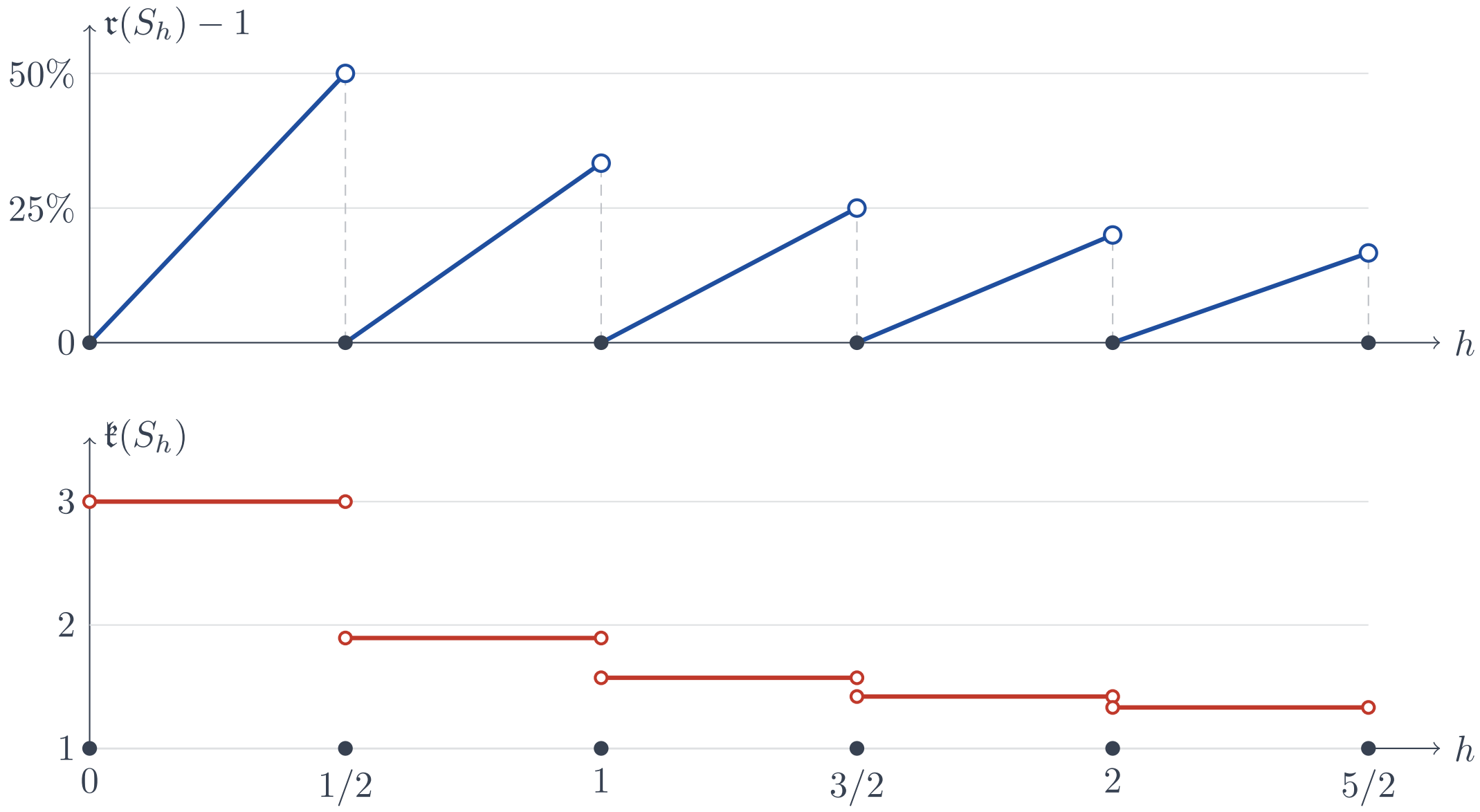
\begin{figure}[!ht]\centering
\begin{tikzpicture}[x=4.89cm,y=5.15cm,font=\small]
\foreach \y/\lab in {0/0,.25/{25\%},.5/{50\%}}{
 \draw[ink!16] (0,\y)--(2.5,\y);\node[left,ink] at (0,\y) {$\lab$};}
\draw[ink,->] (0,0)--(2.64,0) node[right] {$h$};
\draw[ink,->] (0,0)--(0,.59) node[right] {$\ri(S_h)-1$};
\foreach \k in {1,...,5}{
 \pgfmathsetmacro{\xx}{\k/2}\pgfmathsetmacro{\yy}{1/(\k+1)}
 \draw[ink!32,densely dashed] (\xx,0)--(\xx,\yy);
 \draw[pine,very thick] ({\xx-.5},0)--(\xx,\yy);
 \draw[pine,thick,fill=white] (\xx,\yy) circle[radius=2.25pt];}
\foreach \k in {0,...,5} \fill[ink] ({\k/2},0) circle[radius=2pt];
\begin{scope}[yshift=-3.88cm,y=1.18cm]
\draw[ink,->] (0,0)--(2.64,0) node[right] {$h$};
\draw[ink,->] (0,0)--(0,2.52) node[right] {$\kb(S_h)$};
\foreach \y/\lab in {0/1,1/2,2/3}{\draw[ink!16] (0,\y)--(2.5,\y);\node[left,ink] at (0,\y) {$\lab$};}
\foreach \k in {1,...,5}{
 \pgfmathsetmacro{\xx}{\k/2}\pgfmathsetmacro{\yy}{2*sin(180/(4*\k+2))/(1-sin(180/(4*\k+2)))}
 \draw[clay,very thick] ({\xx-.5},\yy)--(\xx,\yy);
 \foreach \a in {0,.5}\draw[clay,thick,fill=white] ({\xx-\a},\yy) circle[radius=1.6pt];}
\foreach \x/\lab in {0/0,.5/{1/2},1/1,1.5/{3/2},2/2,2.5/{5/2}}{
 \fill[ink] (\x,0) circle[radius=2pt];\node[below,ink] at (\x,-.055) {$\lab$};}
\end{scope}
\end{tikzpicture}
\caption{Moving the right band of $S_h$. The upper panel shows the percentage of extra samples required for isometry. The lower panel shows the least ratio of frame bounds at critical density. The filled dots mark the spectral sets in \L aba's classification. Open circles indicate one-sided limits. Allowing unequal positive weights leaves both optima unchanged (Theorem~\ref{bands}).}\label{fig:bands}
\end{figure}

Figure~\ref{fig:bands} follows these two costs as the second band moves to the right.

On the first stretch between spectral configurations,
\[
 \ri(S_h)-1=h,\qquad \kb(S_h)=3,\qquad 0<h<1/2.
\]
Opening even a tiny gap raises the best basis ratio from one to three. An equally small density excess $h$ restores isometry. As $h$ increases towards $1/2$, this excess rises to almost $50\%$ while the optimal basis ratio stays at three. At $h=1/2$ an orthonormal basis recovers both objectives at once.

\emph{Does the stability of exponential sampling really jump?} Neither panel shows how many samples we can save by allowing a little distortion, or how much stability we can gain with a few extra samples. For this we need to look between the two endpoints.

\clearpage
\subsection{The density curve}
For $\kappa\ge1$ let $\D(\kappa)$ be the infimum of the lower Beurling densities of sets $\Lambda$ satisfying \eqref{introframe} with $\beta/\alpha\le\kappa$ for some choice of positive weights. We call $\D$ the \emph{density curve}, or $\Dc$-curve. Its relative excess is $\D(\kappa)/|S|-1$. The two quantities in Figure~\ref{fig:bands} are given by
\begin{equation}\label{introends}
 \ri(S)-1=\frac{\D(1)}{|S|}-1,\qquad
 \kb(S)=\min\{\kappa\ge1:\D(\kappa)=|S|\}.
\end{equation}
The second identity uses the critical-density criterion of \cite{Huang}. We take $\min\varnothing=+\infty$ and write $\Du$ for the curve with a common weight at distinct sites.

Write $\Dc_h=\Dc_{S_h}$. At $h=1/4$ the graph of the excess is rectangular. Allowing any ratio below three saves no samples. The entire $25\%$ excess disappears at once when $\kappa$ reaches three. What becomes of this rectangle as the second band approaches the next spectral configuration?

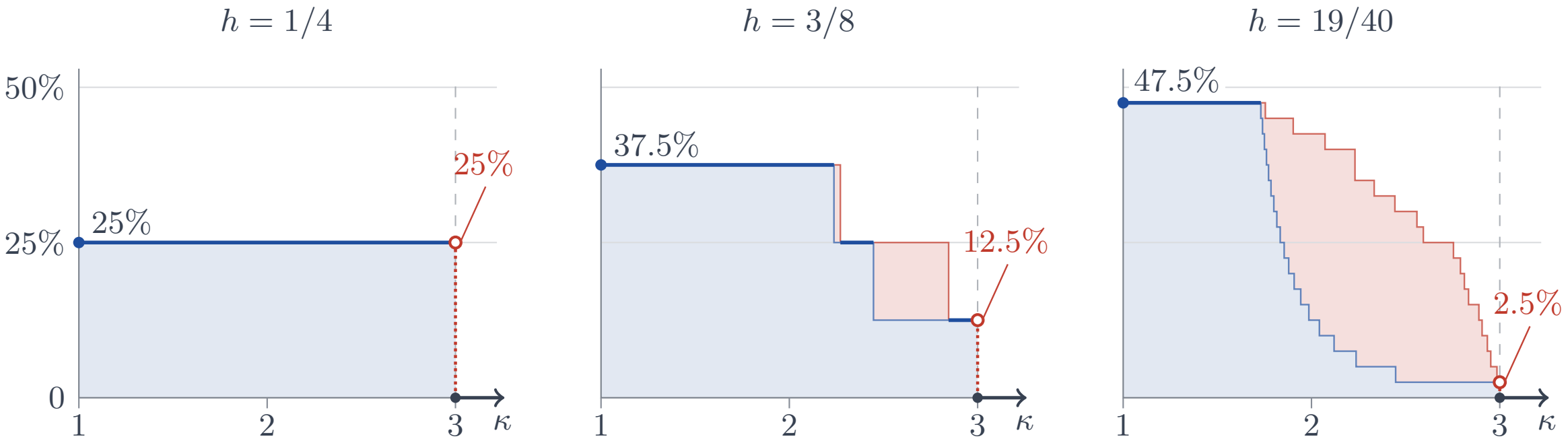
\begin{figure}[!ht]\centering
\begin{tikzpicture}[x=1.85cm,y=6.1cm,font=\footnotesize]
\foreach \y/\lab in {0/0,.25/{25\%},.5/{50\%}}
  \node[ink,left] at (0,\y) {$\lab$};

\begin{scope}[xshift=0cm]
\node[ink] at (1.05,.604) {$h=1/4$};
\fill[ochre!16] (0,0)--(0,0.25)--(2,0.25) --(2,0)--cycle;
\fill[sea!13] (0,0)--(0,0.25)--(2,0.25) --(2,0)--cycle;
\foreach \y in {0,.25,.5}{\draw[ink!18] (0,\y)--(2.22,\y);}
\draw[ink!40,dashed,thin] (2,0)--(2,.515);
\draw[ink!65,thin] (0,.53)--(0,0)--(2.21,0);
\foreach \x/\val in {0/1,1/2,2/3}{\draw[ink!60] (\x,0)--(\x,-.017) node[below,ink,inner sep=1.8pt] {$\val$};}
\node[ink,below,inner sep=1.8pt] at (2.25,-.017) {$\kappa$};
\draw[ochre!75,line width=.45pt] (0,0.25)--(2,0.25);
\draw[sea!70,line width=.45pt] (0,0.25)--(2,0.25);
\draw[sea,line width=1.05pt] (0,0.25)--(2,0.25);
\fill[sea] (0,0.25) circle (1.6pt);
\node[above right,ink,inner sep=2pt] at (.025,0.25) {$25\%$};
\draw[ochre,line width=.85pt,densely dotted] (2,0)--(2,0.25);
\draw[ink,line width=.95pt,->] (2,0)--(2.26,0);
\fill[ink] (2,0) circle(1.45pt);
\draw[ochre,fill=white,line width=.78pt] (2,0.25) circle(1.56pt);
\draw[ochre!95,line width=.45pt] (2.025,0.25)--(2.16,0.34);
\node[ochre,above,inner sep=1pt] at (2.15,0.35) {$25\%$};
\end{scope}

\begin{scope}[xshift=5.13cm]
\node[ink] at (1.05,.604) {$h=3/8$};
\fill[ochre!16] (0,0)--(0,0.375)--(1.237,0.375)--(1.271,0.375)--(1.271,0.25)--(1.447,0.25)--(1.846,0.25)--(1.846,0.125)--(2,0.125) --(2,0)--cycle;
\fill[sea!13] (0,0)--(0,0.375)--(1.237,0.375)--(1.237,0.25)--(1.271,0.25)--(1.447,0.25)--(1.447,0.125)--(1.846,0.125)--(2,0.125) --(2,0)--cycle;
\foreach \y in {0,.25,.5}{\draw[ink!18] (0,\y)--(2.22,\y);}
\draw[ink!40,dashed,thin] (2,0)--(2,.515);
\draw[ink!65,thin] (0,.53)--(0,0)--(2.21,0);
\foreach \x/\val in {0/1,1/2,2/3}{\draw[ink!60] (\x,0)--(\x,-.017) node[below,ink,inner sep=1.8pt] {$\val$};}
\node[ink,below,inner sep=1.8pt] at (2.25,-.017) {$\kappa$};
\draw[ochre!75,line width=.45pt] (0,0.375)--(1.237,0.375)--(1.271,0.375)--(1.271,0.25)--(1.447,0.25)--(1.846,0.25)--(1.846,0.125)--(2,0.125);
\draw[sea!70,line width=.45pt] (0,0.375)--(1.237,0.375)--(1.237,0.25)--(1.271,0.25)--(1.447,0.25)--(1.447,0.125)--(1.846,0.125)--(2,0.125);
\draw[sea,line width=1.05pt] (0,0.375)--(1.237,0.375);
\draw[sea,line width=1.05pt] (1.271,0.25)--(1.447,0.25);
\draw[sea,line width=1.05pt] (1.846,0.125)--(2,0.125);
\fill[sea] (0,0.375) circle (1.6pt);
\node[above right,ink,inner sep=2pt] at (.025,0.375) {$37.5\%$};
\draw[ochre,line width=.85pt,densely dotted] (2,0)--(2,0.125);
\draw[ink,line width=.95pt,->] (2,0)--(2.26,0);
\fill[ink] (2,0) circle(1.45pt);
\draw[ochre,fill=white,line width=.78pt] (2,0.125) circle(1.56pt);
\draw[ochre!95,line width=.45pt] (2.025,0.125)--(2.16,0.215);
\node[ochre,above,inner sep=1pt] at (2.15,0.225) {$12.5\%$};
\end{scope}

\begin{scope}[xshift=10.26cm]
\node[ink] at (1.05,.604) {$h=19/40$};
\fill[ochre!16] (0,0)--(0,0.475)--(0.731,0.475)--(0.74,0.475)--(0.75,0.475)--(0.755,0.475)--(0.755,0.45)--(0.761,0.45)--(0.772,0.45)--(0.785,0.45)--(0.8,0.45)--(0.816,0.45)--(0.834,0.45)--(0.855,0.45)--(0.879,0.45)--(0.903,0.45)--(0.903,0.425)--(0.908,0.425)--(0.943,0.425)--(0.986,0.425)--(1.042,0.425)--(1.072,0.425)--(1.072,0.4)--(1.12,0.4)--(1.231,0.4)--(1.231,0.35)--(1.237,0.35)--(1.333,0.35)--(1.333,0.325)--(1.443,0.325)--(1.443,0.3)--(1.447,0.3)--(1.56,0.3)--(1.56,0.275)--(1.594,0.275)--(1.594,0.25)--(1.754,0.25)--(1.754,0.225)--(1.791,0.225)--(1.791,0.2)--(1.812,0.2)--(1.812,0.175)--(1.834,0.175)--(1.834,0.15)--(1.889,0.15)--(1.889,0.125)--(1.906,0.125)--(1.906,0.1)--(1.934,0.1)--(1.934,0.075)--(1.952,0.075)--(1.952,0.05)--(1.985,0.05)--(1.985,0.025)--(2,0.025) --(2,0)--cycle;
\fill[sea!13] (0,0)--(0,0.475)--(0.731,0.475)--(0.731,0.45)--(0.74,0.45)--(0.74,0.425)--(0.75,0.425)--(0.75,0.4)--(0.755,0.4)--(0.761,0.4)--(0.761,0.375)--(0.772,0.375)--(0.772,0.35)--(0.785,0.35)--(0.785,0.325)--(0.8,0.325)--(0.8,0.3)--(0.816,0.3)--(0.816,0.275)--(0.834,0.275)--(0.834,0.25)--(0.855,0.25)--(0.855,0.225)--(0.879,0.225)--(0.879,0.2)--(0.903,0.2)--(0.908,0.2)--(0.908,0.175)--(0.943,0.175)--(0.943,0.15)--(0.986,0.15)--(0.986,0.125)--(1.042,0.125)--(1.042,0.1)--(1.072,0.1)--(1.12,0.1)--(1.12,0.075)--(1.231,0.075)--(1.237,0.075)--(1.237,0.05)--(1.333,0.05)--(1.443,0.05)--(1.447,0.05)--(1.447,0.025)--(1.56,0.025)--(1.594,0.025)--(1.754,0.025)--(1.791,0.025)--(1.812,0.025)--(1.834,0.025)--(1.889,0.025)--(1.906,0.025)--(1.934,0.025)--(1.952,0.025)--(1.985,0.025)--(2,0.025) --(2,0)--cycle;
\foreach \y in {0,.25,.5}{\draw[ink!18] (0,\y)--(2.22,\y);}
\draw[ink!40,dashed,thin] (2,0)--(2,.515);
\draw[ink!65,thin] (0,.53)--(0,0)--(2.21,0);
\foreach \x/\val in {0/1,1/2,2/3}{\draw[ink!60] (\x,0)--(\x,-.017) node[below,ink,inner sep=1.8pt] {$\val$};}
\node[ink,below,inner sep=1.8pt] at (2.25,-.017) {$\kappa$};
\draw[ochre!75,line width=.45pt] (0,0.475)--(0.731,0.475)--(0.74,0.475)--(0.75,0.475)--(0.755,0.475)--(0.755,0.45)--(0.761,0.45)--(0.772,0.45)--(0.785,0.45)--(0.8,0.45)--(0.816,0.45)--(0.834,0.45)--(0.855,0.45)--(0.879,0.45)--(0.903,0.45)--(0.903,0.425)--(0.908,0.425)--(0.943,0.425)--(0.986,0.425)--(1.042,0.425)--(1.072,0.425)--(1.072,0.4)--(1.12,0.4)--(1.231,0.4)--(1.231,0.35)--(1.237,0.35)--(1.333,0.35)--(1.333,0.325)--(1.443,0.325)--(1.443,0.3)--(1.447,0.3)--(1.56,0.3)--(1.56,0.275)--(1.594,0.275)--(1.594,0.25)--(1.754,0.25)--(1.754,0.225)--(1.791,0.225)--(1.791,0.2)--(1.812,0.2)--(1.812,0.175)--(1.834,0.175)--(1.834,0.15)--(1.889,0.15)--(1.889,0.125)--(1.906,0.125)--(1.906,0.1)--(1.934,0.1)--(1.934,0.075)--(1.952,0.075)--(1.952,0.05)--(1.985,0.05)--(1.985,0.025)--(2,0.025);
\draw[sea!70,line width=.45pt] (0,0.475)--(0.731,0.475)--(0.731,0.45)--(0.74,0.45)--(0.74,0.425)--(0.75,0.425)--(0.75,0.4)--(0.755,0.4)--(0.761,0.4)--(0.761,0.375)--(0.772,0.375)--(0.772,0.35)--(0.785,0.35)--(0.785,0.325)--(0.8,0.325)--(0.8,0.3)--(0.816,0.3)--(0.816,0.275)--(0.834,0.275)--(0.834,0.25)--(0.855,0.25)--(0.855,0.225)--(0.879,0.225)--(0.879,0.2)--(0.903,0.2)--(0.908,0.2)--(0.908,0.175)--(0.943,0.175)--(0.943,0.15)--(0.986,0.15)--(0.986,0.125)--(1.042,0.125)--(1.042,0.1)--(1.072,0.1)--(1.12,0.1)--(1.12,0.075)--(1.231,0.075)--(1.237,0.075)--(1.237,0.05)--(1.333,0.05)--(1.443,0.05)--(1.447,0.05)--(1.447,0.025)--(1.56,0.025)--(1.594,0.025)--(1.754,0.025)--(1.791,0.025)--(1.812,0.025)--(1.834,0.025)--(1.889,0.025)--(1.906,0.025)--(1.934,0.025)--(1.952,0.025)--(1.985,0.025)--(2,0.025);
\draw[sea,line width=1.05pt] (0,0.475)--(0.731,0.475);
\draw[sea,line width=1.05pt] (1.985,0.025)--(2,0.025);
\fill[sea] (0,0.475) circle (1.6pt);
\node[above right,ink,fill=white,inner sep=1.3pt] at (.028,0.483) {$47.5\%$};
\draw[ochre,line width=.85pt,densely dotted] (2,0)--(2,0.025);
\draw[ink,line width=.95pt,->] (2,0)--(2.26,0);
\fill[ink] (2,0) circle(1.45pt);
\draw[ochre,fill=white,line width=.78pt] (2,0.025) circle(1.56pt);
\draw[ochre!95,line width=.45pt] (2.025,0.025)--(2.16,0.115);
\node[ochre,above,inner sep=1pt] at (2.15,0.125) {$2.5\%$};
\end{scope}
\end{tikzpicture}
\caption{The collapse of the rectangular profile as $h\uparrow1/2$. Each panel shows $\Dc_h(\kappa)-1$ on the same scale. Thick blue segments give exact values. Elsewhere the curve lies in the shaded red band between certified bounds (Section~\ref{sec:profiles}). Red labels give the size of the last jump.}\label{fig:collapse}
\end{figure}

All three curves first reach density one at $\kappa=3$. At isometry the rightmost example is the most expensive. Just before the final jump, the order reverses.
\[
\renewcommand{\arraystretch}{1.14}
\begin{array}{r@{\qquad}c@{\ \ }c@{\ \ }c@{\ \ }c@{\ \ }c}
  & h=1/4 && h=3/8 && h=19/40\\[2pt]
 \kappa=1    &25\% & < &37.5\% & < &47.5\% \\
 \kappa=2.99 &25\% & > &12.5\% & > &2.5\%
\end{array}
\]
Per $40$ degrees of freedom, the rightmost example needs $19$ extra samples at isometry and only one at $\kappa=2.99$. The leftmost example still needs all ten. Neither panel of Figure~\ref{fig:bands} reveals this recovery.

Two quantities describe the collapse of the rectangle. Put
\[
 \tau(h)=\inf\{\kappa\ge1:\Dc_h(\kappa)<1+h\},\qquad
 J_h=\Dc_h(3^-)-1 .
\]
As $u=1/2-h$ tends to zero, the width of the initial plateau shrinks logarithmically \cite[Section~5.6]{Huang} and the height of the final jump vanishes linearly (Theorem~\ref{last}),
\begin{equation}\label{introdrop}
 \tau(h)-1\sim\frac{\pi}{\log(1/(2u))},\qquad
 J_h\sim u,\qquad u\downarrow0 .
\end{equation}
Thus any fixed $\kappa>1$ eventually saves some samples. \emph{Can we see the recovery while keeping both the density and the permitted ratio fixed at one?}

\clearpage
\subsection{A continuous quantity behind the jumps}
At $h=1/2$ the frequencies $2\Z+\{0,1/2\}$ give an orthonormal basis. Keep the frequencies fixed and move the second band back by $0<u\le1/4$. Fold $S_{1/2-u}$ modulo $1/2$. The two points above $x\in[0,1/2)$ are
\[
 \begin{cases}
 x,\ x+1, & 0\le x<1/2-u,\\
 x,\ x+1/2, & 1/2-u\le x<1/2 .
 \end{cases}
\]
On a pair at distance $d$, the two sampling rows are $(1,1)$ and $(1,\ee^{-\pi\ii d})$ up to phases. They remain orthogonal for $d=1$. For $d=1/2$ their normalized inner product has modulus $1/\sqrt{2}$, however small $u$ is.

The frame bounds must account for the exceptional pairs even as their fraction $2u$ tends to zero. To measure the effect of that fraction, we average the logarithms of the regularized Gram eigenvalues.

Let $|S|=1$. In a window of volume $N$, take at most $\lfloor rN\rfloor$ sites of total weight $N$ and form their weighted Gram matrix $G$. For $\rho>0$ the ordinary Gram volume $\V_S(\rho,r)$ is the limiting optimum of
\[
 \left(\frac{\det(I+\rho G)}{(1+\rho)^N}\right)^{1/(2N)} .
\]
The denominator corresponds to $N$ unit eigenvalues. To test a prescribed ratio $\kappa$, multiply the eigenvalues by positive factors whose largest-to-smallest ratio is at most $\kappa$, preserving the trace. The resulting optimized volume is $\W_S(\rho,r,\kappa)$, with $\W_S(\rho,r,1)=\V_S(\rho,r)$.

\begin{thm}[Gram volume and the density curve]\label{overview}
Let $S,S'\subset\R^d$ have measure one. For every $\rho>0$ and $\kappa\ge1$,
\begin{equation}\label{firstzero}
 \D(\kappa)=\LP_{\full}(S,\kappa)
 =\min\{r\ge1:\W_S(\rho,r,\kappa)=1\}.
\end{equation}
The logarithmic volume is Lipschitz continuous in symmetric difference, uniformly in the budget,
\begin{equation}\label{intromod}
 \sup_{r\ge1}\big|\log\W_S(\rho,r,\kappa)-\log\W_{S'}(\rho,r,\kappa)\big|
 \le\tfrac14\rho\kappa\,|S\triangle S'|.
\end{equation}
\end{thm}

The stationary linear program in \eqref{firstzero} is from \cite{Huang}. Theorem~\ref{main} identifies its value with the first budget at which the volume reaches one. Theorem~\ref{cont} controls the volume even when this first budget jumps. For the two bands, Theorem~\ref{angularloss} gives
\[
 1-\W_{S_{1/2-u}}(\rho,1,\kappa)\asymp_\rho u\,[3-\kappa]_+^2,
 \qquad 0<u\le1/4 .
\]
In particular, as $h\uparrow1/2$,
\[
 \V_{S_h}(\rho,1)\longrightarrow1,\qquad
 \min\{r\ge1:\V_{S_h}(\rho,r)=1\}=1+h\longrightarrow\tfrac32 .
\]
The volume at critical density recovers while the cost of exact isometry is still rising.

What if we allow a small loss of volume? Fix $\eta>0$ and let $d_S(\rho,\eta;\kappa)$ be the infimum of the budgets for which $-2\log\W_S(\rho,r,\kappa)\le\eta$. Theorem~\ref{uniformtol} gives
\[
 \sup_{\kappa\ge1}|d_S(\rho,\eta;\kappa)-d_{S'}(\rho,\eta;\kappa)|
 \le C_{\rho,\eta}|S\triangle S'|^{1/3}.
\]
Thus at any fixed positive tolerance the entire curve varies continuously. At $\kappa=1$, letting $h\uparrow1/2$ and $\eta\downarrow0$ gives either $1$ or $3/2$, depending on which limit we take first (Corollary~\ref{orderlimits}).

\clearpage
\subsection{Fuglede's conjecture and positive redundancy}\label{sec:positive}
Full recovery occurs at the zeros in the upper panel of Figure~\ref{fig:bands}. By \L aba's theorem \cite{Laba}, these are precisely the separations at which the intervals tile the line. \emph{Does the height of the graph between consecutive zeros also have a geometric meaning?}

Let $\Delta_T(S)$ be the largest fraction of space that can be packed by translates of $S$, understood as a supremum. Write $\tp(S)=1/\Delta_T(S)$. A packing of density $\delta$ leaves $\delta^{-1}-1$ units of space unused per unit of occupied volume. Thus $\tp(S)-1$ is a geometric counterpart to the extra samples per degree of freedom measured by $\ri(S)-1$.

For two equal intervals the excesses agree on the first open segment of Figure~\ref{fig:bands},
\[
 \ri(S_h)-1=\tp(S_h)-1=h,\qquad 0<h<1/2 .
\]
On each subsequent open segment the sampling excess is a larger, constant multiple of the packing excess. Proposition~\ref{packbands} gives the sharp comparison
\[
 \tp(S_h)-1\ \le\ \ri(S_h)-1\ <\ 2\big(\tp(S_h)-1\big),
 \qquad 2h\notin\Z .
\]
The lower constant is attained, and the upper constant is approached as the separation grows.

A lattice packing gives a direct connection with sampling. If the translates of $S$ by a lattice pack, then $S$ embeds almost everywhere in the corresponding torus. Restricting its Fourier basis to $S$ gives an isometric sampler. The excess of this sampler equals the unused volume per unit of packed volume. When the translates tile, the construction gives an orthonormal basis, as in Fuglede's lattice theorem \cite{Fuglede}.

For convex bodies $K$, Lev and Matolcsi \cite{LM} proved Fuglede's conjecture in every dimension. In view of \eqref{corner}, their theorem gives
\[
 \ri(K)-1=0\quad\Longleftrightarrow\quad K\text{ is spectral}
 \quad\Longleftrightarrow\quad K\text{ tiles by translations}
 \quad\Longleftrightarrow\quad \tp(K)-1=0 .
\]
In fixed dimension the two excesses also tend to zero together (Proposition~\ref{tilestability}). \emph{Do they vanish at comparable rates?} This leads to a quantitative Fuglede problem. Do there exist $0<c_d\le C_d<\infty$ such that every convex body $K\subset\R^d$ satisfies
\[
 c_d\big(\tp(K)-1\big)\le \ri(K)-1\le C_d\big(\tp(K)-1\big)\,?
\]

Without convexity even the zero sets can differ. In dimension five Tao \cite{Tao} constructed a spectral set that does not tile, and Kolountzakis and Matolcsi \cite{KM} constructed a tile that is not spectral. Zhang \cite{Zhang} obtained both kinds of examples in the plane. In Section~\ref{sec:nonconvex} we use these examples to obtain both strict orderings with both excesses positive.

A different limitation already appears on the line. Move a gap of fixed length inside an interval, changing the two band lengths from equal to a ratio of one to two. For sufficiently short gaps the optimal packing density and the cost of isometry stay the same, while the optimal Riesz ratio changes from three to four (Section~\ref{sec:unequal}). The isometric and packing costs alone therefore cannot tell us how much distortion is needed at critical density.

\clearpage

\subsection{Background and motivation}\label{sec:earlier}

\lead{Sampling near critical density.}
By Landau's density theorem \cite{Landau}, a separated sampling set must have lower density at least $|S|$. What stability can we guarantee if we allow just $\varepsilon|S|$ extra samples per unit volume? Strengthening the sparsification theorem of Batson, Spielman and Srivastava \cite{BSS}, Bownik and van Velthoven \cite{BV} constructed unweighted exponential frames of density at most $(1+\varepsilon)|S|$ for every compact spectrum $S$ and every $\varepsilon>0$. The normalized bounds $\alpha/|S|$ and $\beta/|S|$ depend only on $\varepsilon$. Their estimate for $\beta/\alpha$ blows up as $\varepsilon\downarrow0$.

\emph{How much of this deterioration is unavoidable for a given spectrum?} The density curve reverses the roles of density and stability. We prescribe a bound on $\beta/\alpha$ and ask how close the sampling density can come to $|S|$.

\lead{The optimal Riesz ratio of a set.}
For two equal intervals, an exponential Riesz basis exists at every separation, even though an orthonormal one is possible only at the gaps identified by \L aba \cite{Laba}. The construction for equal lengths goes back to Kohlenberg \cite{Kohlenberg}. Seip \cite{Seip} treated two intervals of arbitrary lengths, and Kozma and Nitzan \cite{KN} proved existence for every finite union of intervals.

For general sets even the existence question is difficult. Kozma, Nitzan and Olevskii \cite{KNO} constructed a bounded set on the line with no exponential Riesz basis. More recently, Wan \cite{Wan} and Ortega-Cerd\`a \cite{OC} independently settled the long-standing problem for the disk by proving nonexistence. Both also proved nonexistence for planar triangles.

By the critical-density criterion of \cite[Theorem~1.1]{Huang}, an exponential Riesz basis exists precisely when the density curve reaches $|S|$ at a finite value of $\kappa$. The first such value is the optimal Riesz ratio $\kb(S)$. In the absence of a basis,
\[
  \D(\kappa)>|S|\quad(1\le\kappa<\infty),\qquad
  \D(\kappa)\downarrow |S|\quad\text{as }\kappa\to\infty .
\]
In this case the loss of stability is unavoidable. Along any sequence of exponential frames whose densities tend to $|S|$, the ratio $\beta/\alpha$ must diverge.

\lead{From the density curve to Gram volume.}
Inspired by the use of linear programming in sphere packing and cubature, we introduced the density curve in \cite{Huang} and characterized it by a linear program over stationary sampling configurations. We also developed relaxations for estimating the curve on specific spectra. For two equal intervals we obtained uniform Riesz bounds at every separation, the optimal ratio for $0<h<1/2$ and the entire curve for $0<h\le1/4$ \cite[Theorem~1.2]{Huang}.

These calculations brought out two distinct discontinuities. At a fixed short gap, the density drops to one as the permitted ratio reaches three. When we vary the gap itself, even the optimal ratio at critical density can jump. The second observation prompted the present work. What changes continuously as the spectrum moves?

The Gram volume measures the loss at a fixed budget, including budgets below the sampling threshold. Part~I shows how to recover the threshold from this continuous quantity. In Part~II an angular estimate describes the loss between successive spectral configurations. It gives the optimal ratio at every separation and, together with a construction using one additional phase, the asymptotic size of the final jump in \eqref{introdrop}.

\newpage
\lead{The isometric endpoint and Fuglede's conjecture.}
At $\kappa=1$ the linear program leads back to geometry. Spectrality means that isometric exponential sampling is possible at critical density. Thus the normalized left endpoint
\[
 \ri(S)=\frac{\D(1)}{|S|}=\frac{\LP_{\full}(S,1)}{|S|}
\]
extends this qualitative property to a numerical measure of the cost of isometry on nonspectral sets. On the packing side, $\tp$ plays the corresponding role for translational tiling.

The two costs share a lower bound. At isometry the Fourier relaxation of the full linear program recovers the Delsarte bound for translative packing \cite[Proposition~3.4]{Huang}. Write $\fbnd$ for this normalized Fourier bound. The lattice construction in Section~\ref{sec:positive} gives an upper bound for both costs, the reciprocal $\latt$ of the optimal lattice packing density. Including the equal-weight sampling cost $\ri^{\un}$ gives the following comparison of five affine invariants (Theorem~\ref{five}).
\[
  1\le\fbnd\le\ri^{\wt}\le\ri^{\un}\le\latt,
  \qquad
  1\le\fbnd\le\tp\le\latt,
  \qquad \ri^{\wt}=\ri .
\]

A key step in the convex Fuglede theorem of Lev and Matolcsi \cite{LM} is that a bounded spectral set weakly tiles its complement. Kolountzakis, Lev and Matolcsi \cite[Theorem~6.4]{KLM} subsequently used weak tiling to show that the Delsarte constant of $\operatorname{int}(K-K)$ equals $|K|$ precisely when the convex body $K$ tiles by translations. Together with the Venkov--McMullen theorem \cite{McMullen,Venkov}, these results imply that all five invariants attain their minimum of one on exactly the same convex bodies.

\emph{How much of this correspondence survives beyond the common minimum?} Part~III compares the five costs on convex and nonconvex sets. For convex bodies, all five have the same minimizing sequences in fixed dimension. For nonconvex sets, allowing unequal weights can reduce the isometric density by an arbitrarily large factor. The results and the remaining questions are collected in Tables~\ref{tab:control} and~\ref{tab:examples}.

\par\medskip
\begingroup
\small
\newcommand{\guidepart}[1]{\noalign{\smallskip}\multicolumn{3}{@{}l}{\bfseries#1}\\[1pt]}
\newcommand{\guideline}[2]{\ref{#1}&\hyperref[#1]{#2}&\pageref{#1}\\}
\begin{center}
\begin{tabular*}{\linewidth}{@{}r@{\hspace{.9em}}l@{\extracolsep{\fill}}r@{}}
\toprule
\guidepart{Part I\quad \titlePartOne}
\guideline{sec:sampling}{Sampling density and the two endpoints}
\guideline{sec:volume}{Finite Gram matrices and the sampling threshold}
\guideline{sec:loss}{Ordinary Gram volume and pair energy}
\guideline{sec:continuity}{Continuity under spectral perturbations}
\guidepart{Part II\quad \titlePartTwo}
\guideline{sec:bands}{Folding and the two optimal sampling costs}
\guideline{sec:isoall}{Isometry at every separation}
\guideline{sec:angles}{Angular transport and the loss of Gram volume}
\guideline{sec:recovery}{Exact plateaux and recovery near alignment}
\guideline{sec:inverse}{Sampling and packing on two intervals}
\guidepart{Part III\quad \titlePartThree}
\guideline{sec:five}{Five affine invariants and the density curve}
\guideline{sec:strict}{Strict inequalities and the role of weights}
\guideline{sec:convex}{Convexity, symmetry and affine extrema}
\guideline{sec:fuglede}{A quantitative Fuglede problem}
\bottomrule
\end{tabular*}
\end{center}
\endgroup

\clearpage
\paperpart{Part I}{\titlePartOne}

\section{Sampling density and the two endpoints}\label{sec:sampling}

\subsection{Sampling at a prescribed stability}

Let $S\subset\R^d$ be measurable with $0<|S|<\infty$. The sample at $x$ is the Fourier coefficient of the signal spectrum $f\in L^2(S)$ against an exponential. We write
\[
 e_x(\xi)=\ee^{2\pi\ii x\cdot\xi},\qquad
 \ft f(x)=\ip{f}{e_x}_{L^2(S)}
 =\int_S f(\xi)\ee^{-2\pi\ii x\cdot\xi}\dd\xi .
\]
All functions on $S$ are extended by zero. Sampling $\ft f$ at a locally finite set of distinct sites $\Lambda$, with positive weights $w_\lambda$, gives the inequalities
\begin{equation}\label{frame}
 \alpha\norm f_2^2\le Q_\sigma(f):=\int|\ft f|^2\dd\sigma
 \le \beta\norm f_2^2,\qquad
 \sigma=\sum_{\lambda\in\Lambda}w_\lambda\delta_\lambda,\qquad f\in L^2(S).
\end{equation}
Throughout, $0<\alpha\le \beta<\infty$. We bound the ratio $\beta/\alpha$ by a prescribed $\kappa\ge1$. For optimal frame bounds the condition number of the analysis map onto its range is $\sqrt{\beta/\alpha}$. Sampling is \emph{isometric} if, after a common rescaling of the weights, $\alpha=\beta=1$.
For a counting measure $\eta$ write
\[
 D^-(\eta)=\liminf_{L\to\infty}\inf_{x\in\R^d}
 L^{-d}\eta(x+[0,L)^d).
\]
Write $D^-(\Lambda)$ for the count with one occurrence of each site.
The \emph{density curve}, or $\Dc$-curve, is
\begin{equation}\label{dcurve}
 \D(\kappa)=\inf\{D^-(\Lambda):\eqref{frame}\text{ holds with } \beta/\alpha\le\kappa\},
 \qquad 1\le\kappa<\infty.
\end{equation}
The family $(\sqrt{w_\lambda}e_\lambda)_{\lambda\in\Lambda}$ satisfying \eqref{frame} is a Riesz basis precisely when its weighted analysis map is onto $\ell^2(\Lambda)$. The common-weight version $\Du$ requires $w_\lambda=c>0$. Rescaling makes this equivalent to unit weights. We allow the value $+\infty$ for an empty class.

In the terminology of Dutkay, Han and Weber \cite{DHW}, $\sigma$ is an atomic frame measure for Lebesgue measure restricted to $S$. In \eqref{dcurve} each site counts once, whatever its mass.

The natural unit of density is $|S|$, the critical density in Landau's theorem \cite{Landau}. For an invertible linear map $L$, the change of variables $S\mapsto LS+b$ sends the sites to $L^{-\mathsf T}\Lambda$ and divides the weights by $|\det L|$. Lower density is multiplied by $|\det L|$. Indeed, one may tile large cubes by smaller parallelepipeds and conversely, losing a vanishing proportion of volume. Thus $\D(\kappa)/|S|$ and $\Du(\kappa)/|S|$ are affine invariants.

There are two natural costs. With $V=|S|$, set
\begin{equation}\label{endpoints}
 \ri(S)=\frac{\D(1)}{V},\qquad
 \kb(S)=\inf\{\kappa\ge1:\D(\kappa)=V\}.
\end{equation}
Use $\ri^{\un}$ and $\kb^{\un}$ for the corresponding equal-weight quantities, and write $\ri^{\wt}=\ri$ and $\kb^{\wt}=\kb$ when both weight classes appear. We use $\kappa$ for the prescribed ratio and $\kb(S)$ for the optimum at critical density. Theorem~\ref{main} gives attainment whenever this optimum is finite.

In finite abelian groups, Ferguson, Mayeli and Sothanaphan \cite{FMS} measure departure from spectrality by minimizing the squared condition number of an exponential basis. The corresponding quantity here is $\kb^{\un}(S)$.

\subsection{Critical density and stationarity}
We recall the input from \cite[Theorem 1.1 and Proposition 2.2]{Huang}. Use a locally finite counting measure $\eta$ to record sites and a positive measure $\sigma$ supported on them to record the sampling weights. A law on these pairs is stationary if it is invariant under simultaneous translations. Its counting intensity is $\E\eta([0,1)^d)$. Normalize the frame inequality to bounds $1/\kappa,1$. The full linear program minimizes the counting intensity among stationary laws satisfying these inequalities almost surely. Equivalently one imposes zero expected nonnegative violation on a countable dense test family. The constraints are linear in the law.

The result we use is
\begin{equation}\label{lp}
 \LP_{\full}(S,\kappa)=\D(\kappa)\ge V,\qquad
 \D(\kappa)=V\ \Longleftrightarrow\
 \begin{matrix}\text{a weighted exponential Riesz basis exists}\\
                \text{with ratio at most }\kappa.\end{matrix}
\end{equation}
Every finite optimum is attained, and every minimizing law of intensity $V$ yields such a basis almost surely. For a fixed separated, unweighted exponential frame, Enstad and van Velthoven \cite[Theorem~1.1]{EV} characterize critical lower density by the existence of a weak limit of translates giving a Riesz basis. In \eqref{lp} the frame itself may vary along a minimizing sequence. The stationary formulation retains the prescribed ratio and allows positive weights.

For a Riesz basis the synthesis bounds $\alpha,\beta$ tested on single coefficients give $\alpha\le Vw_\lambda\le \beta$. Removing the weights therefore preserves the basis property with ratio at most $(\beta/\alpha)^2$. In particular
\begin{equation}\label{basiscomparison}
 \kb(S)\le\kb^{\un}(S)\le\kb(S)^2 .
\end{equation}
For the upper estimate use the density of a Riesz basis, recalled after Lemma~\ref{leak}. The exact interpretation of the equal-weight infimum follows from Proposition~\ref{detect}.

A Parseval Riesz basis is orthonormal. Consequently, by \eqref{lp} and the right continuity of the weighted curve,
\begin{equation}\label{corner}
 \ri(S)=1 \iff S\text{ is spectral}\iff\kb(S)=1.
\end{equation}
In this case both density curves are identically $V$. On a nonspectral set the two endpoints can behave very differently. We may have $1<\ri<\infty$ with either finite or infinite optimal basis ratio.

\subsection{The cost of requiring equal weights}
From now on in Part~I we take $V=1$, unless otherwise indicated. Write $v_x=e_x|_S$ and $k(x)=|\ft{\one_S}(x)|^2$, so that $\norm{v_x}=1$ and $\int k=1$. Let $\Dm$ denote the common-weight curve for locally finite lists allowing repetitions and counting each occurrence. We have $\D\le\Dm\le\Du$. A finite bound for the first curve gives one for the third after a change in the permitted distortion.

Nitzan, Olevskii and Ulanovskii \cite{NOU} used the solution of the Kadison--Singer problem \cite{MSS} to obtain exponential frames on sets of finite measure in $\R$, including unbounded sets. Here we need to keep track of both the density and the ratio of bounds when we remove the weights.

\begin{prop}\label{comparison}
There is an absolute $C$ such that
\begin{align}
 \Du(C\kappa^2)&\le\D(\kappa)\le\Du(\kappa) &&(\kappa\ge1),\label{subset}\\
 \D(\kappa)&\le\left(\frac{\sqrt\kappa+1}{\sqrt\kappa-1}\right)^2,\qquad
 \Du(\kappa)\le C\left(\frac{\kappa+1}{\kappa-1}\right)^2 &&(\kappa>1).
 \label{upper}
\end{align}
In the left inequality of \eqref{subset} the equal-weight sites may be chosen from the original frame.
\end{prop}
\begin{proof}
For a weighted frame with frame operator $I/\kappa\le H\le I$ put $u_\lambda=H^{-1/2}v_\lambda$. The operators $u_\lambda u_\lambda^*$ have trace at most $\kappa$ and weighted sum $I$. Bownik's discretization theorem \cite[Theorem 7.1]{Bownik} at tolerance $1/2$ gives integer multiplicities $m_\lambda\ge0$ and $0<a\le C_0\kappa$ such that, after conjugation by $H^{1/2}$,
\[
 \frac a{2\kappa}I\le K=\sum m_\lambda v_\lambda v_\lambda^*\le\frac{3a}2I.
\]
Since $\norm{v_\lambda}=1$, every multiplicity is at most $3a/2$. Keeping one copy at each selected site gives
\[
 (3\kappa)^{-1}I\le 2K/(3a)
 \le\sum_{m_\lambda>0}v_\lambda v_\lambda^*\le K .
\]
The ratio is at most $9a\kappa/2\le C\kappa^2$. Taking infima proves \eqref{subset}.

The weighted estimate in \eqref{upper} follows from the sparsification theorem of Batson, Spielman and Srivastava \cite{BSS} by the approximation argument in \cite[Proposition~4.3]{Huang}.

For the equal-weight upper bound integrate $v_xv_x^*$ against Lebesgue measure. Its integral is $I$, each trace is one and the field is trace-norm continuous. Apply \cite[Theorem 7.6]{Bownik} with $\delta=(\kappa-1)/(2(\kappa+1))$. The resulting list has unit-weight bounds $a(1\pm\delta)$ with $a\le C_1/\delta^2$, hence ratio strictly below $\kappa$. Its upper density including multiplicities is at most $a(1+\delta)$. Indeed test on $v_x$ and integrate over a cube enlarged by a margin $L$. Each original site in the cube contributes at least $\int_{[-L,L]^d} k$. Let the cube grow and then $L\to\infty$. A lower bound on $\int_{[-L,L]^d}k$ for some fixed $L$ also implies local finiteness of the list.

We record the perturbation argument used to separate repetitions. For a list with common mass $c>0$ choose distinct $x'_j$ within distance one of $x_j$ so that
$\sum_j c\norm{e_{x_j}-e_{x'_j}}_2^2<\epsilon^2$.
Choose successive displacements with summable squared errors by dominated convergence at each site. The analysis operators differ by at most $\epsilon$ in norm. The new bounds may be taken as $(\sqrt \alpha-\epsilon)^2$ and $(\sqrt \beta+\epsilon)^2$ for $\epsilon<\sqrt \alpha$. Bounded displacement preserves lower density by comparing cubes enlarged and shrunk by a fixed margin. Here the strict slack in the ratio allows a sufficiently small perturbation. This proves the second estimate in \eqref{upper}.
\end{proof}

Thus both density curves are finite for every $\kappa>1$. The loss of stability in \eqref{subset} is essential near isometry for some spectra. Theorem~\ref{prime} gives examples even in dimension one.

\section{Finite Gram matrices and the sampling threshold}\label{sec:volume}
A frame inequality must hold in every direction. A determinant averages over directions, so it can miss a small number of very small eigenvalues. How, then, can a determinant detect a frame inequality? A window of volume $N$ sees essentially $N$ directions. If the average error tends to zero, translating the window at random makes the error tend to zero on each fixed test function. This is the key to the converse in Theorem~\ref{main}.

\subsection{Two volumes and a spectral test}
We omit the superscript $\wt$ on weighted curves and volumes unless we compare weight classes. Write $\star=\wt$ for arbitrary positive weights and $\star=\mul$ for equal weights with repetitions in the limiting frame. In either case finite designs may be taken to have distinct sites, since an arbitrarily small displacement changes a finite Gram matrix continuously.

For $r\ge1$ and $N\in\N$ take $1\le m\le\lfloor rN\rfloor$ sites $x_i$ in $W_N=[0,N^{1/d})^d$. Impose $\sum_iw_i=N$ with $w_i>0$, and require $w_i=N/m$ when $\star=\mul$. Write $U:L^2(S)\to\C^m$ for the analysis map $f\mapsto(\sqrt{w_i}\ft f(x_i))_i$, $G=UU^*$, and $F_N=U^*U$. The decreasing eigenvalues $\lambda_i$ of $G$ sum to $N$.

For $\rho>0$ we first consider the ordinary volume

\begin{equation}\label{ordinary}
 \V^\star_{S}(\rho,r)=
 \lim_{N\to\infty}\sup_\star
 \left(\frac{\det(I_m+\rho G)}{(1+\rho)^N}\right)^{1/(2N)} .
\end{equation}
The supremum is over the designs just specified. For $m$ vectors the usual squared Gram volume is $\det G$. In a redundant finite frame for $\C^N$ this determinant vanishes when $m>N$. Regularization keeps the positive spectrum, and the normalization in \eqref{ordinary} uses the dimension of the signal space. In our infinite-dimensional setting the finite Gram matrix can have full rank even when $m>N$.

Maximizing a Gram determinant over nodes and weights is the principle of $D$-optimal design. Bartel et al.\ \cite{Bartel} use it for exact discretization and tight frames in finite dimensions. In \eqref{ordinary} the sites lie in a growing window. The normalization asks whether the determinant per effective dimension reaches its ideal value at a fixed ratio of sites to dimensions.

For a prescribed ratio $\kappa$, there are two ways to test the spectrum of $G$. For the first, pad the eigenvalue list by zeros and define

\begin{equation}\label{defect}
 d_\kappa(G)=\frac1N\min_{1/\kappa\le a\le1}
 \left(\sum_{i=1}^N\dist(\lambda_i,[a,\kappa a])
                 +\sum_{i>N}\lambda_i\right).
\end{equation}

The first term measures how far the leading $N$ eigenvalues are from one admissible interval. The second counts the trace left in the remaining directions. For a determinant version of the test, put $\phi(s)=\log(1+\rho s)$ with $\rho>0$. Allow the changes

\begin{equation}\label{adjust}
 t\lambda_i\le y_i\le\kappa t\lambda_i,\qquad
 \sum_{i=1}^m y_i=N,\qquad 1/\kappa\le t\le1.
\end{equation}
Define the volume by
\begin{equation}\label{vol}
 2\log\W^\star_{S}(\rho,r,\kappa)
 =\lim_{N\to\infty}
 \left[\frac1N\sup_{\star,\,\eqref{adjust}}\sum_{i=1}^m\phi(y_i)-\phi(1)\right].
\end{equation}

For $\kappa=1$ one recovers $\V^\star_{S}(\rho,r)=\W^\star_{S}(\rho,r,1)$. The adjustment tests only the eigenvalues. The sampling weights in \eqref{frame} are still scalars.

\begin{thm}[The density curve as a Gram volume threshold]\label{main}
Let $|S|=1$ and fix $\rho>0$. For both weight classes the limit in \eqref{vol} exists and $0<\W^\star_{S}(\rho,r,\kappa)\le1$ for all $r,\kappa\ge1$. For arbitrary positive weights,
\begin{equation}\label{threeforms}
 \D(\kappa)=\LP_{\full}(S,\kappa)
 =\min\{r\ge1:\W_{S}(\rho,r,\kappa)=1\}.
\end{equation}
More generally, for $\star=\wt,\mul$ and $\Dc^{\wt}_S=\D$,
\begin{equation}\label{maingram}
 \Ds(\kappa)\le r
 \iff \liminf_{N\to\infty}\inf_{\star}d_\kappa(G)=0
 \iff \W^\star_{S}(\rho,r,\kappa)=1.
\end{equation}
The infimum is over the corresponding finite designs. When the liminf is zero the infima converge to zero. Both $\D$ and $\Dm$ are right-continuous, and
\begin{equation}\label{rightlim}
 \Dm(\kappa)=\Du(\kappa+):=\lim_{\epsilon\downarrow0}\Du(\kappa+\epsilon).
\end{equation}
\end{thm}

The first equality in \eqref{threeforms} is \eqref{lp}. The second follows from \eqref{maingram}, with the minimum of the empty set understood as $+\infty$. Changing $\rho$ can change the size of the volume loss below the threshold, but it leaves the threshold itself fixed.

For equal weights, distinct sites may coalesce in the limit. This accounts for the multiplicities in \eqref{rightlim}. Proposition~\ref{detect} identifies when the volume test also decides the optimum at distinct sites.

\begin{prop}[Spectral optimization]\label{water}
For a fixed design the supremum over \eqref{adjust} equals
\[
 \max_X\log\det(I_m+\rho XGX^*),\qquad
 X\in{\rm GL}_m(\C),\quad\cond_2(X)^2\le\kappa,\quad \tr(XGX^*)=N .
\]
At fixed $t$ the maximizing entries are
\[
 y_i=\min\{\kappa t\lambda_i,\max\{t\lambda_i,s\}\},\qquad \sum_i y_i=N.
\]
The optimal value at fixed $t$ is concave in $t$.
\end{prop}
\begin{proof}
Put $Z=X^*X$. The two trace normalizations imply $tI\le Z\le\kappa tI$ for some $t\in[1/\kappa,1]$. By Sylvester's identity use $G^{1/2}ZG^{1/2}$ in the determinant. In a Gram eigenbasis, replacing $Z$ by its diagonal preserves feasibility and can only increase the determinant by Hadamard's inequality. This gives \eqref{adjust}, with zero modes assigned any allowed multiplier. For fixed $t$, the displayed sum varies continuously from $tN$ to $\kappa tN$. At a solution, coordinates below $s$ are at their upper bounds and those above $s$ are at their lower bounds. Subtract the common slope $\phi'(s)$ in the tangent inequality for $\phi$ to obtain optimality. Mixing feasible vectors proves concavity in $t$.
\end{proof}

\subsection{Effective dimension and window restriction}

The effective dimension of a time and frequency window is central to the concentration method of Landau and Pollak \cite{LPollak} and to Landau's density theorem \cite{Landau}. Here the same localization estimate serves both the count and the determinant arguments. Recall that $\int k=1$. On $\HH=L^2(S)$ define
\[
 Q_N=\int_{W_N}v_xv_x^*\dd x,\qquad
 (vv^*)f=\ip{f}{v}v.
\]
We use $\norm{\cdot}_1$ for trace norm. Plancherel and dominated convergence give
\begin{equation}\label{Qbasic}
 0\le Q_N\le I,\quad \tr Q_N=N,\quad
 \tr Q_N^2=\int k(t)|W_N\cap(W_N-t)|\dd t=N-o(N).
\end{equation}

\begin{lem}[A common subspace]\label{projection}
There are finite-rank orthogonal projections $P_N$ with
\begin{equation}\label{effective}
 \rank P_N=N+o(N),\qquad \norm{P_N-Q_N}_1=o(N),\qquad
 \sup_{x\in W_N}\norm{(I-P_N)v_x}^2=o(1).
\end{equation}
For any positive weighted design on $W_N$ of total mass $O(N)$, put $F_N=\sum_i w_iv_{x_i}v_{x_i}^*$. If $0\le Y_N\le C F_N$ with fixed $C$, then
$\norm{Y_N-P_NY_NP_N}_1=o(N)$ uniformly for a fixed mass bound.
\end{lem}
\begin{proof}
Enlarge the cube by a margin tending to infinity and of order $o(N^{1/d})$. Denote the enlarged operator by $Q^+$. For every $x\in W_N$, the quantity $\ip{(I-Q^+)v_x}{v_x}$ is at most the integral of $k$ beyond the margin. Choose $\tau_N\downarrow0$ slowly enough that this tail is $o(\tau_N)$ and $\tr(Q^+-(Q^+)^2)=o(N\tau_N)$. Take $P_N=\one_{[1-\tau_N,1]}(Q^+)$. The sum of eigenvalues below the cutoff and the sum of deficits from one above it are both $o(N)$. Also $\norm{Q^+-Q_N}_1=o(N)$ and $I-P_N\le(I-Q^+)/\tau_N$. This proves \eqref{effective}.
For the last assertion $\tr((I-P_N)Y_N)=o(N)$. Each off-diagonal block has trace norm at most
$\sqrt{\tr(P_NY_N)\tr((I-P_N)Y_N)}$ by factoring through $Y_N^{1/2}$.
\end{proof}

A sampling measure $\sigma$ with frame bounds $1,\kappa$ has uniformly bounded mass on translates of the unit cube. In fact testing on $v_x$ gives $\int k(y-x)\dd\sigma(y)\le\kappa$, and $k$ is bounded away from zero near the origin.

\begin{lem}[Restriction of a frame]\label{leak}
Normalize a frame to $I\le H\le\kappa I$, where $H$ is its frame operator. Let $F_N$ be its part on $W_N$. Uniformly over these frames and translates of the window, with the corresponding translated projections,
\begin{equation}\label{leakage}
 \tr P_N(H-F_N)P_N=o(N),\qquad N-o(N)\le\tr F_N\le\kappa N+o(N).
\end{equation}
The eigenvalues $\gamma_i$ of $P_NF_NP_N$ on $\ran P_N$ belong to $[0,\kappa]$ and satisfy $\sum_i(1-\gamma_i)_+=o(N)$.
\end{lem}
\begin{proof}
The local mass bound with upper bound $\kappa$ gives $\tr F_N=O(N)$. By Tonelli,
\[
 \tr Q_N(H-F_N)=\int k(t)\,\sigma((W_N+t)\setminus W_N)\dd t=o(N).
\]
For fixed $t$ the difference can be covered by $o(N)$ unit cubes, and $O(N)$ suffice uniformly in $t$. Use \eqref{effective} to replace $Q_N$ by $P_N$. Testing $P_N(H-F_N)P_N$ on the eigenspace below one gives the deficit estimate. The remaining trace off $P_N$ is $o(N)$ by Lemma~\ref{projection}.
\end{proof}

Every frame window therefore contains at least $N-o(N)$ distinct sites, since each missing dimension contributes one to the deficit. For a Riesz basis the lower synthesis bound also gives $F_N\ge P_{\ran F_N}$ and $\rank F_N$ equals the count. Hence
\[
 \rank F_N\le\rank P_N+\tr((I-P_N)F_N)=N+o(N).
\]
These estimates include arbitrary cube sizes by comparison with neighboring integer volumes.

\subsection{The large-window limit}

\begin{lem}[Existence of the volume]\label{tiling}
The limit in \eqref{vol} exists for both choices of weights. It is unchanged if the cubes are replaced by dilates of any fixed parallelepiped of volume one.
\end{lem}
\begin{proof}
Let $s_N$ be the supremum of the transformed log determinant divided by $N$. It lies in $[0,\rho]$. Fix $\delta>0$. Tile space with copies of the source window enlarged by $1+\delta$ and take the $q$ complete tiles in a target window of volume $M$. In each tile place an independent translate of the same design, uniform over the central half of the available shift parallelepiped. Distinct copies are at distance at least $c\delta N^{1/d}$ with $c>0$ depending on shape. Each other copy has expected weight density at most $(2/\delta)^d$ in its own tile. Conditioning on one copy and summing gives, for the off-diagonal blocks $J$ of the joint Gram matrix,
\begin{equation}\label{tiles}
 \E\norm J_{\hs}^2\le qN\epsilon_N,\qquad
 \epsilon_N=(2/\delta)^d\int_{\norm x\ge c\delta N^{1/d}}k(x)\dd x=o(1).
\end{equation}
Choose a placement satisfying this estimate. Use the same $X$ on each block. The transformed off-diagonal part $J'$ has squared Hilbert--Schmidt norm at most $\kappa^2qN\epsilon_N$. If $D$ is the transformed block diagonal, then along $D+uJ'$, $0\le u\le1$, the first derivative of $\tr\phi$ at zero is zero. The absolute second derivative is
\[
 \rho^2\norm{(I+\rho(D+uJ'))^{-1/2}J'(I+\rho(D+uJ'))^{-1/2}}_{\hs}^2
 \le \rho^2\norm{J'}_{\hs}^2 .
\]
Rescale all weights by $M/(qN)\ge1$. Both traces become $M$, the count is at most $\lfloor rM\rfloor$, and equality of weights is preserved when required. The rescaling increases the determinant. Since $qN/M\to(1+\delta)^{-d}$, we obtain
\[
 \liminf_{M\to\infty}s_M^{\rm target}\ge
 (1+\delta)^{-d}\big(s_N^{\rm source}-\rho^2\kappa^2\epsilon_N/2\big).
\]
Take a limsup in $N$ and let $\delta\downarrow0$. Using the same shape first and then interchanging the two shapes proves both assertions.
\end{proof}

\subsection{From volume to sampling}
Write $Y=U^*X^*XU$. Its positive eigenvalues are those of $XGX^*$. Since $Y\le\kappa F_N$ and $\tr Y=N$, Lemma~\ref{projection} applies. For positive trace-class operators,
\begin{equation}\label{logtrace}
 |\tr\phi(A)-\tr\phi(B)|\le\rho\norm{A-B}_1
\end{equation}
by integration along the segment, first for finite matrices and then by approximation. Let $\gamma_i$ be the eigenvalues of $P_NYP_N$ on its $n=N+o(N)$ dimensional subspace. They sum to $N+o(N)$. For $b=\rho/(1+\rho)$,
\begin{equation}\label{lossidentity}
 \phi(1)-\frac{\tr\phi(Y)}N=
 \frac1N\sum_{i=1}^n \big[b(\gamma_i-1)-\log(1+b(\gamma_i-1))\big]+o(1).
\end{equation}
The summands are nonnegative. Outside any fixed neighborhood of one their ratio to $|\gamma_i-1|$ is bounded below by a positive constant. Inside that neighborhood the total deviation divided by $N$ is bounded by its radius times $n/N$. Consequently $\W^\star_{S}(\rho,r,\kappa)\le1$, and a sequence has vanishing loss precisely when
\begin{equation}\label{close}
 \norm{Y-P_N}_1=o(N).
\end{equation}
The bound by one is a statement about the limit.

\begin{proof}[Proof of Theorem~\ref{main}]
\emph{From a frame to the eigenvalue test.}
Suppose $\Ds(\kappa)\le r$. For each $N$ choose a frame with density strictly below $(\lfloor rN\rfloor+1)/N$. Tiling gives a translate of $W_N$ with at most $\lfloor rN\rfloor$ occurrences. Translate back by modulation and start with bounds $1,\kappa$. In the common-weight case count repetitions separately. By Lemmas~\ref{projection} and~\ref{leak} the ordered eigenvalues of the restricted operator, padded by zeros, satisfy
\[
 \sum_{i\le N}\dist(\lambda_i,[1,\kappa])+\sum_{i>N}\lambda_i=o(N).
\]
Indeed compression changes the ordered eigenvalues in $\ell^1$ by at most the trace norm of the difference, by the trace-norm eigenvalue inequality. Changing the cutoff from $\rank P_N$ to $N$ costs $o(N)$ since the operator norm is at most $\kappa$. The positive spectrum agrees with that of the sample Gram matrix. Rescaling the weights to sum $N$ multiplies the eigenvalues by a number at distance $o(1)$ from $[1/\kappa,1]$ by \eqref{leakage}. Clipping this number to the interval for the choice of $a$ costs $o(N)$ in total. In a finite window, coincident occurrences can be moved to distinct interior points at arbitrarily small trace-norm cost, since $x\mapsto v_x$ is continuous. This proves the defect assertion for all large $N$.

\emph{From the eigenvalue test to full volume.}
Along a sequence with $d_\kappa(G)\to0$, let $h_i$ be the nearest point in the minimizing interval $[a,\kappa a]$ to $\lambda_i$ for $i\le N$ and take $h_i=a$ for $i>N$. In a Gram eigenbasis set $Z_{ii}=1/h_i$. The ratios of these multipliers are at most $\kappa$. The adjusted eigenvalues $\lambda_i/h_i$, padded by zeros, differ from $\one_{i\le N}$ in total absolute value by $o(N)$. Restore trace $N$ by a common rescaling, which costs another $o(N)$ in that sum. The Lipschitz bound for $\phi$ and Lemma~\ref{tiling} give $\W^\star_{S}(\rho,r,\kappa)=1$.

\emph{From full volume to a stationary law.}
Choose designs with loss tending to zero. Put $a_N=\norm{X}^{-2}$, where the norm is the operator norm, and pass to a subsequence with $a_N\to a\in[1/\kappa,1]$. Then
\begin{equation}\label{sandwich}
 a_NY\le F_N\le\kappa a_NY,\qquad \norm{Y-Q_N}_1=o(N).
\end{equation}

For $u$ uniform on $W_N$, translate the design measure $\sum_iw_i\delta_{x_i}$ and the counting measure $\sum_i\delta_{x_i}$ by $-u$, writing $\mu_N,\eta_N$ for the results. Their expectations are dominated by Lebesgue measure and $r$ times Lebesgue measure. These bounds imply tightness in the vague topology by Markov's inequality on an exhaustion by compact cubes, using summable error probabilities. Pass to a subsequential limit in law $(\mu,\eta)$. The same mean bounds follow by truncation. The limit is stationary, since any fixed translation changes a vanishing fraction of the averaging cube.

Almost surely $\eta$ is a locally finite counting measure, possibly with multiplicities, and $\supp\mu\subset\supp\eta$. Indeed these properties are closed under vague limits of such pairs. On a relatively compact ball whose closure avoids the limiting sites, the counts must eventually vanish. In the common-weight case $\mu_N=(N/m)\eta_N$ and $N-o(N)\le m\le rN$ by \eqref{close} and $\rank Y\le m$. On a further subsequence the common mass converges and $\mu=c\eta$ with $1/r\le c\le1$.

For bounded $f\in L^2(S)$ put $f_u=v_u f$. Singular value decomposition, Cauchy--Schwarz and Plancherel give, for trace-class $J$,
\[
 \E|\ip{Jf_u}{f_u}|\le N^{-1}\norm f_\infty^2\norm J_1 .
\]
Also $Q_N\le I$ and
\[
 \E\ip{Q_Nf_u}{f_u}=
 \int|\ft f(t)|^2\,\frac{|W_N\cap(W_N-t)|}N\dd t\ \longrightarrow\ \norm f_2^2 .
\]
Thus $\ip{Yf_u}{f_u}\to\norm f_2^2$ in probability. The form
$\ip{F_Nf_u}{f_u}=\int|\ft f|^2\dd\mu_N$ converges in law to its counterpart for $\mu$, using continuous cutoffs and the expectation bound $\int_{\norm t>L}|\ft f(t)|^2\dd t$ for the tails.

Thus \eqref{sandwich} gives bounds $a,\kappa a$ almost surely on a countable dense test family linear over $\Q(\ii)$ consisting of bounded functions. The upper bound and continuity of each Fourier evaluation extend the inequalities to all of $L^2(S)$. Finally stationarity and Fatou's lemma give
\begin{equation}\label{intensity}
 \Ds(\kappa)\le \E D^-(\eta)
 \le \E\eta([0,1)^d)\le r .
\end{equation}
In the weighted case the actual site count can only decrease when we discard unused sites and merge repetitions. This finishes the proof of \eqref{maingram}.

\lead{Right limits and collisions.}
If $\kappa_j\downarrow\kappa$ and $\Ds(\kappa_j)\le r$, choose increasingly large designs with $d_{\kappa_j}(G)\to0$. The distance between the corresponding admissible intervals tends to zero on replacing $a_j$ by $\max(a_j,1/\kappa)$ and $\kappa_j$ by $\kappa$. Hence $d_\kappa(G)\to0$. By \eqref{maingram} this proves right continuity, including infinite values.

By the perturbation argument of Section~\ref{sec:sampling}, splitting repetitions into distinct sites leaves the density unchanged and increases the ratio by arbitrarily little. Hence $\Du(\kappa+)\le\Dm(\kappa)$. The converse follows from $\Dm\le\Du$ and right continuity of $\Dm$.
\end{proof}

\subsection{When weights matter}
\begin{prop}\label{detect}
Suppose $r=\D(\kappa)<\infty$. Then for any $\rho>0$,
\[
 \Du(\kappa)=r\iff \Du(\kappa+)=r
 \iff \W^{\mul}_{S}(\rho,r,\kappa)=1.
\]
At budget one the weighted and common-weight volumes reach one precisely when there is a Riesz basis of the corresponding class with ratio at most $\kappa$. Every finite optimal basis ratio is attained.
\end{prop}
\begin{proof}
If $\Dm(\kappa)=r$, take the stationary limit in \eqref{intensity}. Merging repetitions gives a feasible weighted system whose expected count per unit cube is at least $\D(\kappa)=r$. The expected number of discarded occurrences is therefore zero. Applying this to all integer translates excludes repetitions almost surely. Thus $\Du(\kappa)\le r$. The remaining implications follow from Theorem~\ref{main}.

At intensity one the same argument excludes unused sites and repetitions. The critical-density assertion of \cite[Theorem 1.1]{Huang} applies to this stationary law after normalizing its upper bound to one. Almost every realization is a weighted Riesz basis, with the common mass preserved when required. Conversely an exponential Riesz basis has density one, as also follows from Lemma~\ref{leak} and the count following it. Attainment follows by right continuity.
\end{proof}

We can now read off both endpoints of \eqref{endpoints} from the same volume. For any fixed $\rho>0$,
\[
 \ri(S)=\min\{r\ge1:\V_{S}(\rho,r)=1\},\qquad
 \kb(S)=\min\{\kappa\ge1:\W_{S}(\rho,1,\kappa)=1\}.
\]
The second formula also holds for $\kb^{\un}$ using the common-weight volume. In the first formula the common-weight version gives $\Du(1+)$, which is all that compactness alone guarantees.

\section{Ordinary Gram volume and pair energy}\label{sec:loss}
Continue to assume $|S|=1$. Write $\V_S(\rho,r)=\V^{\wt}_S(\rho,r)$ and
$\LL_S(\rho,r)=-2\log\V_S(\rho,r)$. We give two ways to bound the density without optimizing the transformed volume. One uses the distribution of the Gram eigenvalues. The other uses only their second moment.

\subsection{A quantitative cost for reducing the budget}
Write $b=\rho/(1+\rho)$, $C(x)=-\log(1-x)-x$ for $0\le x<1$, and
\[
 J_\rho(\kappa)=\max_{0\le u\le1}
 \{\phi(1)-(1-u)\phi(a_u)-u\phi(\kappa a_u)\},
 \qquad a_u=\frac1{1+u(\kappa-1)} .
\]
\begin{prop}[Ordinary volume bounds]\label{deletion}
For $1\le r\le s<\infty$,
\begin{equation}\label{integral}
 0\le\LL_{S}(\rho,r)-\LL_{S}(\rho,s)\le\int_r^s C(b/x)\dd x .
\end{equation}
Whenever $\Ds(\kappa)\le s$, the ordinary loss for the corresponding weight class satisfies
\begin{equation}\label{chord}
 -2\log\V^\star_{S}(\rho,s)\le J_\rho(\kappa)
 \le\tfrac18\log^2(1+b(\kappa-1)).
\end{equation}
In particular, in the weighted problem,
\begin{align}
 \D(\kappa)&\ge1+\frac{[\LL_{S}(\rho,1)-J_\rho(\kappa)]_+}{\log(1+\rho)-b},
 \label{dlower}\\
 \kb(S)&\ge1+\frac{\exp\big(\sqrt{8\LL_{S}(\rho,1)}\big)-1}{b}.
 \label{kappalower}
\end{align}
\end{prop}
\begin{proof}
On a fixed support optimize the weights for $\tr\phi(F_N)$ on the closed simplex of total mass $N$, dropping inactive sites. All active derivatives have the common value
\[
 t=\frac1N\tr\big(\rho F_N(I+\rho F_N)^{-1}\big)\le b+o(1).
\]
For the estimate, compression to $P_N$ costs $o(N)$ in the trace by the resolvent identity and Lemma~\ref{projection}. Apply Jensen to $s\mapsto\rho s/(1+\rho s)$ on the compressed space. The error is uniform in the support and weights.

With $j>\lfloor rN\rfloor$ active sites delete a smallest weight $w\le N/j<1$. The log determinant decreases by $-\log(1-wt)$ by the rank-one determinant lemma. Restore the total mass by multiplying the remaining weights by $(1-w/N)^{-1}$. The derivative of the log determinant with respect to log scale starts at least at $Nt-1$ by rank-one interlacing and increases with the scale. It is nonnegative, so the gain is at least $wt-w/N$. Reoptimize. The net loss is at most $C(wt)+1/N$. If some weights vanish, the resulting drop in count is free. Sum over $j$ from $\lfloor sN\rfloor$ down to $\lfloor rN\rfloor+1$, using $C(wt)\le C((b+o(1))N/j)$. Division by $N$ and Riemann summation give \eqref{integral}.

For \eqref{chord} choose designs with $d_\kappa(G)\to0$. Clip the first $N$ eigenvalues into their minimizing interval and divide by their new mean. The mean before division is $1+o(1)$, so these changes and discarding the tail cost $o(N)$ in log determinant. The resulting numbers have mean one in an interval $[a_u,\kappa a_u]$ for some $u$. Concavity bounds $\phi$ below by its chord. For the second bound in \eqref{chord}, let $Z$ have values $\phi(a_u),\phi(\kappa a_u)$ with probabilities $1-u,u$. The gap is $\log\E\ee^Z-\E Z$. The second derivative of $\log\E\ee^{sZ}$ is a tilted variance bounded by one quarter of the squared range, and the range is at most $\log(1+b(\kappa-1))$. Integrate twice.
Finally, take $s=\D(\kappa)$ when finite, use $C(b/x)\le C(b)$, and apply Proposition~\ref{detect} at density one.
\end{proof}

The direction of optimization in \eqref{dlower} matters. To force redundancy one needs a lower bound for the \emph{optimal} loss. A proposed design alone gives an upper bound on this loss.

\subsection{The pair energy}

For a finite family of vectors, $\tr G^2$ is the frame potential. Benedetto and Fickus \cite{BF} showed that among $m\ge N$ unit vectors in $\C^N$ its minimizers are precisely the tight frames. Our vectors are weighted exponentials on $S$. Their pairwise inner products allow us to express this potential using only the differences of the sites and the covariogram of $S$.

Put $g_S(z)=|S\cap(S+z)|$ and $q(\kappa)=(\kappa-1)^2/(4\kappa)$. The weighted pair energy is
\begin{equation}\label{energyintro}
 \En_S(r)=\lim_{N\to\infty}\inf_{\wt}
 \left(\frac{\tr G^2}{N}-1\right),\qquad
 \tr G^2=\sum_{i,j}w_iw_j\ft g_S(x_i-x_j).
\end{equation}
For $|S|=1$ we shall prove
\begin{equation}\label{endpoint}
 \D(1)=\min\{r\ge1:\V_{S}(\rho,r)=1\}
      =\min\{r\ge1:\En_S(r)=0\}.
\end{equation}

Use $\En^\star_S(r)$ for \eqref{energyintro} with the two choices of weights. In particular $\En^\wt_S(r)=\En_S(r)$. A subtraction of $m$ in place of $N$ in the trace normalization would change the problem as the sample count varies.

\begin{thm}[Energy and isometry]\label{energy}
For every measurable $S$ of volume one, both energy limits exist. They are nonnegative and nonincreasing in $r$, and
\begin{align}
 \Ds(\kappa)\le r&\ \Longrightarrow\ \En^\star_S(r)\le q(\kappa),\label{energynecessary}\\
 \En^\star_S(r)=0&\ \Longleftrightarrow\ \V^\star_{S}(\rho,r)=1
 \ \Longleftrightarrow\ \Ds(1)\le r .\label{energyexact}
\end{align}
Moreover, for $1\le r\le s$,
\begin{equation}\label{Econtrol}
 0\le\En_S(r)-\En_S(s)\le 1/r-1/s .
\end{equation}

For all $\rho>0$ the ordinary weighted loss satisfies
\begin{equation}\label{budgetloss}
 0\le\LL_{S}(\rho,r)\le \tfrac12\rho^2\En_S(r)\le \frac{\rho^2}{2r}.
\end{equation}

For bounded $S$ the ordinary weighted volume has the expansion
\begin{equation}\label{expansion}
 \lim_{\rho\downarrow0}2\LL_{S}(\rho,r)/\rho^2=\En_S(r) .
\end{equation}
\end{thm}

\begin{proof}

\lead{Existence and a random design.}
Choose $m=\lfloor rN\rfloor$ independent uniform sites with common weight $N/m$. Since $\int k=1$, the expected off-diagonal contribution per ordered pair before weighting is at most $1/N$. Thus
\[
 \frac1N\E\tr G^2\le \frac{N}{m}+\frac{m-1}{m}.
\]
In particular $\tr G^2\le2N$ is attainable. Write $E_N$ for the infimum of $\tr G^2/N-1$ in the chosen class. The construction in \eqref{tiles} gives

\[
 E_M+1\le \frac M{qN}(E_N+1+\epsilon_N)
\]
by taking near minimizers, since only the squared off-diagonal norm is added before rescaling. Pass to the limits as in Lemma~\ref{tiling}. For every design, \eqref{effective} gives the uniform identity
\begin{equation}\label{hilbert}
 \frac1N\norm{F_N-P_N}_{\hs}^2=\frac1N\tr G^2-1+o(1).
\end{equation}
This proves nonnegativity. If the energy vanishes, $\rank(F_N-P_N)=O(N)$ converts this to trace-norm error $o(N)$ by Cauchy--Schwarz. Thus \eqref{close} holds with $X=I$.

\lead{The energy of a restricted frame.} For \eqref{energynecessary} take the restricted frames in the forward proof of \eqref{maingram}, before normalizing the trace. The first $N$ eigenvalues can be moved into $[1,\kappa]$ at total cost $o(N)$, with tail mass $o(N)$. They are bounded by $\kappa$, so the same approximation applies to their second moments. Split any repetitions with arbitrarily small error at each fixed $N$. If the adjusted mean is $m_0$, the normalized second moment is bounded by
\[
 \frac{(1+\kappa)m_0-\kappa}{m_0^2}
 \le\frac{(1+\kappa)^2}{4\kappa}=1+q(\kappa),
\]
using $(s-1)(s-\kappa)\le0$ and completing the square. This proves \eqref{energynecessary} and the remaining direction of \eqref{energyexact}. In particular \eqref{endpoint} holds, with $\min\varnothing=+\infty$.

\lead{Dependence on the budget.} For \eqref{Econtrol} minimize $J=\tr F_N^2$ over weights on a fixed support. Every active site has $\ip{F_Nv_i}{v_i}=J/N$, where $v_i=v_{x_i}$. Deleting the lightest of $j$ active weights and restoring trace $N$ gives
\[
 J_{\rm new}-J=(N^2-J)\frac{w^2}{(N-w)^2}\le\frac{N^2}{(j-1)^2}.
\]
Repeat with reoptimization. Summing and dividing by $N$ proves the claim.

\lead{From energy to loss.}
For any design apply Taylor's formula for $\tr\phi$ on the segment from $P_N$ to $F_N$. The constant term is $N\phi(1)+o(N)$. The first variation is $o(N)$, since $\tr F_N=N$, $\rank P_N=N+o(N)$ and $\tr((I-P_N)F_N)=o(N)$. The absolute second derivative is bounded by $\rho^2\norm{F_N-P_N}_{\hs}^2$ by the calculation in Lemma~\ref{tiling}. Apply \eqref{hilbert} at near-minimizers for the energy. This proves the first upper bound in \eqref{budgetloss}. The other follows from the random design.

\lead{A uniform bound at the optimizer.}

It remains to justify \eqref{expansion} after optimization. We give the details since an expansion at each fixed $N$ alone would not justify the order of limits. For $0<\rho\le1$ use a maximizer of the ordinary determinant, allowing the closed cube, collisions and zero weights by continuity. Merge collisions and discard zeros. At the active sites the derivative condition reads
\[
 \ip{(I+\rho F_N)^{-1}v_i}{v_i}
 =c=\frac1N\tr F_N(I+\rho F_N)^{-1}\ge(1+2\rho)^{-2}.
\]
Indeed the random-design bound provides a competitor with $\tr G^2\le2N$. Its log determinant divided by $N$ is at least $\rho/(1+2\rho)$ by $\log(1+x)\ge x/(1+x)$ and Jensen with probabilities $\lambda_i/N$. At the optimum the same quotient is at most $\rho\sqrt c$ by Cauchy--Schwarz and $\log(1+x)\le x/\sqrt{1+x}$.

Choose a fixed cube side so small that $k\ge1-1/18$ for differences in one cube. If its mass is $M>0$ and its contribution $F_0$, inverse order and $\norm{F_0}\le M$ give at an active site there
\[
 c\le 1-\frac{\rho M(1-1/18)}{1+\rho M}.
\]
With $\delta=(1+2\rho)^{-2}\ge1/9$ this implies
$M\le2(1-\delta)/(\rho\delta)=8(1+\rho)$. For bounded $S$ choose a smooth compactly supported majorant $\chi\ge\one_S$. The Gram matrix obtained by integration against $\chi$ dominates $G$. Schur's test with multipliers $\sqrt{w_i}$, the local mass bound and rapid decay of $\ft\chi$ give $\norm{F_N}\le B_S$ uniformly. Increase $B_S$ to at least one.

On the same Taylor segment at the volume optimizer the absolute second derivative is at least
$\rho^2(1+\rho B_S)^{-2}\norm{F_N-P_N}_{\hs}^2$,
since the operator on the segment has norm at most $B_S$. By \eqref{hilbert} and \eqref{budgetloss}, for each fixed $0<\rho\le1$ we obtain

\[
 \frac{\rho^2}{2(1+\rho B_S)^2}\En_S(r)\le\LL_{S}(\rho,r)
 \le\frac{\rho^2}{2}\En_S(r) .
\]
This proves \eqref{expansion}.
\end{proof}

\begin{cor}\label{covariogram}
The covariogram determines both $\D(1)$ and $\Du(1+)$. In particular
\[
 \D(1)\ge (1-\En_S(1))^{-1},\qquad
 \kb(S)\ge\big(\sqrt{1+\En_S(1)}+\sqrt{\En_S(1)}\big)^2 .
\]
\end{cor}
\begin{proof}
Both energy profiles use only $\ft g_S$. Apply \eqref{energyexact}, \eqref{Econtrol} and invert \eqref{energynecessary} at $r=1$, with $1/0=+\infty$. The random design bound gives $\En_S(1)\le1$.
\end{proof}

\section{Continuity under spectral perturbations}\label{sec:continuity}
Theorem~\ref{main} identifies the density curve with the first budget at which the Gram volume reaches one. We now vary the spectrum while keeping the budget fixed. The contribution of a measurable piece of the spectrum to the trace of the Gram matrix depends only on its measure. This yields a bound independent of the sites and of their number.

\begin{thm}[Continuity of Gram volume, uniformly in the density budget]\label{cont}
Let $S,S'$ have measure one and put $\varepsilon=|S\triangle S'|/2$. For every $\rho>0$, $\kappa\ge1$ and $\star=\wt,\mul$,
\begin{equation}\label{modulus}
 \displaystyle\sup_{r\ge1}|\log\W^\star_{S}(\rho,r,\kappa)-\log\W^\star_{S'}(\rho,r,\kappa)|
 \le \rho\kappa\varepsilon/2.
\end{equation}
In particular, $S\mapsto\Ds(\kappa)$ is lower semicontinuous in symmetric difference.
\end{thm}

\begin{proof}
Fix a design. Write $G_E$ for its Gram matrix integrated over a set $E$. It is additive on disjoint sets and $\tr G_E=N|E|$. Choose $X$ for $S$ as in Proposition~\ref{water}, and choose $X'=cX$, $c>0$, to restore trace $N$ on $S'$. Both have squared operator norm at most $\kappa$. With $C=S\cap S'$, the common lower bound
\[
 H=\min(1,c^2)\,XG_CX^*
\]
for $XG_SX^*$ and $X'G_{S'}(X')^*$ has trace at least $N-\kappa\varepsilon N$. Indeed one of the two matrices gives $H$ on $C$, and its remaining part has trace at most $\kappa\varepsilon N$. By monotonicity and \eqref{logtrace}, both log determinants lie in $[\tr\phi(H),\tr\phi(H)+\rho\kappa\varepsilon N]$. Take suprema, interchange $S,S'$ and pass to the limit. For lower semicontinuity, test any fixed budget strictly above the liminf along a subsequence realizing it and use \eqref{maingram}.
\end{proof}
For spectra of different positive finite measures first compare $|S|^{-1/d}S$ and $|S'|^{-1/d}S'$. Dilation is continuous in $L^1$, and budgets now refer to the respective critical densities. In particular, the theorem controls changes in both the size and the shape of the spectrum after this normalization.

\subsection{A bound uniform in the regularization scale}
The estimate \eqref{modulus} grows with $\rho$. For the ordinary weighted volume we can instead make room for the new spectral directions by deleting a fraction of the sites. The following estimate also explains why a small but positive volume loss is a more stable quantity than its first zero.

\begin{prop}[Uniformity in the regularization parameter]\label{entropy}
For $|S|=|T|=1$ put $a=|S\triangle T|/2$ and
$H(a)=-a\log a-(1-a)\log(1-a)$, with $0\log0=0$. For all $r\ge1$ and $\rho>0$,
\[
 \abs{\LL_{S}(\rho,r)-\LL_{T}(\rho,r)}
 \le\min\{a\log(1+\rho),\,2H(a)+a\}.
\]
\end{prop}
\begin{proof}
Put $C=S\cap T$, $D=T\setminus S$ and $c=1-a$. For a subset $E$ of either spectrum use the respective restricted exponentials $v_x^E$. For these sets $\int|\widehat{\one_E}|^2=|E|$. The proof of Lemma~\ref{projection} gives $P_E$ of rank $|E|N+o(N)$ with the same uniform approximation of these exponentials. Use a common enlarged cube $W^+$ of integer volume $M=N+o(N)$ and common cutoff $1-\tau_N$ for the finitely many sets involved. For every design of total weight $N$, compression and Jensen give
\[
 \tr\phi(G_E)\le |E|N\phi(1)+o(N).
\]
Since $G_S=G_C+G_{S\setminus T}$, integration of the log determinant derivative and inverse order show
\[
 0\le\tr\phi(G_S)-\tr\phi(G_C)\le\tr\phi(G_{S\setminus T}).
\]
Comparison with $T$ proves the first bound.

Assume $0<a<1$. On $C$ trim $P_C$ to rank at most $\lfloor cM\rfloor$, dropping the lowest eigenvectors of the compressed design when needed. This loses $o(N)$ trace because only $o(N)$ directions are removed and the mean eigenvalue is bounded. Trim $P_D$ to rank $k\le\lfloor aM\rfloor$ with $k/M\to a$. Write $P=P_C\oplus P_D$ on $L^2(T)$ for the trimmed projections. Each summand has Fourier leakage outside $W^+$ at most $\tau_N$ per unit squared norm, so
\[
 P Q_{T,W^+} P\ge(1-2\tau_N)P,\qquad
 Q_{T,W^+}=\int_{W^+}v_x^T(v_x^T)^*\dd x .
\]
The log determinant on the common summand before any deletion is at least $\tr\phi(G_S)-aN\phi(1)-o(N)$.

Pad the list by zero weights to $L=\lfloor rM\rfloor$ and keep a uniform subset of $L-k$ entries. Multiply retained weights by $c$. In the determinant on the common subspace every Gram minor of degree $j\le\lfloor cM\rfloor\le M-k$ is nonnegative and survives with probability
\[
 \binom{L-j}{k}\big/\binom Lk\ge\binom Mk^{-1}.
\]
Indeed this ratio increases with $L$ for fixed $j,k$ and decreases with $j$. The scaling factor is $c^j\ge c^{cM}$. Taking the expectation of the determinant gives a choice of retained sites whose compressed operator $F_0$ on $P L^2(T)$ satisfies
\[
 \log\det(I+\rho(F_0)_{CC})\ge
 \tr\phi(G_S)-aN\phi(1)+cM\log c-\log\binom Mk-o(N).
\]

Add $k$ independent uniform unit-weight sites on $W^+$. Each projected column $y$ has $\E yy^*\ge(1-2\tau_N)P_D/M$. The determinant lemma shows that the expected determinant increases in each column's second moment separately. For a lower bound replace each column by a uniform coordinate vector on the $D$ summand times $\sqrt{k(1-2\tau_N)/M}$. In the expansion, a fixed subset of $j$ columns selects distinct coordinates with probability $(k)_j/k^j$, where $(k)_j=k!/(k-j)!$. The complementary principal determinant of $I+\rho F_0$ is at least $\det(I+\rho(F_0)_{CC})$ by interlacing. The expected multiplicative gain over this last determinant is therefore at least
\[
 \sum_{j=0}^k\binom kj\left(\frac{\rho(1-2\tau_N)}M\right)^j(k)_j
 \ge \left(1+\frac{\rho(1-2\tau_N)k}{\ee M}\right)^k ,
\]
using $(k)_j^{1/j}\ge(k!)^{1/k}\ge k/\ee$ for $j\ge1$. Some realization attains this bound. There are at most $L$ sites with total mass at most $cN+k\le M$. Discard zeros, restore total mass $M$, lift the compression and translate to $W_M$. These operations preserve or increase the determinant.

Use near-optimal designs on $S$, divide by $M$ and take the limit for fixed $\rho$. Stirling's formula gives
\[
 \LL_{T}(\rho,r)-\LL_{S}(\rho,r)
 \le H(a)-c\log c+a\log\frac{1+\rho}{1+\rho a/\ee}
 \le 2H(a)+a.
\]

Interchange $S,T$. The case $a=0$ is immediate. At $a=1$ it suffices to prove $\LL_{S}(\rho,r)\le1$. By \eqref{budgetloss}, $\LL_{S}(\rho,s)\to0$ as $s\to\infty$ at each fixed $\rho$. In \eqref{integral}, let $s\to\infty$ and use the power series of $C$ with $b=\rho/(1+\rho)$ to get

\[
 \LL_{S}(\rho,r)\le\int_1^\infty C(b/x)\dd x\le\sum_{j\ge2}\frac{1}{j(j-1)}=1.\qedhere
\]
\end{proof}

\subsection{The density needed at a positive tolerance}
For the ordinary weighted loss define
\[
 d_{S}(\rho,\eta)=\inf\{r\ge1:\LL_{S}(\rho,r)\le\eta\}.
\]
At zero tolerance this is $\ri(S)$. At every positive tolerance we obtain a continuous function of the spectrum, including at sets with $\ri(S)=+\infty$.

\begin{prop}\label{tol}
The ordinary weighted loss is convex, continuous and nonincreasing in $r\ge1$. For $\eta>0$ the infimum defining $d_S(\rho,\eta)$ is attained. With $\varepsilon=|S\triangle S'|/2$, put
\[
 M=\max\{1,\rho^2/\eta\},\qquad
 \Delta=\min\{\varepsilon\log(1+\rho),2H(\varepsilon)+\varepsilon\}.
\]
Then
\begin{equation}\label{tolerance}
 |d_{S}(\rho,\eta)-d_{S'}(\rho,\eta)|
 \le (M-1)\frac{\Delta}{\eta/2+\Delta}.
\end{equation}
If $\ri(S),\ri(S')\le M_0<\infty$, the right side can be replaced by $(M_0-1)\Delta/(\eta+\Delta)$. As $\eta\downarrow0$ we have $d_{S}(\rho,\eta)\uparrow \ri(S)$, including an infinite limit.
\end{prop}
\begin{proof}
Mix designs of budgets $r_1\le r_2$ in Lemma~\ref{tiling}. At a common source volume $N$ allocate $\lceil sq\rceil$ of the $q$ tiles to the first design, $0<s<1$. This respects budget $sr_1+(1-s)r_2$. Both designs have mass $N$, so \eqref{tiles} applies unchanged. At isometry $X=I$ in every block. Passing to the limits proves convexity. Monotonicity and continuity, also at one, follow from \eqref{integral}.

By \eqref{budgetloss} the loss at $M$ is at most $\eta/2$, so the optimum is finite and attained. At $r=d_{S'}(\rho,\eta)\le M$, the loss for $S$ is at most $\eta+\Delta$ by Proposition~\ref{entropy}. Moving a fraction $\Delta/(\eta/2+\Delta)$ of the way from $r$ to $M$ brings this down to at most $\eta$ by convexity. Interchange the spectra and use $r\ge1$. The variant follows by using zero loss at $M_0$. Finally, every $r<\ri(S)$ has strictly positive loss by \eqref{endpoint} and eventually fails the tolerance.
\end{proof}

\subsection{Uniform continuity of the curve at positive tolerance}\label{sec:positive_tol}
We now allow the same positive tolerance at every permitted ratio. In the weighted problem put
\[
 \LL_S(\rho,r,\kappa)=-2\log\W_{S}(\rho,r,\kappa),\qquad
 d_{S}(\rho,\eta;\kappa)=\inf\{r\ge1:\LL_S(\rho,r,\kappa)\le\eta\}.
\]
Thus $d_S(\rho,\eta;1)=d_S(\rho,\eta)$. The parameter $\kappa$ bounds the distortion in the frame inequality. The tolerance $\eta$ applies to the logarithmic volume loss. A positive tolerance need not give a frame at the prescribed ratio.

\begin{thm}[Uniform stability at positive volume tolerance]\label{uniformtol}
Let $|S|=|S'|=1$ and $\rho>0$. For every fixed $\eta>0$,
\begin{equation}\label{uniformall}
 \displaystyle
 \sup_{\kappa\ge1}|d_{S}(\rho,\eta;\kappa)-d_{S'}(\rho,\eta;\kappa)|
 \le C_{\rho,\eta}|S\triangle S'|^{1/3}.
\end{equation}
For each $\kappa\ge1$, $d_S(\rho,\eta;\kappa)\uparrow\D(\kappa)$ as $\eta\downarrow0$.
\end{thm}

\begin{proof}
The pointwise limit follows from Theorem~\ref{main}. Every budget strictly below $\D(\kappa)$ has positive loss, and every budget at or above a finite threshold has zero loss.

For \eqref{uniformall}, keep $M$ from Proposition~\ref{tol}. With $1\le r\le M$ and $0\le s\le1$, the mixing argument used there gives
\[
 \LL_S(\rho,(1-s)r+sM,\kappa)
 \le (1-s)\LL_S(\rho,r,\kappa)+s\LL_{S}(\rho,M).
\]
Indeed, use a near-optimal transformation $X$ at budget $r$ and the identity at $M$. The two trace normalizations force the singular values of $X$ to bracket one. Hence the block diagonal transformation has squared condition number at most $\kappa$, and \eqref{tiles} applies. The use of an ordinary design for the second budget is what makes the two transformations compatible.

Set $\varepsilon=|S\triangle S'|/2$. For $1\le\kappa\le K$, the loss changes by at most $\rho K\varepsilon$ under replacement of $S'$ by $S$. Start at any admissible budget $r\le M$ for $S'$ and mix with the ordinary design at $M$, whose loss is at most $\eta/2$. Take the infimum over $r$ and interchange $S$ and $S'$. For $\kappa\ge K>1$ use $1\le d_{S}(\rho,\eta;\kappa)\le\D(\kappa)$ and \eqref{upper}. The left side of \eqref{uniformall} is therefore bounded by
\[
 \max\left\{(M-1)\frac{\rho K\varepsilon}{\eta/2+\rho K\varepsilon},
                    \frac{4\sqrt K}{(\sqrt K-1)^2}\right\}.
\]
For $\varepsilon>0$ take $K=4\varepsilon^{-2/3}$. For $\varepsilon=0$ the curves coincide.
\end{proof}

Theorem~\ref{cont} controls the volume uniformly over budgets for each fixed $\kappa$. Theorem~\ref{uniformtol} controls the required budget uniformly over $\kappa$ for each fixed positive tolerance. The distinction matters for the moving bands. At $h=1/2-u$ the ordinary loss at critical density is at most $\rho u$. Any fixed $\eta>0$ therefore permits budget one for small enough $u$. What happens if we insist on zero loss first? Part~II computes the exact cost and returns to this question in Section~\ref{sec:limits}.

\clearpage
\paperpart{Part II}{\titlePartTwo}

\section{Folding and the two optimal sampling costs}\label{sec:bands}
The two-channel interpolation formula of Kohlenberg \cite{Kohlenberg} and the construction of Seip \cite[Section~2]{Seip} give explicit bases. Belov and Mironov \cite{BM} study conditions on a prescribed system. Here we optimize over both the frequencies and the weights as the gap varies.

Write $\Dc_h=\Dc_{S_h}$ and $\Dc_h^{\un}=\Dc_{S_h}^{\un}$ for the spectrum in \eqref{model}. Its occupied bandwidth is one for every $h$. In units of one band length, the distance between the two left endpoints is
\[
 t=1+2h=m+\theta,\qquad m=\lfloor t\rfloor,\qquad 0\le\theta<1 .
\]
We call $\theta=0$ an alignment. On folding $2S_h$ modulo one, almost every point has two lifts. Their separation is $m$ on a fraction $1-\theta$ of the unit interval and $m+1$ on the rest. The two separations impose competing phase conditions. At alignment only one condition remains.

\subsection{Sampling at the two endpoints}
Kozma, Nitzan and Olevskii \cite[p.~2013]{KNO} asked whether two intervals of total length one in $[0,2]$ admit exponential bases with uniform Riesz bounds. They singled out the limit $h\downarrow0$. Their example $[0,2]\cup[3,5]$ is $4S_{1/4}$ up to endpoints. Their Riesz constant bounds both $\beta$ and $1/\alpha$ for unscaled exponentials. We use $\beta/\alpha$, which is unchanged by a common rescaling.

\begin{thm}[Degradation and recovery]\label{bands}
The two curves have the same isometric cost $\ri(S_h)=\ri^{\un}(S_h)$ and the same critical ratio $\kb(S_h)=\kb^{\un}(S_h)$. Their values are
\begin{equation}\label{bandsboth}
 \Dc_h(1)=1+\frac{\theta}{m+1},\qquad
 \kb(S_h)=\begin{cases}
 1,&\theta=0,\\[1pt]
 K_m=\dfrac{1+s_m}{1-s_m},\quad s_m=\sin\dfrac{\pi}{4m+2},&0<\theta<1 .
 \end{cases}
\end{equation}
If $0<\theta<1$ and $p=\dist(h,\frac12\Z)=\min(\theta,1-\theta)/2$, then
\begin{equation}\label{bandsbounds}
 1+\frac p m\le \Dc_h(\kappa)\le \Dc^{\un}_h(\kappa)\le1+\frac{\theta}{m+1}
 \quad(1\le\kappa<K_m).
\end{equation}
At and above $\kb(S_h)$ a common-weight basis attains density one. At alignment the whole curve is one.
\end{thm}
Figure~\ref{fig:bands} shows the isometric excess $\Dc_h(1)-1$ and the basis ratio $\kb(S_h)$ from \eqref{bandsboth}. The excess rises linearly on each half-open strip and drops to zero at its right edge. The ratio for a basis is constant on the open strip. It returns to one at a single point before jumping to a smaller plateau. In particular the ordinary condition number of an optimal basis is $\sqrt3$ everywhere on $0<h<1/2$.

The constructions below give both upper bounds. Section~\ref{sec:isoall} proves the isometric lower bound. Section~\ref{sec:angles} rules out every density below $1+p/m$ whenever $\kappa<K_m$ off alignment.

\subsection{Two explicit sampling systems}
Work on $E=2S_h=[0,1)\cup[t,t+1)$. Its critical density is two. Put $b=(t+1)/(m+1)$. Since $1\le b$ and $mb\le t$, we have
\[
 E\subset[0,b)\cup[mb,(m+1)b).
\]
Fourier series on $[0,b)$ and the two orthogonal fiber directions $(1,\pm1)$ give a Fourier basis on the enlarged set at $b^{-1}(\Z+\{0,1/(2m)\})$. Restrict and scale back to obtain on $S_h$ a Parseval sampler of density $b$ with sites $(2/b)(\Z+\{0,1/(2m)\})$ and common mass $1/b$. At alignment the containing set coincides with $E$.

To spend no extra samples, fold $E$ modulo one. The two lifts of a point in $[0,1)$ are separated by $j=m$ or $m+1$ on proportions $1-\theta$ and $\theta$. For sites $\Z+\{-u/2,u/2\}$ with weight $1/2$ on $E$, Fourier series yield the Gram matrix on each pair
\[
 \begin{pmatrix}1&\cos(\pi ju)\\\cos(\pi ju)&1\end{pmatrix}.
\]
For the two matrices and the corresponding dual systems see Frederick and Yacoubou Djima \cite[Section~2]{FYD}. When $\theta>0$, taking $u=1/(2m+1)$ balances the two off-diagonal entries at $\pm s_m$. The fiber maps are invertible, so this is a basis. After scaling back the sites are $2\Z+\{-u,u\}$ with unit weights. At alignment use $u=1/(2m)$ instead.

\lead{Periodic sampling on a union of cells.}
We record the calculation for later use. Suppose $S=a(J+[0,1))$ for a finite set $J\subset\Z$ and $a>0$. Choose distinct phases $\theta_\nu$ modulo one and positive masses $b_\nu$. Use

\[
 \Lambda=\bigcup_\nu a^{-1}(\Z+\theta_\nu),\qquad w_\lambda=b_\nu/a
     \quad\text{on coset }\nu .
\]
For $F(x)=(f(x+ja))_{j\in J}$, Parseval on $[0,a)$ gives
\[
 Q_\sigma(f)=\int_0^a F(x)^*G F(x)\,dx,\qquad
 G_{ij}=\sum_\nu b_\nu e^{2\pi i(i-j)\theta_\nu}\quad(i,j\in J).
\]
The extra factor $\exp(-2\pi\ii\theta_\nu x/a)$ on each fiber has modulus one. Thus $k$ distinct phases have density $ka$, with squared bounds given by the extreme eigenvalues of $G$.

\section{Isometry at every separation}\label{sec:isoall}

For $0<h<1/2$ the overlap displacements already fill the difference interval of the convex hull, giving $\Dc_h(1)=1+h$ by \cite[eq.~(5.1)]{Huang}. For $h>1/2$ a gap opens in the set of displacements. The upper bound for isometry in \eqref{bandsboth} came from embedding the bands in a larger spectral set. We prove that no positive choice of weights improves on restriction from that set. We work on $E=2S_h$ and use the unit shift within the two bands. At alignment the lower bound is the critical density. Throughout the nontrivial case we allow every $m\ge1$ and $0<\theta<1$.

Suppose the density on $E$ is less than $2+2\theta/(m+1)$. Each of $m+1$ changes of the two bands can remove at most the excess over density two from a common subspace of initial dimension rate just below $2\theta$. After localization and passage to a limit, a surviving vector would have $m+2$ representations. We exclude it by following the two components of its Fourier response through the shifts. The proof treats irrational and rational $t$ together.

\subsection{A common vector forced by low density}
Write $T_a f(x)=f(x-a)$ and $\mu=\sum_{\lambda\in\Lambda}w_\lambda\delta_\lambda$ for an isometric sampling measure on $E$. For a compactly supported two-component input $f=(f_1,f_2)^\top$, define
\[
 \J_\mu f(\lambda)=\widehat f_1(\lambda)+\ee^{-2\pi\ii t\lambda}\widehat f_2(\lambda).
\]
This is an isometry into $L^2(\mu)$ on inputs supported in any common interval of length one, by translation. The operator is bounded on each fixed bounded support by subdivision. Testing modulations of $\one_{[0,1)}$ shows $\sup_u\mu([u,u+1])<\infty$, since $|\widehat{\one}_{[0,1)}|$ is bounded below on $[-1/2,1/2]$.

\lead{Claim.}
Suppose $0<\theta<1$ and $D^-(\Lambda)<2+2\theta/(m+1)$. There exist a positive translation-bounded measure $\nu$ with the same isometry, a number $0<l<\theta$ and nonzero vectors $f_0,\ldots,f_{m+1}\in L^2([0,l];\C^2)$ such that
\begin{equation}\label{common}
       \J_\nu T_j f_j=y\quad (0\le j\le m+1),\qquad \norm y_{L^2(\nu)}>0.
\end{equation}
The limit measure need not be discrete.

\lead{Simultaneous localization.}
Choose $0<a<\theta$ with $2a>(m+1)(D^-(\Lambda)-2)$. Take windows $W=[u,u+R)$ with $R\to\infty$ and $N=\#(\Lambda\cap W)=(D^-(\Lambda)+o(1))R$. Let $\Pi$ cut outputs down to $W$. Use the intervals
\[
 I_j=[j,j+a)\quad(0\le j\le m+1),\qquad
 K_j=[j+a,j+1)\quad(0\le j\le m).
\]
For each interval $I$ and each component take the normalized modes $|I|^{-1/2}\one_I(x)\ee^{2\pi\ii kx/|I|}$ with $k/|I|\in W$. Their total squared output norm outside $W$ is $O_I(\log(2+R))$. Indeed the squared sinc decay and unit-interval mass bound give an exterior tail bounded by $C_I/(1+\operatorname{dist}(k/|I|,\partial W))$ per mode. Discard the eigenvectors of the exterior energy form with eigenvalue above $R^{-1/2}$. This leaves a space $F_I$ of dimension $2|I|R-o(R)$ on which the exterior operator norm is at most $R^{-1/4}$. These bounds hold simultaneously for this fixed finite list.

\lead{Counting.}
Put $H_j=\Pi\J_\mu F_{I_j}$ and $L_j=\Pi\J_\mu F_{K_j}$. The pairs $H_j,L_j$ and $L_j,H_{j+1}$ are asymptotically orthogonal in operator norm. Indeed each input pair fits in one unit interval, and deleting the exterior changes the Gram operator by $O(R^{-1/2})$. In particular $\dim(L_j+H_{j+1})=2R-o(R)$, giving $D^-\ge2$. The same single-interval count gives this bound when $\theta=0$.

Starting with $y_0\in H_0$, impose $y_j\in L_j+H_{j+1}$ and take $y_{j+1}$ to be the $H_{j+1}$ component in this direct sum. Each step imposes at most $N-2R+o(R)$ linear conditions on the remaining initial vectors. Since $\dim H_0=2aR-o(R)$, some unit $y_0$ survives all $m+1$ steps.

\subsection{Passing to exact representations}
Write $y_j=z_j+y_{j+1}$ with $z_j\in L_j$. Near orthogonality first bounds both terms by $2\norm{y_j}$ for large $R$. Pairing the identity with $z_j$ and using near orthogonality to both $H_j$ and $H_{j+1}$ then gives $\norm{z_j}=o(1)\norm{y_j}$. The number of steps is fixed. Thus $y_j=y_0+o(1)$ in norm. Lift $y_j$ to $F_{I_j}$, then shift the input back by $j$. Restoring the exterior outputs costs $o(1)$ in norm by the simultaneous localization estimate. The resulting $g_{j,R}$ are supported in $[0,a]$ and satisfy
\begin{equation}\label{approx}
 \norm{g_{j,R}}_2=1+o(1),\qquad
 \sum_{j=1}^{m+1}\norm{\J_\mu T_j g_{j,R}-\J_\mu g_{0,R}}_{L^2(\mu)}^2=o(1).
\end{equation}

\lead{Keeping a nonzero limit.}
Choose $\eta>0$ with $l=a+\eta<\theta$ and $\phi\in C_c^\infty(0,\eta)$ with $\norm\phi_2=1$. For $v\in\R$ put $\mu_v(B)=\mu(B+v)$. Define
\[
 h_{j,v}(x)=\ee^{-2\pi\ii jv}
 \begin{pmatrix}1&0\\0&\ee^{-2\pi\ii tv}\end{pmatrix}
 \left[\phi*(\ee^{-2\pi\ii v(\cdot)}g_{j,R})\right](x).
\]
Each input has support in $[0,l]$. The two phases account for the translation by $j$ and the offset $t$ of the second band. Direct Fourier transformation gives
\[
 (\J_{\mu_v} T_j h_{j,v})(\lambda)
 =\widehat\phi(\lambda)(\J_\mu T_j g_{j,R})(\lambda+v).
\]
In particular the same output multiplier works for all $m+2$ representations.

Let $M(v)=\sum_j\norm{h_{j,v}}_2^2$, $B(v)=\sum_j\norm{h_{j,v}}_{H^1}^2$, and $E(v)$ be the sum of squared discrepancies in \eqref{approx} for $h_{j,v},\mu_v$. Plancherel and integration in $v$ give
\[
 \int M(v)\dd v=m+2+o(1),\qquad
 \int B(v)\dd v=O_\phi(1),\qquad
 \int E(v)\dd v=o(1).
\]
For example, the integral of $E$ is the sum in \eqref{approx} by $\int |\widehat\phi(\xi-v)|^2\dd v=1$ for each $\xi$. For the derivative use $\phi'$ in place of $\phi$. Choose $b_R\to\infty$ slowly enough that $b_R\int E=o(1)$. By averaging there is $v_R$ with $M(v_R)>0$ and
$B(v_R)+b_R E(v_R)\le C M(v_R)$ for a fixed $C$. Divide all these inputs by $\sqrt{M(v_R)}$.

\lead{Compactness.}
Take a subsequence with all normalized inputs converging strongly in $L^2$ to $f_j$, by compactness on a bounded interval, and $\mu_{v_R}\to\nu$ vaguely by the uniform mass bound. Every translate $\mu_v$ satisfies the original isometry by modulation and the same relative phase adjustment. The limit $\nu$ preserves the isometry on unit intervals by testing smooth inputs, using rapid Fourier decay for the tails, and then density. Strong convergence on fixed compact supports implies uniform convergence of Fourier transforms. In formulas, for every nonnegative $\chi\in C_c(\R)$ we obtain
\[
 \int \chi\,|\J_\nu T_j f_j-\J_\nu f_0|^2\dd\nu
 \le \norm{\chi}_\infty \limsup_R E(v_R)/M(v_R)=0.
\] This proves the identities in \eqref{common}. Since $\sum_j\norm{f_j}_2^2=1$ and all outputs coincide isometrically, every input is nonzero.

\subsection{The response to a unit shift}
Let $\nu$ be any translation-bounded positive measure with the stated isometry. For an output $y\in L^2(\nu)$ the adjoint response is locally square integrable, since $\J_\nu$ is bounded on each bounded support. In distributions it has the form
\begin{equation}\label{response}
 \J_\nu^*y(x)=\binom{a_y(x)}{a_y(x+t)},\qquad
 a_y(x)=\int \ee^{2\pi\ii\lambda x}y(\lambda)\dd\nu(\lambda).
\end{equation}
The Gram operator is convolution by the matrix distribution
\[
 C(x)=\int \ee^{2\pi\ii\lambda x}
 \begin{pmatrix}1&\ee^{-2\pi\ii t\lambda}\\
 \ee^{2\pi\ii t\lambda}&1\end{pmatrix}\dd\nu(\lambda).
\]
By polarization on any unit interval, $C=I\delta_0$ on $(-1,1)$. Indeed the convolution kernel of $\J_\nu^*\J_\nu-I$ vanishes on each such interval squared, and their difference coordinates cover $(-1,1)$. Consequently
\[
 C=I\delta_0+C_++C_-,\qquad
 \supp C_+\subset[1,\infty),\qquad C_-(x)=C_+(-x)^* .
\]
Define $M(z)=\operatorname{Lap} C_+(z)$ on $\Hp=\{\Re z>0\}$, with Laplace kernel $\ee^{-zx}$. The support gap makes this transform well defined by a smooth cutoff.

\lead{Contractivity.}
For $z=\sigma+\ii\tau\in\Hp$,
\begin{equation}\label{poisson}
 I+M(z)+M(z)^*=\int\frac{2\sigma}{\sigma^2+(\tau-2\pi\lambda)^2}
 \begin{pmatrix}1&\ee^{-2\pi\ii t\lambda}\\
 \ee^{2\pi\ii t\lambda}&1\end{pmatrix}\dd\nu(\lambda)\succeq0 .
\end{equation}
This is Fourier inversion with $\ee^{-\sigma|x|-\ii\tau x}$. To justify the corner at zero, convolve this test with a smooth approximate identity. The Fourier integrands are dominated by a constant times the displayed integrable kernel, and the only distribution near zero is $I\delta_0$.

Thus $\Re(I+M)\succeq I/2$. The matrix $U=M(I+M)^{-1}$ is contractive, since $(I+M)^*(I+M)-M^*M\succeq0$. In fact
\begin{equation}\label{unitdelay}
 V(z)=\ee^z U(z)\quad\text{is analytic and contractive on }\Hp .
\end{equation}
For $0<\epsilon<1/2$, cut off $C$ by a smooth function zero up to $1-\epsilon$ and one from $1$ on. The Fourier transform of the cutoff times $\ee^{-\sigma x}$ is bounded for $\sigma\ge1$ by $C_\epsilon(1+\sigma)^2\ee^{-(1-\epsilon)\sigma}/(1+|\xi|^2)$ by integration by parts. Summing this bound against $\nu$ on unit intervals gives $\|M(\sigma+\ii\tau)\|\le C'_\epsilon(1+\sigma)^2\ee^{-(1-\epsilon)\sigma}$ uniformly in $\tau$. As $\norm{(I+M)^{-1}}\le2$, the matrix $\ee^{(1-2\epsilon)z}U$ tends uniformly to zero as $\sigma\to\infty$. Apply the three-lines theorem to each scalar matrix element between unit vectors on strips $b\le\sigma\le B$. For large $B$ the right boundary bound is at most one. The left boundary bound is $\ee^{(1-2\epsilon)b}$ since $\norm U\le1$. Sending $b\downarrow0$ bounds the norm by one. Let $\epsilon\downarrow0$.

The factor $\ee^z$ removes the unit delay in the transform. The diagonal entries of $C$ coincide. The same holds for $M$ and, by the two-by-two inverse formula, for $V$. These arguments only use translation boundedness and isometry.

\subsection{Two equations for a common vector}
Assume \eqref{common}, with $0<l<\theta$. Let $p=\J_\nu^* y$ and put $F_j=\operatorname{Lap} f_j$, entire vector functions. For $x\ge0$ the $j$th representation gives
\begin{equation}\label{causal}
 p(j+x)=f_j(x)+(C_+*f_j)(x).
\end{equation}
Indeed $C_-*f_j$ ends at $l-1<0$, and $C_+*f_j$ starts at $1$. All convolution statements hold in distributions, hence locally in $L^2$ by the adjoint bound. For $j\le m$ compare \eqref{causal} from $x=1$ onward with the next representation. Taking Laplace transforms gives
\[
 M F_j=\ee^{-z}(I+M)F_{j+1},\qquad F_{j+1}=V F_j .
\]
In particular $F_{m+1}=V^{m+1}F_0$.

\lead{The offset between the components.}
Write $d=m+1-t=1-\theta>0$ and let $e_1,e_2$ be the standard columns. The first component of $p$ vanishes on $(m+l,m+1)$ by \eqref{causal}. As $t=m+\theta>m+l$, the identity $p_2(x)=p_1(x+t)$ in \eqref{response} yields
\[
 e_2^\top (I+M) F_0=\ee^{-dz}e_1^\top(I+M) F_{m+1}.
\]
Restricting this same time-domain identity to $0\le x<1$ gives
\[
 e_2^\top F_0=\ee^{-dz}e_1^\top F_{m+1}.
\]
Here the two direct inputs have supports in $[0,l]$ and $[d,d+l]$, both inside the first unit interval. The delayed convolution terms are absent there.

\lead{A common eigenvector.}
Define the row $L=e_2^\top-\ee^{-dz}e_1^\top V^{m+1}$. Since $V$ commutes with $I+M$, the two identities give
\[
 LF_0=0,\qquad L(I+M)F_0=0 .
\]
The second entry of $L$ cannot vanish because $\norm{\ee^{-dz}V^{m+1}}<1$. Thus $\ker L$ is a line. Wherever $F_0\ne0$, this line is preserved by $I+M$ and its inverse, hence by $V$. Analytic continuation extends the conclusion to every $z\in\Hp$.

\subsection{The positive delay is impossible}
Write
\[
 V=\begin{pmatrix}A&B\\ C'&A\end{pmatrix},\qquad
 \ker L=\operatorname{span}\binom{1}{\zeta},\qquad
 \zeta=\frac{\ee^{-dz}(V^{m+1})_{11}}{1-\ee^{-dz}(V^{m+1})_{12}} .
\]
The eigenvalue on this line is $\lambda=A+B\zeta$. It is analytic and $|\lambda|\le1$. Evaluating $L$ on its kernel and using the eigenvector equation gives
\begin{equation}\label{rho}
       \zeta=\ee^{-dz}\lambda^{m+1},\qquad F_1=\lambda F_0 .
\end{equation}
Since the diagonal entries of $V$ coincide, the other eigenvalue is
\[
 2A-\lambda=\lambda Q,\qquad
 Q(z)=1-2\ee^{-dz}\lambda(z)^m B(z).
\]
This factorization is valid also at zeros of $\lambda$. In particular $|\lambda Q|\le1$ and $|Q|\le3$ throughout $\Hp$.

\lead{Norm conservation.}
From $F_1=\lambda F_0$ we have $\norm{F_1(\ii\tau)}\le\norm{F_0(\ii\tau)}$ by continuity of the entire transforms. The original inputs have equal nonzero norms by \eqref{common}. Plancherel therefore gives equality on the imaginary axis. Except at isolated zeros of $F_0$, it follows that $|\lambda(z)|\to1$ as $z$ approaches that axis. Thus $\limsup|Q(z)|\le1$ there except on a null set. A bounded analytic function with this boundary bound satisfies $|Q|\le1$ in $\Hp$. For example, map the disk to the half-plane with its center at any prescribed point and use the circular mean inequality and boundedness.

\lead{Rigidity at infinity.}
On the positive real axis,
\[
             |1-Q(x)|\le 2\ee^{-dx}.
\]
If $Q$ were nonconstant, the Schwarz lemma applied in the half-plane with base point $1$ would imply, for $x\ge1$,
\[
 \left|\frac{Q(x)-Q(1)}{1-\overline{Q(1)}Q(x)}\right|
 \le\frac{x-1}{x+1},\qquad
 1-|Q(x)|\ge\frac{1-|Q(1)|}{x}.
\]
In fact with $a=|Q(1)|$ and $b=(x-1)/(x+1)$ the first inequality gives $|Q(x)|\le(a+b)/(1+ab)$, which implies the second. The exponential estimate contradicts it because $d>0$. Hence $Q\equiv1$.

By \eqref{rho}, $\lambda$ is not identically zero. Thus $B\equiv0$, and the eigenvector equation yields $C'=B\zeta^2\equiv0$. The matrix $V$ is scalar. So are $U=\ee^{-z}V$ and $M=(I-U)^{-1}U$. Uniqueness of the Laplace transform now makes $C_+$ scalar, hence also $C_-$. This is impossible. The upper right entry of the full Gram distribution is the translate by $t$ of its diagonal entry, so it equals $\delta_t$ in a neighborhood of $t$.

We have excluded every nonzero common vector in \eqref{common}. The counting and localization steps give $D^-(\Lambda)\ge2+2\theta/(m+1)$ on $E$. Scaling back and using the construction proves the isometric assertion of Theorem~\ref{bands}.\hfill$\square$

\section{Angular transport and the loss of Gram volume}\label{sec:angles}
The preceding proof used exact orthogonality. To obtain the optimal basis ratio we quantify the angle that a change of the sampled bands allows. The same estimate controls the whole critical-volume profile. Write
\[
 \omega(\kappa)=\arcsin\frac{\kappa-1}{\kappa+1},\qquad
 \st=\frac{\pi}{4m+2},\qquad \delta=[\st-\omega(\kappa)]_+.
\]
Abbreviate $\omega=\omega(\kappa)$ and $s=\sin\omega$. For either $\star=\wt,\mul$ set $\LL^\star_{S_h}(\rho,r,\kappa)=-2\log\W^\star_{S_h}(\rho,r,\kappa)$, keeping the choice fixed. Recall $p=\min(\theta,1-\theta)/2$.
\begin{thm}[Quadratic loss]\label{angularloss}
If $0<\theta<1$, then for every $r,\kappa\ge1$ and fixed $\rho>0$,
\begin{equation}\label{quadratic}
 c_\rho[p-m(r-1)]_+\delta^2
 \le \LL^\star_{S_h}(\rho,r,\kappa)\le C_\rho p\delta^2
\end{equation}
with positive constants depending only on $\rho$. In particular, at critical density
\[
 1-\W^\star_{S_h}(\rho,1,\kappa)\asymp_\rho p[K_m-\kappa]_+^2 .
\]
\end{thm}
Since $1<K_m\le3$, the derivative of $\omega$ is bounded above and below by positive constants on $[1,3]$. This gives the last assertion from \eqref{quadratic}. For $\kappa<K_m$ the lower bound forbids every budget $r<1+p/m$ by Theorem~\ref{main}. Together with the explicit common-weight basis this proves the remaining assertions of Theorem~\ref{bands}. We now establish \eqref{quadratic}.

\subsection{Matching the more frequent separation}
For integer $N$ choose $k\le\lfloor rN\rfloor$ distinct sites $x_i\in[0,N)$ with positive weights of sum $N$. For measurable $E$ write
\[
 G_E=\int_E z(t)z(t)^*\dd t,\qquad
 z(t)=(\sqrt{w_i}\ee^{-2\pi\ii x_i t})_{i=1}^k,\qquad G=G_{S_h}.
\]
For an invertible matrix $X$ with $\cond_2(X)^2\le\kappa$ and $\tr(XGX^*)=N$, set
\[
 \lloss=\log(1+\rho)-\frac1N\log\det(I+\rho XGX^*),
 \qquad \LL^\star_{S_h}(\rho,r,\kappa)=\lim_{N\to\infty}\inf_{x,w,X}\lloss .
\]
For the upper bound it suffices by monotonicity to treat $r=1$ and $1\le\kappa\le\ks$. Take $N=2n$ and the first $n$ nonnegative sites of each coset of $2(\Z+\{0,\tau\})$ with unit weights, where
\[
 \frac1{2(m+1)}\le\tau\le\frac1{2m},\qquad
 x=\pi(1/2-m\tau),\quad y=\pi((m+1)\tau-1/2).
\]
Folding $2S_h$ modulo one gives separations $m,m+1$ on proportions $1-\theta,\theta$. The two fiber eigenvalues are $1\pm\sin x$ and $1\pm\sin y$, respectively. Indeed each of the two lifts $t$ contributes half the outer product of $(1,\ee^{-2\pi\ii\tau t})^\top$ with itself. The Gram matrix compresses this multiplier to $n$ consecutive Fourier modes in each coordinate.

The phases satisfy $(m+1)x+my=\pi/2$. Set the more frequent error equal to $\omega$ and call the other one $\chi$. This is feasible, and
\[
 0\le\chi-\omega\le\frac{2m+1}{m}(\st-\omega)\le3\delta .
\]
For the eigenvalues $\lambda_i$ of $G$ and $I_s=[1-s,1+s]$, scalar Jensen on each compression eigenvector, followed by summation of the Fourier modes, gives
\[
 \frac1N\sum_i \di(\lambda_i,I_s)^2
 \le 2p\,(\sin\chi-s)^2\le18p\delta^2 .
\]
Here the normalized trace of the compressed squared distance function is half the integral of the two-dimensional fiber trace.

\lead{Restoring the trace.}
Let $h_i$ be the nearest point to $\lambda_i$ in $I_s$. In the Gram eigenbasis choose $X$ proportional to $\operatorname{diag}(h_i^{-1/2})$. Its squared condition number is at most $\kappa$. The numbers $v_i=\lambda_i/h_i$ have mean $\bar v\ge1/(1+s)\ge2/3$. After normalization the eigenvalues are $v_i/\bar v$. Their mean squared distance to one is at most
\[
 \frac{1}{N\bar v^2}\sum_i(v_i-1)^2
 \le\frac9N\sum_i\di(\lambda_i,I_s)^2 .
\]
Taylor's formula for $\log(1+\rho t)$ on $t\ge0$ now gives the upper bound, since a common-weight design is admissible in both classes. At $\kappa=\ks$ the choice is $\tau=1/(2m+1)$ and both phases equal $\st$.
\subsection{Spectral loss controls excess angles}
For the lower bound assume $1\le\kappa<\ks\le3$. Pad the matrices to $M=\lfloor rN\rfloor$ rows by zeros and extend $X$ by the identity. Its extreme singular values bracket one because of the two trace constraints. Write $a=\norm{X}^{-2}$, so $1/3\le a\le1$, and write $\lambda_i,\nu_i$ for the decreasing eigenvalues of $G,XGX^*$. The min--max principle gives
\[
                       a\nu_i\le\lambda_i\le\kappa a\nu_i.
\]

\lead{Effective ranks.}
For every fixed interval $I$, the matrix $G_I$ has a positive rank-at-most-$\lfloor |I|N\rfloor$ approximation from below with trace error $o(N)$ uniformly over the design. Expand $z(t)$ on $I$ in normalized Fourier modes. Retain the coefficient vectors with centers in $[-\sqrt N,N+\sqrt N]$. The squared sinc tail per coordinate is $O_I(w_i/\sqrt N)$ and the number retained is $|I|N+O_I(\sqrt N)$. Trim the smallest eigenvalues to the indicated rank at cost $o(N)$. This also works for any fixed finite partition by summing the approximations. Consequently $\sum_{i>N}\nu_i=o(N)$. With $b=\rho/(1+\rho)$ and $\psi(t)=t-\log(1+t)$ we get
\[
 \lloss=\frac1N\sum_{i\le N}\psi(b(\nu_i-1))+o(1),\qquad
 \sum_{i\le N}\min(1,|\nu_i-1|)^2\le C_\rho N\lloss+o(N).
\]

\lead{Two groups of columns.}
Suppose $B=[B_1\ B_2]$ has full column rank $n=N-O(1)\le N$ and $BB^*$ differs from a unitary conjugate of $G$ by $o(N)$ in trace norm. For $0<t<1/4$ let $q_B(t)$ count the eigenvalues of $B^*B$ outside
$[a(1-t),\kappa a(1+t)]$. Then
\begin{equation}\label{qcount}
 \int_0^{1/4}2tq_B(t)\dd t\le C_\rho N\lloss+o(N).
\end{equation}
Indeed the ordered eigenvalues differ from the first $n$ values $\lambda_i$ by $o(N)$ in summed absolute value. A violation requires $|\nu_i-1|>t/2$ or an eigenvalue displacement exceeding $at/2$. Integrating these counts gives \eqref{qcount}.

Let $U=\ran B_1$, $K=\ran B_2$ and $\sin\varphi_i$ be the singular values of $P_K|_U$, padded by zeros on $U$. In each coordinate group separately restrict to the good spectral subspace of $B^*B$. This costs at most $q_B(t)$ dimensions per group. On their sum the squared bounds have ratio at most $\kappa(1+t)/(1-t)$. Thus absolute inner products between normalized images of the two groups are at most $(s+t)/(1+st)\le s+t$. To see this choose phases and compare the sum and difference of the two normalized images, whose preimages are orthogonal. By the singular value variational principle at most $2q_B(t)$ singular values exceed $s+t$. Integrate this count and use $\arcsin u-\arcsin s\le C(u-s)$ for $0\le s\le1/2$, $s\le u\le1$. It follows that
\begin{equation}\label{angular}
                   \sum_i(\varphi_i-\omega)_+^2
                      \le C_\rho N\lloss+o(N).
\end{equation}
The truncation at $1/4$ in \eqref{qcount} costs only an absolute factor since every singular value is at most one.

\subsection{Transport through the translated intervals}
\lead{An isometry to the orthogonal complement.}
For the pair $U,K$ above use an orthonormal basis $u_i$ of right singular vectors of $P_K|_U$. As $U\cap K=\{0\}$,
\[
 Vu_i=\frac{(I-P_K)u_i}{\cos\varphi_i}
\]
defines an isometry $U\to K^\perp$. The real angle between $u_i$ and $Vu_i$ is $\varphi_i$ and their planes are mutually orthogonal. Rotate instead by $\min(\varphi_i,\omega)$ in these planes to obtain an isometry $V_0$, keeping fixed directions unchanged. Thus $\angle(y,V_0y)\le\omega$ for every unit vector in $U$, where the angle uses the real part of the inner product. For any orthonormal family $(y_l)$ in $U$ we get
\begin{equation}\label{rot}
 \sum_l [\angle(y_l,Vy_l)-\omega]_+^2
 \le(\pi/2)^2\norm{V-V_0}_{\HS}^2
 \le C_\rho N\lloss+o(N).
\end{equation}
Indeed angular distance on the unit sphere is at most $\pi/2$ times chordal distance, and each squared chord is bounded by the squared angle in \eqref{angular}.

\lead{Shared pieces.}
For $0\le i\le m$ let $E_i=S_h+i/2$, let $U_i$ consist of the two initial pieces of length $p$, and put $B_i=E_i\setminus U_i$. We have
\[
 E_i+p=B_i\sqcup U_{i+1}\quad(i<m),\qquad
 Y=[1/2+h,1/2+h+p)\ \subset U_0\cap B_m.
\]
The inclusion uses $2p\le\theta,1-\theta$. For each piece take a column factor of its approximation above, splitting $B_m$ at both endpoints of $Y$. Reuse the same columns whenever a piece recurs, including $Y$. Use $\lfloor |I|N\rfloor$ columns for every component interval $I$. Perturb the finitely many distinct columns arbitrarily little to put them in general position, still reusing shared columns. Such perturbations exist by avoidance of finitely many vanishing minors and can have total trace error $o(N)$. The padded ambient space has dimension at least $N$. Each needed concatenation has at most $N$ columns and no repetitions within itself.

Denote their spans by $\U_i,\mathcal B_i,\mathcal Y$. Each pair $(\U_i,\mathcal B_i)$ and $(\U_{i+1},\mathcal B_i)$ for $i<m$, as well as $(\U_m,\mathcal B_m)$, satisfies the hypotheses of the preceding subsection. Indeed its matrix times its adjoint approximates a translated Gram matrix, hence a unitary conjugate of $G$. For step $i$ take the two isometries
\[
 V_i:\U_i\to\mathcal B_i^\perp,\qquad V_i':\U_{i+1}\to\mathcal B_i^\perp .
\]
Starting in $\mathcal Y$, impose $V_i y_i\in\ran V_i'$ and set $y_{i+1}=(V_i')^{-1}V_i y_i$ on that subspace. Each step costs at most
\[
 \dim\mathcal B_i^\perp-\dim\U_{i+1}=M-N+O(1)
\]
linear conditions and preserves inner products. After $m$ steps the surviving space has dimension
$d\ge pN-m(M-N)-O_m(1)$. Transport an orthonormal basis of it. At the end apply the last isometry $V_m:\U_m\to\mathcal B_m^\perp$. Each final vector is orthogonal to its initial vector since $\mathcal Y\subset\mathcal B_m$.

\lead{Adding the angular errors.}
There are $2m+1$ angular moves, including the final one. In an inverse move use the same angle as in the forward move for $V_i'$. For every surviving basis vector $l$ let $e_{l,k}$ be the positive part of the $k$th angle minus $\omega$. The triangle inequality gives
\[
 \sum_{k=1}^{2m+1}e_{l,k}\ge\frac{\pi}{2}-(2m+1)\omega
                      =(2m+1)\delta .
\]
By Cauchy--Schwarz, summing over $l$ and applying \eqref{rot} at each move,
\[
 d(2m+1)^2\delta^2
 \le (2m+1)\sum_{k,l}e_{l,k}^2
 \le (2m+1)^2\big(C_\rho N\lloss+o(N)\big).
\]
The factors cancel. First send $N\to\infty$ for fixed $h,r,\kappa$ along near-optimal designs. This proves the lower bound with a constant independent of $m,h,r,\kappa$. The proof also explains the factor $p$ in the volume and the factor $p/m$ in the density. The initial space has dimension asymptotic to $pN$, and each of the $m$ steps can remove at most $(r-1)N+O(1)$ dimensions.

\section{Exact plateaux and recovery near alignment}\label{sec:recovery}
The estimate in Section~\ref{sec:angles} has two consequences. It determines entire intervals of the curve when its lower bound matches a construction. It also measures how much volume has already been recovered when the exact density still exceeds one.

\subsection{The short-gap curve}
On the first open range $0<h<1/2$ we have $m=1$, $K_1=3$. By \eqref{quadratic} any $r<1+\min(h,1/2-h)$ leaves a strictly positive loss when $\kappa<3$. With the upper construction this gives
\begin{equation}\label{firstinterval}
 1+\min(h,1/2-h)\le \Dc_h(\kappa)\le \Dc^{\un}_h(\kappa)\le1+h
 \qquad(1\le\kappa<3).
\end{equation}

\begin{cor}[Short gaps, cf.\ {\cite[Theorem 1.2]{Huang}}]\label{plateau}
For $0<h\le1/4$ both curves are given by
\[
 \Dc_h(\kappa)=\Dc^{\un}_h(\kappa)=
 \begin{cases}1+h,&1\le\kappa<3,\\ 1,&\kappa\ge3.\end{cases}
\]
\end{cor}
Indeed the two sides of \eqref{firstinterval} coincide below three, and at three the two-coset basis is admissible. The whole cost of sampling the gap disappears in a single jump.

\subsection{Intermediate sampling densities}\label{sec:profiles}
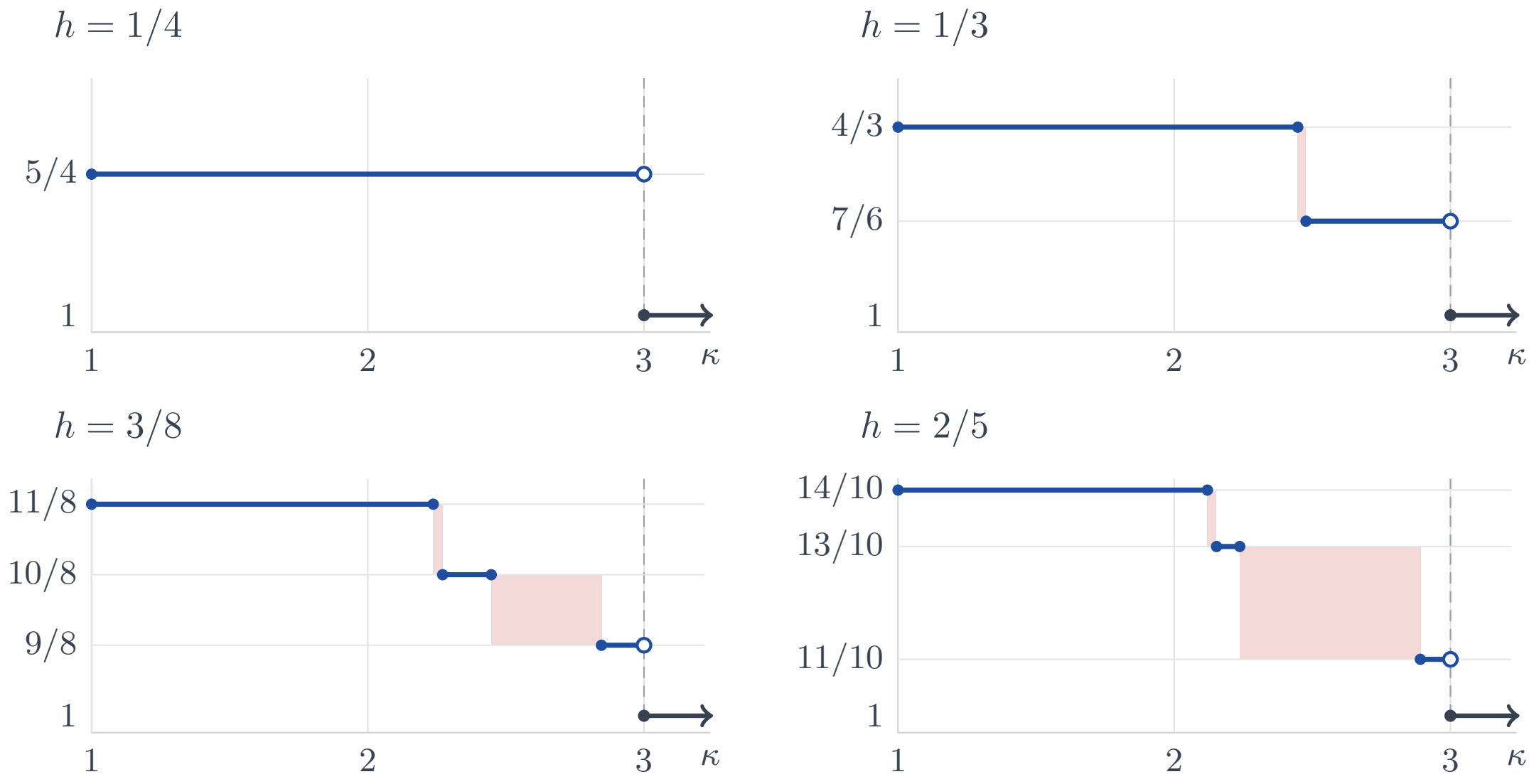
\begin{figure}[!ht]
\centering
\begin{tikzpicture}[x=2.57cm,y=5.25cm,font=\footnotesize]
\def\panel#1#2#3{%
 \begin{scope}[shift={(#1,#2)}]
 \node[anchor=west,ink,font=\small] at (-.19,.51) {$h=#3$};
 \draw[ink!24] (0,.42)--(0,-.03)--(2.24,-.03);
 \foreach \x/\lab in {0/1,1/2,2/3}{
  \draw[ink!15] (\x,-.03)--(\x,.42);
  \node[ink,below] at (\x,-.035) {$\lab$};}
 \node[ink,below] at (2.24,-.035) {$\kappa$};
 \draw[ink!50,densely dashed] (2,0)--(2,.42);
 \draw[ink,very thick,->] (2,0)--(2.25,0);
 \fill[ink] (2,0) circle(1.6pt);
 \node[left,ink] at (0,0) {$1$};
}
\def\level#1#2#3#4{%
 \draw[ink!13] (0,#3)--(2.22,#3);
 \node[left,ink] at (0,#3) {$#4$};
 \draw[pine,line width=1.35pt] (#1,#3)--(#2,#3);
 \fill[pine] (#1,#3) circle(1.5pt);
 \ifdim #2pt<2pt \fill[pine] (#2,#3) circle(1.5pt);
 \else \draw[pine,thick,fill=white] (2,#3) circle(1.8pt);\fi}
\def\unknown#1#2#3#4{\fill[clay!19] (#1,#3) rectangle (#2,#4);}
\panel{0}{.71}{1/4}
 \level{0}{2}{.25}{5/4}
\end{scope}
\panel{2.92}{.71}{1/3}
 \unknown{1.447}{1.477}{.1666667}{.3333333}
 \level{0}{1.447}{.3333333}{4/3}
 \level{1.477}{2}{.1666667}{7/6}
\end{scope}
\panel{0}{0}{3/8}
 \unknown{1.237}{1.271}{.25}{.375}
 \unknown{1.447}{1.846}{.125}{.25}
 \level{0}{1.237}{.375}{11/8}
 \level{1.271}{1.447}{.25}{10/8}
 \level{1.846}{2}{.125}{9/8}
\end{scope}
\panel{2.92}{0}{2/5}
 \unknown{1.120}{1.153}{.3}{.4}
 \unknown{1.237}{1.891}{.1}{.3}
 \level{0}{1.120}{.4}{14/10}
 \level{1.153}{1.237}{.3}{13/10}
 \level{1.891}{2}{.1}{11/10}
\end{scope}
\end{tikzpicture}
\caption{Weighted density $\Dc_h(\kappa)$ against the permitted ratio of frame bounds. Solid segments show certified values. Shaded rectangles enclose portions of the curve left unspecified here. Each curve drops to one at $\kappa=3$. The same scales are used in all four panels.}\label{fig:profiles}
\end{figure}

On $0<h<1/2$ the optimal basis ratio stays at three. The curves in Figure~\ref{fig:profiles} show how differently the sampling density can approach one as $\kappa$ increases to three. Here and in the rest of this section we allow arbitrary positive weights.

The first panel follows from Corollary~\ref{plateau}. In the other three panels we report values verified by transfer LP certificates for the lower bounds and periodic sampling constructions for the upper bounds. For the method at $h=1/3$, see \cite[Section 5.6]{Huang}.
\begin{center}\small
\setlength{\tabcolsep}{7pt}
\renewcommand{\arraystretch}{1.23}
\begin{tabular}{@{}c c c c@{}}
\toprule
Gap & Initial plateau & Intermediate plateau & Final plateau\\
\midrule
$1/3$ & $4/3\ \ [1,2.447]$ & & $7/6\ \ [2.477,3)$\\
$3/8$ & $11/8\ \ [1,2.237]$ & $10/8\ \ [2.271,2.447]$ & $9/8\ \ [2.846,3)$\\
$2/5$ & $14/10\ \ [1,2.120]$ & $13/10\ \ [2.153,2.237]$ & $11/10\ \ [2.891,3)$\\
\bottomrule
\end{tabular}
\end{center}
Each entry gives the density followed by a range of $\kappa$ on which it is optimal. The decimal cutoffs are certified bounds on the ranges, and need not be the locations of jumps. For instance, at $h=3/8$ we can certify four distinct levels without knowing how the curve passes from $10/8$ to $9/8$. The same checks give the bounds in Figure~\ref{fig:collapse}. For $h=19/40$ the initial plateau extends at least to $1.731$ and ends by $1.755$. A periodic system with $41$ cosets of $40\Z$ attains the lower bound $41/40$ in \eqref{firstinterval} for $2.985\le\kappa<3$. Thus $\kappa=2.99$ lies on the final plateau in all three panels, regardless of the precise locations of the preceding jumps.

\subsection{Adding one phase}
As $h$ increases beyond $1/4$, the lower bound in \eqref{firstinterval} turns around while the cost of isometry continues to grow. We now attain the decreasing bound on a sequence of gaps.

\begin{thm}[An infinite family of final plateaux]\label{finalplateau}
For $n\ge3$ put $h_n=1/2-1/(2n)$. There exists $\kappa_n<3$ such that
\begin{equation}\label{plateauvalues}
 \Dc_{h_n}(\kappa)=1+\frac1{2n}\qquad(\kappa_n\le\kappa<3).
\end{equation}
In particular,
\[
 \frac{\Dc_{h_n}(3^-)-1}{\Dc_{h_n}(1)-1}=\frac1{n-1}.
\]
\end{thm}
\begin{proof}
The lower bound follows from \eqref{firstinterval}. Lemma~\ref{extra} below with $j=1$ supplies $2n+1$ cosets at density $(2n+1)/(2n)$ and some ratio strictly below three. Monotonicity proves the plateau. Divide its excess by $h_n$ to get the last assertion.
\end{proof}

For $n=3$ and $n=4$ this gives the respective rates $7/6$ at gap $1/3$ and $9/8$ at gap $3/8$. The construction only requires a strict improvement over the critical ratio. It leaves the earliest entry into the plateau undetermined. Figure~\ref{fig:profiles} gives explicit subintervals for the first three cases.

The critical basis has two extremal eigenspaces of large dimension. Adding one exponential changes the finite frame operator by rank one and would leave most of these directions unchanged. We add one phase and simultaneously move the existing phases and masses. The first variation then moves \emph{both} extreme eigenspaces towards one.

\begin{lem}\label{extra}
Let $j\ge1$, $n\ge2$ be integers, and $h=j/2-1/(2n)$. There is a positive weighted sampling system on $S_h$ consisting of $2n+1$ cosets of $2n\Z$, of density $1+1/(2n)$ and ratio strictly below $K_j$.
\end{lem}
\begin{proof}
\lead{Moment perturbations.}

Write $V(z)=(1,z,\ldots,z^{M-1})^\top$. Let $T_0=\sum_{l=1}^N w_l V(z_l)V(z_l)^*$ for distinct unit phases and $w_l>0$, $N<M$. Suppose $P$ is a degree $N$ polynomial with precisely these zeros, and $H$ has columns chosen so that
\[
 H^*V(z)=P(z)(1,z,\ldots,z^{M-N-1})^\top .
\]
For a Hermitian Toeplitz matrix $D$ assume
\[
 H^*D H=\eta H^*V(z_0)V(z_0)^*H,\qquad
 \eta>0,\qquad |z_0|=1,\quad P(z_0)\ne0 .
\]
Then $T_0+tD+O(t^2)$ is realized by a positive measure on $N+1$ phases for all sufficiently small $t>0$.

Indeed, the map $D\mapsto H^*DH$ is onto the Hermitian Toeplitz matrices of size $M-N$. The individual phase matrices span the domain by uniqueness of trigonometric polynomials, and their images give the same spanning family multiplied by $|P(z)|^2$. The kernel has real dimension $2N$. The weight and angle derivatives at the original phases belong to it since $|P|^2$ has double zeros. They are independent. On $2N$ consecutive lags $-N,\ldots,N-1$ the transposed complex system tests values and first derivatives of Laurent polynomials at the $N$ nodes. Multiplying by $z^N$ reduces injectivity to the double-root count for polynomials of degree below $2N$. Thus the derivatives span the kernel. After subtracting the new phase of weight $t\eta$, move the old weights and angles linearly to obtain the required derivative. Distinctness and positivity persist for small $t>0$.

\lead{The phase perturbation.}
Write $\phi=\pi/(2j+1)$ and $s=\sin(\phi/2)$. In this proof $K_j=(1+s)/(1-s)$.
The occupied cells of $2n S_h$ have indices $0,\ldots,n-1$ and $(j+1)n-1,\ldots,(j+2)n-2$. In the grid of size $M=(j+2)n$ take the $2n$ phases satisfying $z^n=\exp(\pm\ii\phi)$, each of weight $1/(2n)$. Within one residue the moments at lag $ln$ equal $\cos(l\phi)$, with zero between residues. The regular pairs are $(k,(j+1)n+k)$ for $0\le k<n-1$, and the last pair is $(n-1,(j+1)n-1)$. Their off-diagonal entries are $-s,+s$ respectively.

\lead{A tangent direction.}
Take $D_{ab}=d_{|a-b|}$, $d_{ln}=c_l$ and $d_{ln+k}=v_l$ for $1\le k<n$, with $c_l=f(l)$ and $v_l=g(l)$, where $r=j+1/2$ and
\[
 f(x)=1-\cos(x\phi)-\frac{x\sin(x\phi)}{r\cos(\phi/2)},\quad
 g(x)=1+C\cos((x+1/2)\phi)+D_0(x+1/2)\sin((x+1/2)\phi).
\]
Choose $C,D_0$ by $g(0)=0$, $g(j)+g(j+1)=0$. The coefficient rows are $(\cos(\phi/2),\sin(\phi/2)/2)$ and $(-\sin\phi,r+(r+1)\cos\phi)$, so the determinant is positive. Also $f(0)=0$ and $f(j+1)=-f(j)=s-1/(2j+1)>0$ by strict concavity of sine.

Apply the moment perturbation argument with $P(z)=1-2\cos(\phi)z^n+z^{2n}$. The entries of $H^*DH$ apply the squared difference operator $(E+E^{-1}-2\cos\phi)^2$ to $f$ or $g$, with $E$ the unit shift in $l$. This holds across zero by $f(-x)=f(x)$ and $g(-x-1)=g(x)$. The operator annihilates the oscillatory terms, leaving $(2-2\cos\phi)^2=|P(1)|^2$. Thus one adds the phase $1$ with weight $t$.

Between regular pairs the derivative block has zero diagonal and opposite off-diagonals $g(j+1),g(j)$. To the last pair it has equal off-diagonals $g(j)$ and zero diagonal. The low directions are $(1,1)$ on regular pairs and $(1,-1)$ on the last, interchanged for the high directions. All cross terms vanish on either eigenspace. The derivatives there are respectively $+(s-1/(2j+1))I$ and its negative.  

More precisely, if $d=s-1/(2j+1)$, the lower and upper eigenvalues of the occupied compression are $1-s+td+O(t^2)$ and $1+s-td+O(t^2)$ by first-order Hermitian perturbation theory. Since $d>0$, the ratio decreases strictly. The periodic cell formula in Section~\ref{sec:bands} with $a=1/(2n)$ multiplies each mass by $2n$ and gives density $(2n+1)/(2n)$.
\end{proof}

\subsection{The size of the final jump}
For $0<\theta<1$ extend the notation of the introduction by writing $J_h=\Dc_h(K_m^-)-1$. This is the amount by which the density falls at the first ratio admitting a basis. Theorem~\ref{bands} gives
\[
 p/m\le J_h\le\theta/(m+1).
\]
The upper bound suffices when approaching an alignment from the right. On the left the isometric excess stays bounded away from zero, and we use the added phase instead.

\begin{figure}[htbp]
\centering
\begin{tikzpicture}[x=45cm,y=7.55cm,font=\small]
\foreach \x/\lab in {0/0,.1/{1/10},.166666667/{1/6},.25/{1/4}}{
 \draw[ink!13] (\x,0)--(\x,.5);
 \node[below,ink] at (\x,-.005) {$\lab$};}
\foreach \y/\lab in {.125/{1/8},.25/{1/4},.375/{3/8},.5/{1/2}}{
 \draw[ink!13] (0,\y)--(.25,\y);
 \node[left,ink] at (0,\y) {$\lab$};}
\draw[ink,->] (0,0)--(.268,0) node[right] {$u$};
\draw[ink,->] (0,0)--(0,.563) node[right] {excess density};
\fill[clay!15] (0,0) plot[domain=0:.154508497,samples=60] (\x,{\x+8*\x*\x})--(.25,.25)--cycle;
\draw[clay!75,densely dashed,thick] plot[domain=0:.154508497,samples=60] (\x,{\x+8*\x*\x});
\draw[pine,very thick] (0,.5)--(.25,.25);
\draw[pine,fill=white,thick] (0,.5) circle[radius=2pt];
\node[pine,above right] at (.082,.418) {$\ri(S_{1/2-u})-1$};
\draw[clay,thick] (0,0)--(.25,.25);
\foreach \n in {2,...,15} \fill[clay] ({1/(2*\n)},{1/(2*\n)}) circle[radius=2pt];
\draw[clay,fill=white] (0,0) circle[radius=1.7pt];
\draw[clay] (.125,.125)--(.15,.06) node[right] {$J_{1/2-u}=u$ at $u=1/(2n)$};
\end{tikzpicture}
\caption{Approach to the first positive alignment from the left. The total isometric excess tends to $1/2$. The final jump lies in the shaded region $u\le J_{1/2-u}\le\min\{u+8u^2,1/2-u\}$. The dots give exact values for $2\le n\le15$.}\label{fig:last}
\end{figure}
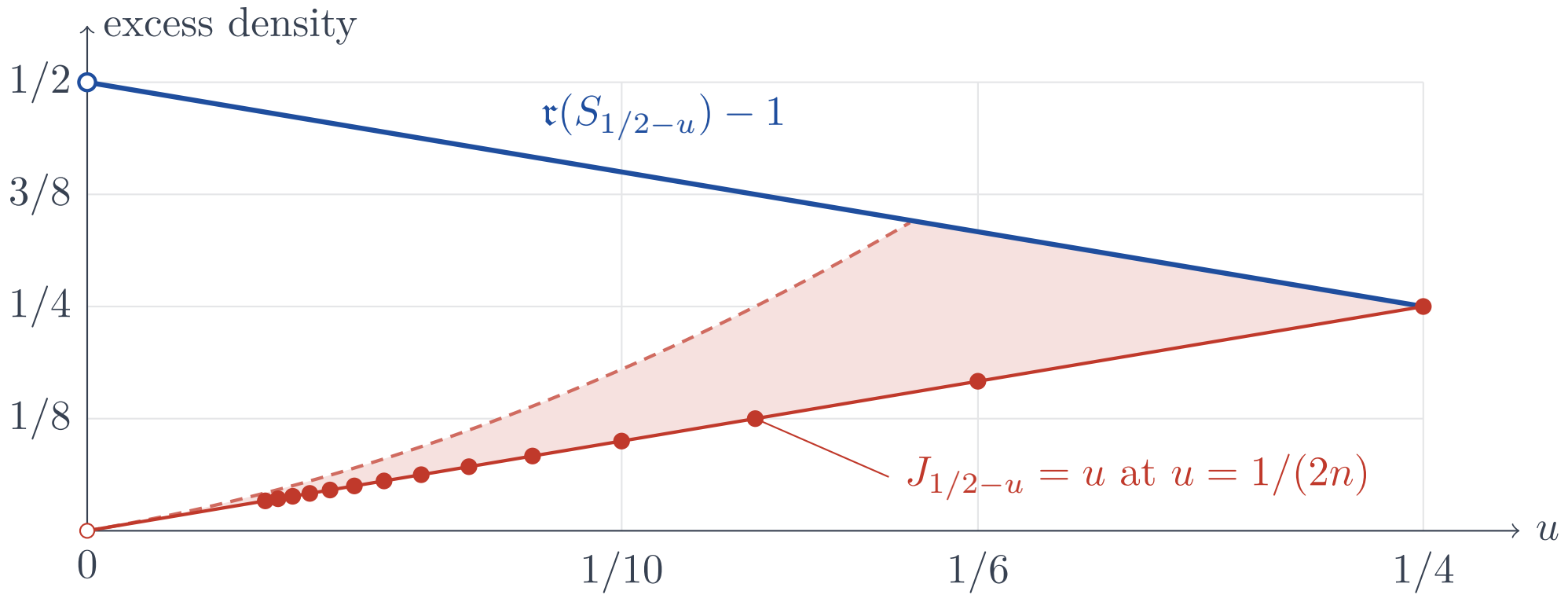

\begin{thm}\label{last}
For integers $j\ge1$ and $0<u\le1/4$,
\begin{equation}\label{lastbounds}
 \frac uj\le J_{j/2-u}\le u+8u^2 .
\end{equation}
Thus the last jump vanishes on either approach to every positive alignment. In particular $J_{1/2-u}\sim u$, as illustrated in Figure~\ref{fig:last}.
\end{thm}
\begin{proof}
Here $m=j$ and $p=u$, giving the lower estimate. To pass from Lemma~\ref{extra} to an arbitrary $u$, choose the neighboring gap on the left.

Set $n=\lfloor 1/(2u)\rfloor$, $u_n=1/(2n)$ and $h_n=j/2-u_n$. With $h=j/2-u$ the dilation $b=(1+h)/(1+h_n)\ge1$ matches the right endpoints and gives $S_h\subset bS_{h_n}$. The constructed system transfers by scaling and restriction at the same strictly subcritical ratio. Hence
\[
 J_h\le b(1+u_n)-1\le u+2(u_n-u)\le u+8u^2 ,
\]
since $u_n-u\le u/n\le4u^2$.
\end{proof}

\clearpage
\subsection{Continuous recovery and the order of limits}\label{sec:limits}
At critical density, Theorem~\ref{angularloss} gives, for $0<\theta<1$,
\begin{equation}\label{rates}
 1-\V_{S_h}(\rho,1)\asymp_\rho\frac{p}{m^2},\qquad
 1-\W_{S_h}(\rho,1,\kappa)\asymp_\rho p[K_m-\kappa]_+^2 .
\end{equation}
The same estimates hold for the common-weight volumes. At alignment these losses are exactly zero. The factor $p$ measures proximity to the nearest alignment. The second factor records the stability still missing on the exceptional part of the bands.

For $h\downarrow0$ the density curve converges uniformly to one, since $\sup_{\kappa\ge1}|\Dc_h(\kappa)-1|=h$. Yet the optimal basis ratio stays at three until the gap closes. At the other end of this interval the situation is different.

Consider the two sides of $j/2$, $j\ge1$. From below the isometric excess tends to $1/(j+1)$ while \eqref{lastbounds} forces the final jump to zero. From above the whole curve converges uniformly to one, since
\[
 \sup_{\kappa\ge1}|\Dc_{j/2+u}(\kappa)-1|=\frac{2u}{j+2},
 \qquad 0\le u<1/2.
\]
The direction of approach matters for the exact threshold even though the volume converges from either side.

For the first alignment there is a second instructive comparison. The gaps $u$ and $1/2-u$ with $0<u<1/4$ have the same critical ratio three. The two losses in \eqref{rates} have the same orders for these gaps, yet
\[
 \frac{J_u}{\ri(S_u)-1}=1,\qquad
 \frac{J_{1/2-u}}{\ri(S_{1/2-u})-1}\sim 2u\qquad(u\downarrow0).
\]
The first identity follows from Corollary~\ref{plateau}, the second from Theorem~\ref{last}. For the short gap, no density is saved until the critical ratio is reached. Near the next alignment almost all of the excess can be removed before that point.

\lead{Returning to the jump in Figure~\ref{fig:bands}.}
Suppose we keep the permitted ratio at one. We can move the bands into alignment, or we can send the tolerance for logarithmic volume loss to zero. The order matters.

\begin{cor}[The order of the limits]\label{orderlimits}
Fix $\rho>0$ and write $d(u,\eta)=d_{S_{1/2-u}}(\rho,\eta)$ for the least density budget with loss at most $\eta$ at ratio one. Then
\begin{equation}\label{noncommute}
 \displaystyle
 \lim_{\eta\downarrow0}\lim_{u\downarrow0}d(u,\eta)=1,\qquad
 \lim_{u\downarrow0}\lim_{\eta\downarrow0}d(u,\eta)=\frac32 .
\end{equation}
\end{cor}
\begin{proof}
At alignment the loss at budget one is zero. Since $|S_{1/2-u}\triangle S_{1/2}|=2u$, Theorem~\ref{cont} gives $\LL_{S_{1/2-u}}(\rho,1)\le\rho u$. Hence $d(u,\eta)=1$ as soon as $\rho u\le\eta$. In the other order, fix $0<u<1/2$. By Proposition~\ref{tol} and Theorem~\ref{bands},
\[
 \lim_{\eta\downarrow0}d(u,\eta)=\ri(S_{1/2-u})=3/2-u .
\]
Letting $u$ tend to zero proves the second assertion.
\end{proof}

At any fixed positive tolerance the entire excess disappears before alignment. Exact isometry still costs almost one extra sample for every two degrees of freedom.

Two questions remain even in this family. Can one locate the earliest entry into the plateaux in \eqref{plateauvalues} for general $n$? Can positive weights lower the optimal density at an intermediate ratio? Both weight classes agree at the two endpoints for every gap. By Proposition~\ref{detect}, a strict advantage at any one ratio persists on an interval to its right.

\clearpage
\section{Sampling and packing on two intervals}\label{sec:inverse}
At each alignment $S_h$ admits an orthonormal basis of exponentials and tiles the line. Away from alignment we know the extra density required for isometry. How does it compare with the space lost in packing translates of the same set?

\subsection{Translative packing of two equal intervals}\label{sec:packbands}
For bounded $S\subset\R^d$ write $\Delta_T(S)$ for the supremal upper volume fraction in large cubes occupied by a packing of translates of $S$. A packing means that overlaps are null. The packing cost is $\tp(S)=1/\Delta_T(S)$.
\begin{prop}[Sharp comparison for equal intervals]\label{packbands}
With $t=1+2h=m+\theta$ as in Section~\ref{sec:bands},
\begin{equation}\label{packingbands}
 \tp(S_h)=1+\frac{\theta}{2m},\qquad
 \ri(S_h)-1=\frac{2m}{m+1}\big(\tp(S_h)-1\big).
\end{equation}
In particular, off alignment,
\[
 \tp(S_h)-1\le\ri(S_h)-1<2\big(\tp(S_h)-1\big).
\]
Both constants are best possible.
\end{prop}
\begin{proof}

In a packing of $E=2S_h$ write down the left endpoints of all constituent unit intervals in increasing order. Consecutive endpoints are at least one apart. A translate starting at $x$ pairs this endpoint with $x+t$. There are at most $m$ consecutive steps between them, so the unoccupied length between these endpoints is at least $t-m=\theta$. Each gap is charged by at most $m$ pairs, since their first endpoints must be among the last $m$ preceding endpoints. For $N$ translates starting in an interval of length $A$, apply this count to just those translates. They occupy length $2N$ and leave at least $N\theta/m$ uncovered inside an interval of length $A+t+1$. This proves the lower bound for $\tp$. It is sharp. Use the $m$ starts $0,1,\ldots,m-1$ repeated with period $m+t$. The two occupied blocks per period have length $m$ each and the gap has length $\theta$. Thus the covered fraction is $2m/(2m+\theta)$. Scaling back does not change this fraction. The second formula follows from \eqref{bandsboth}.
For $\theta>0$ the ratio of the two excesses is one at $m=1$ and tends to two as $m\to\infty$.
\end{proof}

For example, at $h=3/4$ we have $m=2$ and $\theta=1/2$. The optimal packing of $2S_h$ uses the starts $0$ and $1$ with period $9/2$. It leaves half a unit empty for every four units occupied. Sampling isometrically requires one extra sample per six degrees of freedom. Thus
\[
 \tp(S_{3/4})-1=\frac18,\qquad \ri(S_{3/4})-1=\frac16.
\]
More generally $\tp(S_h)<\ri(S_h)$ whenever $m\ge2$ and $\theta>0$. By right continuity, $\Dc_h(\kappa)>\tp(S_h)$ persists for all $\kappa$ sufficiently close to one.

\clearpage

\subsection{Sampling and packing redundancy}\label{sec:excessbands}
\begin{figure}[htbp]
\centering
\begin{tikzpicture}[x=18.5cm,y=10.4cm,font=\small]
\foreach \x/\txt in {0/0,0.1666667/{1/6},0.3333333/{1/3},0.5/{1/2}}{
 \draw[ink!13] (\x,0)--(\x,.505);
 \node[below,ink] at (\x,-.005) {$\txt$};}
\foreach \y/\txt in {.125/{1/8},.1666667/{1/6},.25/{1/4},.5/{1/2}}{
 \draw[ink!13] (0,\y)--(.51,\y);
 \node[left,ink] at (0,\y) {$\txt$};}
\draw[ink,->] (0,0)--(.57,0) node[right] {$\ri-1$};
\draw[ink,->] (0,0)--(0,.55) node[above] {$\tp-1$};
\foreach \m/\col in {4/ink!55,3/ink!75,2/pine,1/pine}{
 \pgfmathsetmacro{\px}{1/(\m+1)}\pgfmathsetmacro{\pyy}{1/(2*\m)}
 \draw[\col,very thick] (0,0)--(\px,\pyy);
 \draw[\col,fill=white,thick] (\px,\pyy) circle[radius=2pt];
 \node[ink,right] at (\px+.005,\pyy) {$m=\m$};}
\draw[clay,densely dashed] ({1/8},{1/8})--({1/6},{1/8})--({1/6},{1/6});
\fill[clay] ({1/8},{1/8}) circle[radius=2.4pt];
\draw[clay] ({1/8},{1/8})--(.084,.190) node[above left,inner sep=1pt] {$h=1/8$};
\fill[clay] ({1/6},{1/6}) circle[radius=2.4pt];
\fill[clay] ({1/6},{1/8}) circle[radius=2.4pt];
\draw[clay] ({1/6},{1/6})--(.113,.260) node[above] {$h=1/6$};
\draw[clay] ({1/6},{1/8})--(.252,.048) node[right] {$h=3/4$};
\fill[ink] (0,0) circle[radius=2.2pt];
\end{tikzpicture}
\caption{The first four segments in the $(\ri-1,\tp-1)$ plane. Each runs from an alignment to the open endpoint just before the next alignment. The dashed segments join gaps with equal isometric cost (vertical) or equal packing cost (horizontal).}\label{fig:rays}
\end{figure}
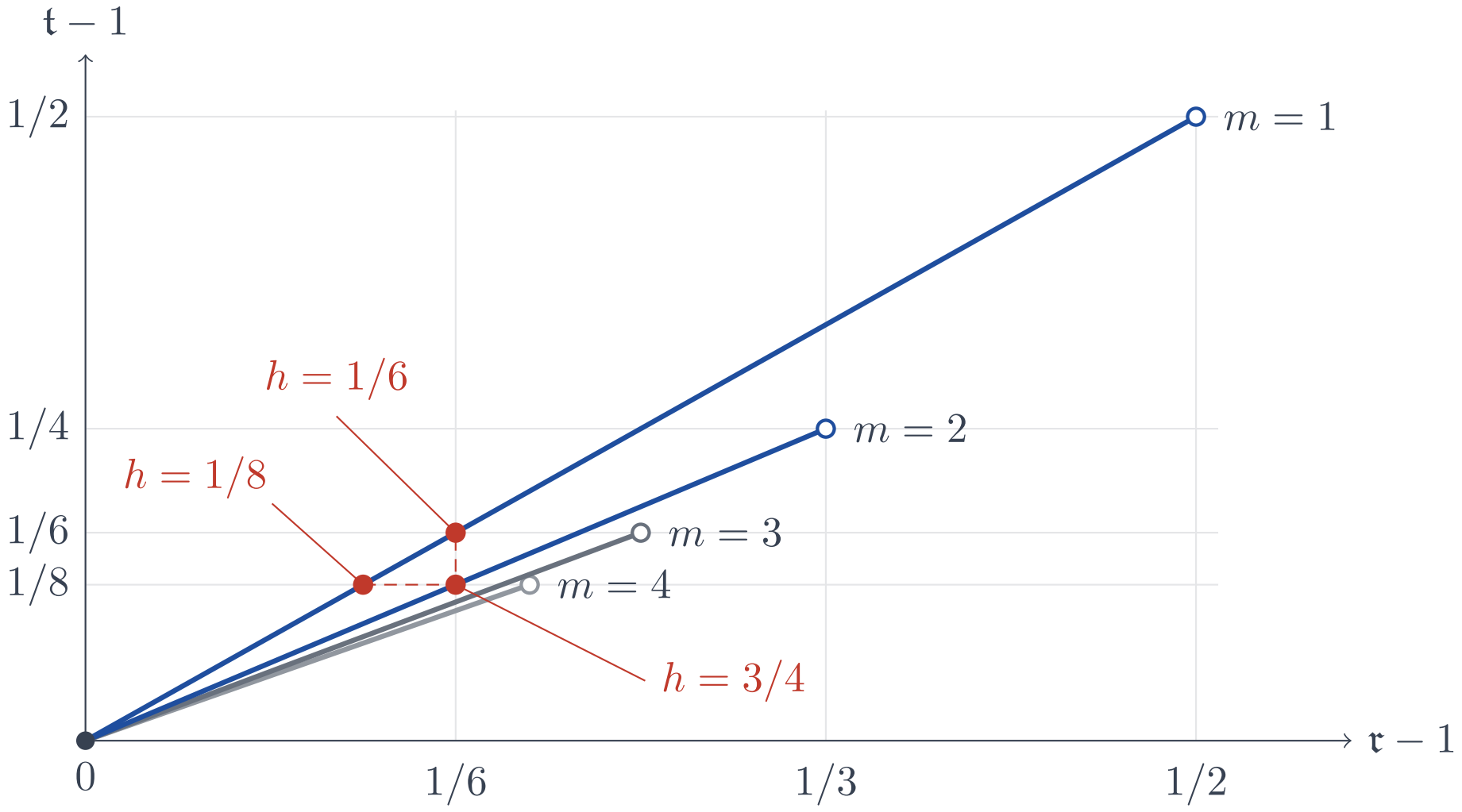

Suppose we know just one of the two costs. Can we decide whether a given ratio allows sampling at critical density? Take $\kappa=2$ and the three gaps marked in Figure~\ref{fig:rays}. The minimum densities follow from \eqref{bandsbounds} and the basis construction. The last column uses Theorem~\ref{main} with any fixed $\rho>0$.
\begin{center}
\begingroup\renewcommand{\arraystretch}{1.2}
\begin{tabular}{@{}cccccc@{}}
\toprule
$h$ & $\ri(S_h)$ & $\tp(S_h)$ & $\kb(S_h)$ & $\Dc_h(2)$ & $\W_{S_h}(\rho,1,2)$\\
\midrule
$1/6$ & $7/6$ & $7/6$ & $3$ & $7/6$ & $<1$\\
$3/4$ & $7/6$ & $9/8$ & $1+2/\sqrt5$ & $1$ & $1$\\
$1/8$ & $9/8$ & $9/8$ & $3$ & $9/8$ & $<1$\\
\bottomrule
\end{tabular}
\endgroup
\end{center}
The middle row is the only one to reach critical density. Yet it shares its isometric cost with the first row and its packing cost with the last. Neither cost alone decides the question.

Put $a=\ri(S_h)-1$ and $b=\tp(S_h)-1$. By \eqref{packingbands},
\[
 (a,b)=\theta\left(\frac1{m+1},\frac1{2m}\right),\qquad 0\le\theta<1.
\]

In Figure~\ref{fig:rays} each half-open segment has slope $(m+1)/(2m)$. The critical ratio stays at $K_m$ along its interior. For $\kappa<K_m$ the loss at critical density tends to zero at either end by \eqref{rates}, although the isometric excess vanishes only at the origin.

Within this equal-length family, the two costs together determine both density curves. Off the origin the slope identifies $m$, and the position on the segment gives $\theta$, hence $h$. At the origin both curves are identically one. A small change in the model shows how much this observation owes to the equal lengths.

\clearpage
\subsection{Beyond equal lengths}\label{sec:unequal}
Keep the gap length and the outer endpoints fixed, and move the gap away from the center. For $0<h\le1/6$ let $F=[0,1+h)$ and consider
\[
 A_h=[0,1/2)\cup[1/2+h,1+h),\qquad
 B_h=[0,1/3)\cup[1/3+h,1+h).
\]
Both sets have measure one. For either set the positive shifts giving an overlap of positive measure form $(0,b)\cup(h,1+h)=(0,1+h)$, where $b$ is the longer interval length. Thus both have the same open difference set as $F$. Since $F$ tiles by a lattice, Theorem~\ref{five} in the next section gives the same value $1+h$ for all five affine invariants of both sets.

The two density curves nevertheless drop to one at different ratios. For both arbitrary positive weights and equal weights we have, for $\kappa\ge1$,
\begin{equation}\label{unequalcurves}
 \Dc_{A_h}(\kappa)=1+h\,\one_{\{\kappa<3\}},\qquad
 \Dc_{B_h}(\kappa)=1+h\,\one_{\{\kappa<4\}} .
\end{equation}

\begin{figure}[!ht]\centering
\begin{tikzpicture}[scale=.925,transform shape,x=1cm,y=1cm,font=\small,text=ink]
\foreach \dx/\c/\spc/\leftlen/\rightlen/\step/\txt in
 {0/pine/A/3/3/3/Equal lengths,8.25/clay/B/2/4/4/Unequal lengths}{
 \begin{scope}[shift={(\dx,0)}]
  \node[font=\bfseries] at (3.25,4.80) {\txt};
  \begin{scope}[x=.85cm,shift={(.32,0)}]
   \filldraw[fill=\c!10,draw=\c,line width=.8pt] (0,3.78) rectangle (\leftlen,4.28);
   \filldraw[fill=\c!10,draw=\c,line width=.8pt] ({\leftlen+1},3.78) rectangle (7,4.28);
   \ifnum\step=3
    \node[text=\c] at (1.5,4.03) {$1/2$};
    \node[text=\c] at (5.5,4.03) {$1/2$};
   \else
    \node[text=\c] at (1,4.03) {$1/3$};
    \node[text=\c] at (5,4.03) {$2/3$};
   \fi
   \node at ({\leftlen+.5},4.03) {$1/6$};
  \end{scope}
  \node[anchor=west] at (-.12,3.27) {$\mathcal D_{\spc_{1/6}}(\kappa)-1$};
  \begin{scope}[x=1.4cm,shift={(.24,0)}]
   \fill[\c!5] (2,-.0) rectangle (3,2.67);
   \foreach \j in {0,1,2,3,4}{
    \draw[ink!16,thin] (\j,0)--(\j,2.62);
    \node[below=2pt] at (\j,0) {$\the\numexpr\j+1\relax$};}
   \draw[ink!16,thin] (0,2.16)--(4,2.16);
   \draw[ink!75,->] (0,-.04)--(0,2.81);
   \draw[ink!75,->] (0,0)--(4.30,0) node[right] {$\kappa$};
   \node[left=2pt] at (0,0) {$0$};
   \node[left=2pt] at (0,2.16) {$16\tfrac23\%$};
   \draw[\c!70,densely dashed,line width=.6pt] ({\step-1},0)--({\step-1},2.16);
   \draw[\c,line width=1.6pt] (0,2.16)--({\step-1},2.16);
   \draw[\c,line width=1.6pt] ({\step-1},0)--(4,0);
   \fill[\c] (0,2.16) circle[radius=2.1pt];
   \filldraw[fill=white,draw=\c,line width=1pt] ({\step-1},2.16) circle[radius=2.6pt];
   \fill[\c] ({\step-1},0) circle[radius=2.6pt];
   \node[anchor=center,text=\c] at ({\step-1.45},1.07) {$\kappa=\step$};
  \end{scope}
 \end{scope}}
\end{tikzpicture}
\caption{Moving a gap of length $1/6$ within the same interval. Shading marks $3\le\kappa<4$, where the two curves differ. Filled circles give the values at the jumps, open circles the left limits.}\label{fig:unequal}
\end{figure}
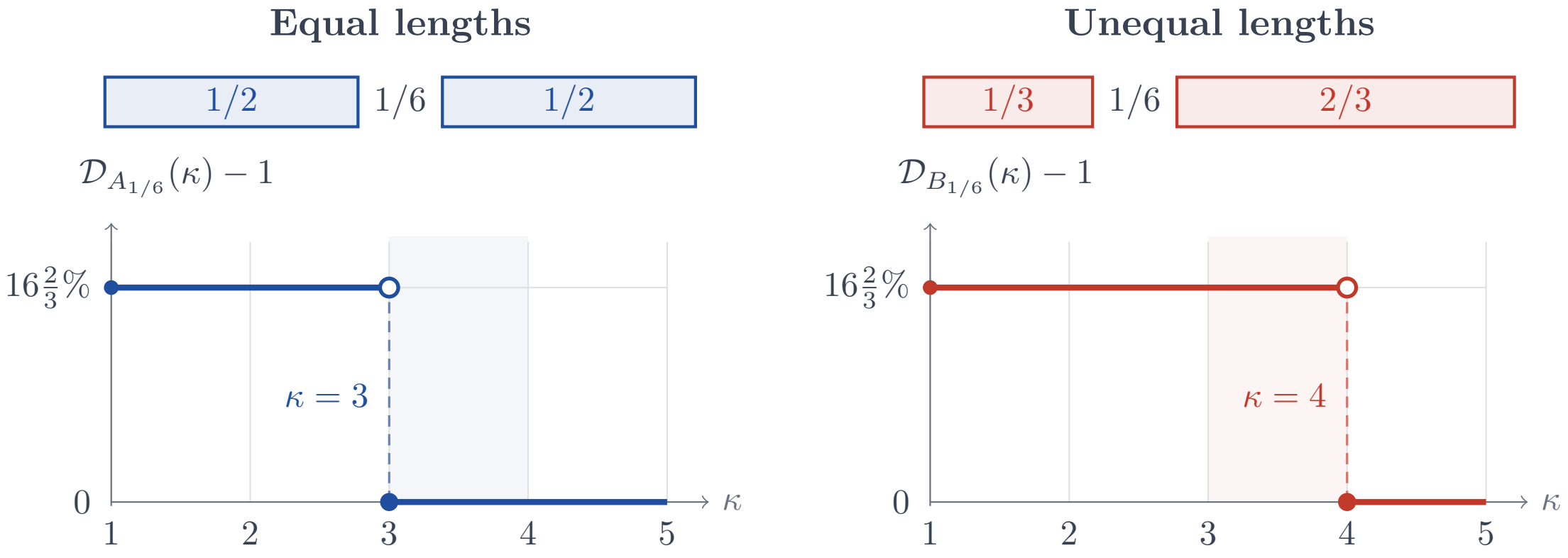

\begin{proof}[Proof of \eqref{unequalcurves}]
Corollary~\ref{plateau} gives the first formula. For $B=B_h$ put $a=1/3$. The four copies $B$, $1+h-B$, $B+h$ and $B-h$ miss the following parts of $F$, respectively, up to endpoints,
\[
 [a,a+h),\quad [2a,2a+h),\quad
 [0,h)\cup[a+h,a+2h),\quad [a-h,a)\cup[1,1+h).
\]
Since $2h\le a$, the four omitted sets are pairwise disjoint. Enlarge them to a partition $F=\bigsqcup_{i=1}^4 F_i$.
For $f\in L^2(F)$ put $f_i=f\one_{F_i}$. By translation and conjugate reflection, $Q=Q_\sigma$ has the same bounds $\alpha,\beta$ on each copy. Each $f-f_i$ vanishes on $F_i$, and $f_i-f_j$ vanishes on $F_k$ for $k\ne i,j$. Thus each is supported on a copy. Expanding squares gives
\[
 9Q(f)=4\sum_i Q(f-f_i)-\sum_{i<j}Q(f_i-f_j)
 \ge 3(4\alpha-\beta)\norm f_2^2 .
\]
Reversing the bounds gives an upper estimate. If $\beta/\alpha<4$ the system therefore samples $F$, forcing density at least $1+h$. Restricting the Fourier basis of $F$ attains this bound.

Fold $3B$ modulo one. The index sets are $\{0,1,2\}$ and $\{0,2,3\}$. On either fiber the phases $1/4,1/2,3/4$ give the Gram matrix $4I-\one\one^*$ with eigenvalues $1,4,4$. Thus $3(\Z+\{1/4,1/2,3/4\})$ samples $B$ at density one with equal weights and ratio four.
\end{proof}

For $3\le\kappa<4$, Theorem~\ref{main} now gives $\W_{A_h}(\rho,1,\kappa)=1$ and $\W_{B_h}(\rho,1,\kappa)<1$. The Gram volume distinguishes the two sets at critical density even though all five costs agree.

\clearpage

\paperpart{Part III}{\titlePartThree}

\section{Five affine invariants and the density curve}\label{sec:five}
\begin{figure}[htbp]\centering
\begin{tikzpicture}[x=2.12cm,y=2.12cm,font=\small]
\draw[ink!50,dashed] (0,0) rectangle (1.25,1.2);
\foreach \x in {0,.75} \foreach \y in {0,.7}
 \draw[draw=pine,fill=pine!18,thick] (\x,\y) rectangle ++(.5,.5);
\node[ink,below] at (.625,-.035) {$E$ \quad four rectangles};
\begin{scope}[xshift=6.5cm]
\draw[draw=ink,fill=ink!15,thick] (0,0)--(1.41421356,0)--(0,1.41421356)--cycle;
\node[ink,below] at (.707,-.035) {$\Delta$ \quad a triangle};
\end{scope}
\end{tikzpicture}
\caption{The unit-area set $E=S_{1/4}\times S_{1/5}$ and a triangle of the same area. The dashed rectangle enclosing $E$ has area $3/2$. All five normalized costs of each spectrum equal $3/2$.}\label{fig:pair}
\end{figure}
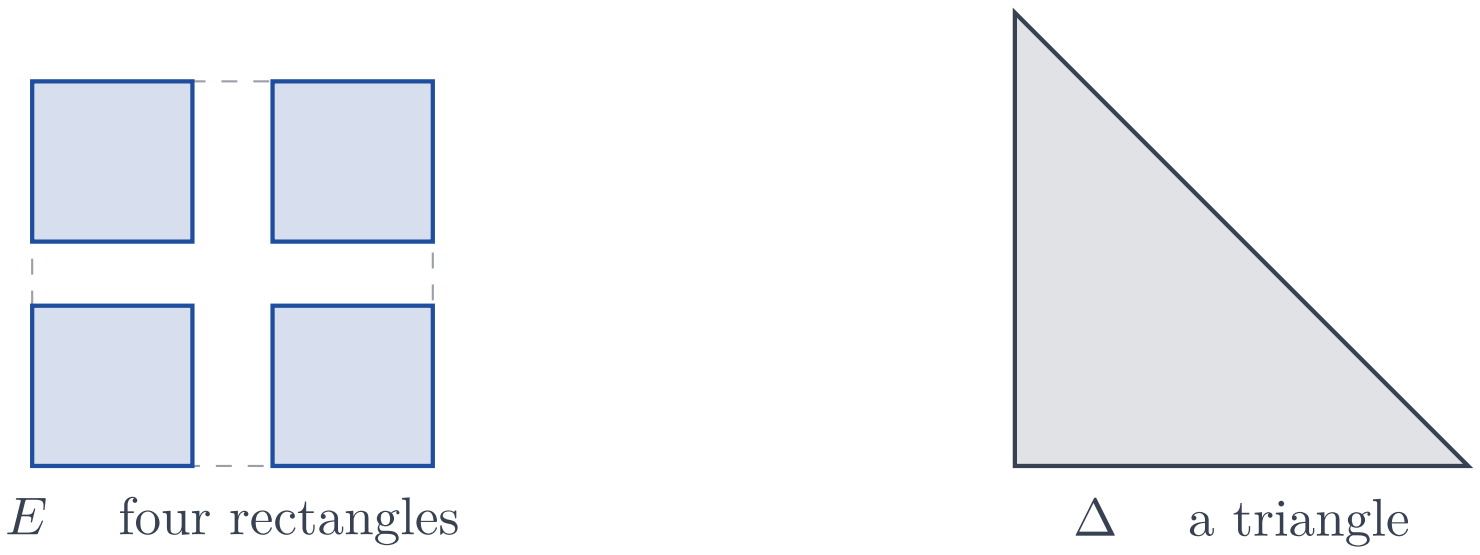

In Section~\ref{sec:unequal} two sets with the same five costs had different optimal basis ratios. Can these costs at least decide whether an exponential Riesz basis exists? The two sets in Figure~\ref{fig:pair} agree in all five costs, yet only the union of rectangles admits such a basis. We first establish the general comparisons summarized in Tables~\ref{tab:control} and~\ref{tab:examples}.

\subsection{Isometry and the open difference set}
Kolountzakis \cite{Kpack} expressed orthogonality and completeness through packing and tiling by translates of $|\ft{\one_S}|^2$. The packing centers in the present problem translate $S$ itself. The common object is the covariogram $g_S$, whose Fourier transform is $|\ft{\one_S}|^2$. Part~I used $g_S$ to determine the weighted isometric density. Here only its positivity set will matter.

Let $S$ be a convex body or a bounded finite union of boxes, with $V=|S|>0$. Write
\[
 U_S=\{z:|S\cap(S+z)|>0\}=\operatorname{int}S-\operatorname{int}S,
\]
using regular representatives up to null sets. A packing consists of translates with pairwise null intersection. Write $\Delta_T,\Delta_{\rm lat}$ for the supremal upper volume fractions in large cubes, using arbitrary translations or a lattice. Equivalently these are $V$ times the supremal upper densities of the centers, since bounded diameter and uniform separation make the boundary error negligible. Put $\tp=1/\Delta_T$ and $\latt=1/\Delta_{\rm lat}$. Together with the two sampling costs $\ri=\ri^{\wt}$ and $\ri^{\un}$ we consider the Fourier bound
\begin{equation}\label{packing}
 \fbnd(S)=\frac1V\sup_f\ft f(0),
 \quad f(0)=1,\quad\ft f\ge0,\quad f\le0\ \text{off } U_S,
\end{equation}
over real even Schwartz functions. The sign constraint in the Cohn--Elkies packing bound \cite{CE} applies here to every allowed nonzero difference of packing centers. The same test functions give the normalized Fourier bound for isometry \cite[Proposition~3.4]{Huang}. This accounts for the common lower bound in \eqref{fork}.

\begin{thm}[Comparison and symmetrization]\label{five}
The five quantities $\fbnd,\ri^{\wt},\ri^{\un},\tp,\latt$ are affine invariant and satisfy
\begin{equation}\label{fork}
 1\le \fbnd\le \ri^{\wt}\le \ri^{\un}\le \latt,\qquad
 1\le \fbnd\le \tp\le \latt .
\end{equation}
The vector $|S|\mathcal I(S)$, where $\mathcal I=(\fbnd,\ri^{\wt},\ri^{\un},\tp,\latt)$, depends only on $U_S$. In particular for every convex body $K$ and $C_K=(K-K)/2$,
\begin{equation}\label{symm}
 |K|\mathcal I(K)=|C_K|\mathcal I(C_K).
\end{equation}
Thus all pairwise ratios are unchanged by central symmetrization. Even the collection of Parseval measures is unchanged.

In addition, $\fbnd=\ri$ forces $\ri=\ri^{\un}$.

\end{thm}
\begin{proof}
\lead{Packing.}
The class in \eqref{packing} transforms by linear changes of variables. The other quantities are affine invariant by the changes of variables in Section~\ref{sec:sampling} and in the packing fraction. Autocorrelations of smooth interior approximations to $\one_S$ give $\fbnd\ge1$.

If $X$ is a finite subset of a packing set in a cube of side $A$, then
\[
 |X|\ge\sum_{x,y\in X}f(x-y)
 =\int\ft f(\xi)\Big|\sum_{x\in X}\ee^{2\pi\ii x\cdot\xi}\Big|^2\dd\xi .
\]
Along cubes approaching positive upper center density $b$, translate and divide the positions by $A$ and take a weak limit $\nu$ of the empirical probabilities on the closed unit cube. Dividing by $|X|$, changing scale and using Fatou gives $1\ge b\ft f(0)\int|\ft\nu|^2\ge b\ft f(0)$ by Plancherel and Cauchy--Schwarz. This proves $\fbnd\le \tp$. For a packing lattice $\Gamma$, projection modulo $\Gamma$ embeds $S$ almost everywhere in the quotient torus. Restriction of its orthonormal Fourier basis gives a common-weight Parseval sampler of density $\det\Gamma$, proving $\ri^{\un}\le \latt$. The inequalities $\ri^{\wt}\le \ri^{\un}$ and $\tp\le \latt$ follow by inclusion. We prove $\fbnd\le \ri$ below.

\lead{Sampling.}
Packing centers must avoid $U_S$ in their nonzero differences, so both absolute packing costs depend only on $U_S$. For the sampling costs let $\sigma$ be a positive atomic measure on a locally finite support. Parseval sampling is equivalent to translation boundedness and
\begin{equation}\label{gapisom}
 \ft\sigma=\delta_0\quad\text{on }U_S
\end{equation}
in distributions. The local bound follows by testing modulations of a fixed interior bump. Polarization tests the gap on $f*\widetilde g$ for smooth interior inputs, with $\widetilde g(x)=\overline{g(-x)}$. Near $z=a-b$ with $a,b\in\operatorname{int} S$, take $f(x)=\phi(x-b)$ for a test $\phi$ near $z$, and take $g$ concentrating at $b$. The correlations converge to $\phi$ in the test-function topology. A partition of unity proves necessity. Conversely test \eqref{gapisom} on autocorrelations and extend by density, using continuity of each Fourier evaluation. The same measure works on any spectrum in our class with the same $U_S$. Since $C_K-C_K=K-K$, this proves \eqref{symm}.

\lead{The cost of unequal masses.}
Normalize $|S|=1$ and take $r=\ri(S)<\infty$ as allowed by the lattice bound. At $\kappa=1$ the stationary law constructed in the proof of Theorem~\ref{main} has intensity $r$ by \eqref{intensity}. Write $\sigma$ for its Parseval measure and $Q=[0,1)^d$. We claim
\begin{equation}\label{varineq}
 0\le v:=r\,\E\sum_{x\in Q}w_x^2-1
   =\frac1r\,\E\sum_{x\in Q}(rw_x-1)^2\le r/\fbnd(S)-1.
\end{equation}

Here $w_x=\sigma(\{x\})$ and the sums run over the distinct atoms of $\sigma$ in $Q$. Unused counts or repetitions on an event of positive probability would lower the expected count on some integer translate of $Q$ after deletion or merging, contradicting minimality. The mean weighted measure is Lebesgue measure by stationarity, Parseval and Plancherel. Write the expected pair measure in coordinates $(x,y-x)$ as $\dd x\otimes\gamma$. This disintegration follows from translation invariance in $x$. Uniform local mass bounds give a translation-bounded even measure $\gamma$ with $\gamma(\{0\})=\E\sum_{x\in Q}w_x^2$. The identity $\gamma(g*\widetilde g)=\E|\sigma(g)|^2$ gives $\ft\gamma\ge0$. For a smooth test $\psi$ supported in $U_S$, integrate $\ft\psi(y-x)$ first in $y$ against $\sigma$ and then over $x\in Q$ against $\sigma$. Taking expectations and using \eqref{gapisom} gives $\ft\gamma(\psi)=\psi(0)$. Thus any Fourier test as in \eqref{packing} satisfies
\[
 1\ge\int f\dd\ft\gamma=\int\ft f\dd\gamma\ge\ft f(0)\gamma(\{0\}).
\]
This proves \eqref{varineq}. At equality $r=\fbnd$, every mass equals $1/r$ almost surely by using all translates $Q+k$, $k\in\Z^d$. By \eqref{intensity}, almost every realization has lower density $r$, proving $\ri^{\un}=r$.
\end{proof}

\lead{An infinite isometric cost.}
The necessity of \eqref{gapisom} also holds for any nonempty open set of finite measure, since the test functions in its proof are compactly supported. For example, take the union of intervals of radii $2^{-j}$ about an enumeration of the rationals, $j\ge1$, and dilate the union to length one. This open dense set intersects each of its translates in a nonempty open set. Thus $U_S=\R$, and \eqref{gapisom} forces $\sigma$ to be Lebesgue measure, which is impossible for a discrete sampler. Here $\ri=+\infty$, whereas both density curves are finite at every $\kappa>1$ by \eqref{upper}.

\subsection{Identical endpoint data and different critical behavior}
We can now prove the assertion about Figure~\ref{fig:pair}.

\begin{prop}[The same five costs with and without a Riesz basis]\label{samefive}
Let $\Delta$ be any triangle of area one. Put $S_h=[0,1/2)\cup[1/2+h,1+h)$ and $E=S_{1/4}\times S_{1/5}$. Then $|E|=1$ and
\[
 \mathcal I(E)=\mathcal I(\Delta)=(3/2,3/2,3/2,3/2,3/2).
\]
Yet $\Dc_E(9)=\Dc^{\un}_E(9)=1$, whereas $\Dc_\Delta(\kappa)>1$ for every finite $\kappa\ge1$.
\end{prop}

\begin{proof}
For $0<h<1/2$, $U_{S_h}=(-1-h,1+h)$. Hence $U_E=U_H$ for the enclosing rectangle $H=[0,5/4]\times[0,6/5]$. A rectangle tiles by a lattice, so every normalized cost of $H$ is one. The common absolute costs are therefore $|H|=3/2$. For the triangle, $(\Delta-\Delta)/2$ is a lattice-tiling hexagon of area $3/2$ with the same open difference set as $\Delta$. The explicit lattice and area computation are given in the proof of Theorem~\ref{planarrange}. This gives the same five values.

Each factor of $E$ has an equal-weight exponential Riesz basis with ratio three by the two-coset construction of Part II. Their tensor product has ratio nine. For the triangle, nonexistence of an exponential Riesz basis follows independently from Wan \cite[Theorem~1.1(ii)]{Wan} and Ortega-Cerd\`a \cite[Theorem~7.1]{OC}. Positive weights cannot change existence, since testing the Riesz inequalities on single coefficients bounds the weights above and away from zero. The critical-density criterion of Part I proves the claim.
\end{proof}

\noindent Thus for every $\rho>0$ the two spectra are already distinguished at a single Gram volume,
\[
 \W_{E}(\rho,1,9)=1,\qquad \W_{\Delta}(\rho,1,9)<1.
\]
The argument uses nine as a sufficient ratio. The conclusion concerns a pair with one nonconvex member.

\section{Strict inequalities and the role of weights}\label{sec:strict}
The previous example made all five numbers equal. We now separate the costs by varying the restrictions on the sampling and packing configurations.

\subsection{Two intervals revisited}\label{sec:twolattice}
We return to the two equal intervals of Section~\ref{sec:packbands} and compute their lattice packing cost. For $E=2S_h$ a packing lattice of step $a$ occupies the fraction $2/a$. A step below one is impossible.

For lattice step $a\ge1$ the positive multiples of $a$ must avoid $(t-1,t+1)$. Equivalently $ka\le t-1$ and $(k+1)a\ge t+1$ for some integer $k\ge0$. Thus $2k\le t-1$ and the least possible $a$ equals $(t+1)/\lfloor(t+1)/2\rfloor$. Divide by the occupied length two.

Consequently
\begin{equation}\label{latticebands}
 \latt(S_h)=\frac{t+1}{2\lfloor(t+1)/2\rfloor},
 \qquad t=1+2h=m+\theta .
\end{equation}
For odd $m$ this is $\ri(S_h)$ and for even $m$ it is strictly larger. When $m=1$ the open difference set of the two bands is that of their interval hull. All five costs then equal $1+h$ by Theorem~\ref{five}. For $m\ge2$ and $\theta>0$ we have $\fbnd\le \tp<\ri^{\wt}=\ri^{\un}$. In particular,
\[
 h=3/4,\qquad \fbnd\le \tp=9/8<\ri^{\wt}=\ri^{\un}=7/6<\latt=7/4 .
\]
Even at the alignment $h=1/2$, the first four costs equal one while $\latt=3/2$.

\subsection{A prime family of interval unions}
On two equal bands, weights make no difference at isometry. The next construction forces the number of sites required by equal weights to be arbitrarily large while three sites per unit length suffice with positive weights.

\begin{thm}[Separation of the five costs]\label{prime}
For every prime $p\ge5$ there exists a finite union $\Omega_p$ of bounded open intervals, of length one, such that
\begin{align}
 2\le \fbnd(\Omega_p)&\le 1+\sec(\pi/p)<\tp(\Omega_p)=2+\frac{2(p-1)}{(p-1)^2+2}<3,\label{primeFT}\\
 \ri^{\wt}(\Omega_p)&=3,\qquad \ri^{\un}(\Omega_p)=\Dc^{\un}_{\Omega_p}(1+)=\latt(\Omega_p)=p.\label{primeR}
\end{align}
In particular
\[
 \fbnd<\tp<\ri^{\wt}<\ri^{\un}=\latt.
\]
\end{thm}
\begin{proof}

The construction prescribes the differences between points with the same fractional coordinate and fills all short nonintegral differences. These two properties force a finite moment problem on the circle.

\emph{The spectrum.}
Put $L_\ell=1+p\ell$ for $0\le\ell<p$. We construct an open set $S=\Omega_p$ of length one such that
\begin{equation}\label{primeconditions}
 (-p,p)\setminus\Z\subset S-S,\qquad
 (S-S)\cap\Z=\{0\}\cup\{\pm L_\ell:0\le\ell<p\}.
\end{equation}
Enumerate $\{\pm1,\ldots,\pm p\}$ as $n_1,\ldots,n_{2p}$. Set $A=(0,1/2)$, $t_j=5^{-j-1}$ and
\[
 I_j=(1/2+t_j,1/2+2t_j),\qquad
 J_j=(1/2+2t_j,1/2+4t_j).
\]
These intervals lie disjointly in $(1/2,1)$. Put $b=1/2-3\sum_jt_j>0$ and $K_\ell=(\ell b/p,(\ell+1)b/p)$. Take
\[
 S=A\ \sqcup\ \bigsqcup_{j=1}^{2p}\big(I_j\sqcup(n_j+J_j)\big)
       \ \sqcup\ \bigsqcup_{\ell=0}^{p-1}(L_\ell+K_\ell).
\]
It has the stated length. Modulo one the only overlaps come from $K_\ell\subset A$, giving the integer differences. The sets
\[
 (n_j+J_j)-I_j=n_j+(0,3t_j),\qquad
 (n_j+J_j)-A=n_j+(2t_j,1/2+4t_j)
\]
cover more than half a unit to the right of each $n_j$. Reflection and $A-A$ complete \eqref{primeconditions}.

\emph{The Fourier bound.}
Since $(-2,2)\subset S-S$, the tests obtained by autocorrelating smooth approximations to the indicator of an interval of length two give $\fbnd(S)\ge2$.
Write $k_0=(p-1)/2$ and $c_p=\cos(\pi/p)$. The periodic sequence
\[
 a_n=\frac{c_p+\cos(2\pi k_0 n/p)}{1+c_p}
\]
is nonnegative, has $a_0=1$, and vanishes for $n\equiv\pm1\pmod p$. Every allowed nonzero integer difference in \eqref{primeconditions} has one of these residues. Thus every Fourier test $P$ satisfies, by Poisson summation,
\begin{align*}
 P(0)&\ge\sum_{n\in\Z}a_nP(n)\\
 &=\frac1{1+c_p}\sum_{j\in\Z}\left[
 c_p\ft P(j)+\tfrac12\ft P(j+k_0/p)+\tfrac12\ft P(j-k_0/p)\right]
 \ge\frac{c_p}{1+c_p}\ft P(0).
\end{align*}
This proves the upper bound on $\fbnd$ in \eqref{primeFT} for the full class of test functions.

\emph{Two samplers.}
For full cosets $\Z+s_i$ of masses $w_i$ per site, Fourier series on $(0,1)$ give the sample energy
\[
 \int_0^1\sum_i w_i\left|\sum_{j\in\Z}f(x+j)\ee^{-2\pi\ii s_i j}\right|^2\dd x .
\]
Hence Parseval holds if the weights sum to one and $\sum_i w_i z_i^{L_\ell}=0$ for all $\ell$, where $z_i=\ee^{-2\pi\ii s_i}$. Take offsets $0,\pm k_0/p$ with masses $(2c_p,1,1)/(2+2c_p)$, or take all $p$ offsets $i/p$, $0\le i<p$, with mass $1/p$. In each case only the first moment has to vanish. The resulting densities are three and $p$.

\emph{Rigidity at density below $p$.}
Let $\sigma$ be any discrete Parseval measure on $S$ with distinct-site lower density below $p$. The form
$B(f,g)=\int\ft f\,\overline{\ft g}\dd\sigma$ is bounded on $L^2(0,p)$ by partition into finitely many translates of $A$. Write $\tau_j u(x)=u(x-j)$ for cell translation. We claim that, for $u,v\in L^2(0,1)$,
\begin{equation}\label{scalarblocks}
 B(\tau_j u,\tau_k v)=m_{j-k}\ip uv,\qquad 0\le j,k<p,\qquad m_0=1 .
\end{equation}
When $u,v$ have compact supports in disjoint open subintervals, every relevant displacement is nonintegral in $(-p,p)$. By openness and \eqref{primeconditions}, each pair of points has neighborhoods which a single translation places in $S$. Partition the supports finely enough for each product of pieces to lie in one such rectangle, using a finite cover and its Lebesgue number. Simultaneous translation leaves $B$ invariant, so polarization gives zero on each pair of pieces. By density the block operator commutes with all interval projections. Applying it to the constant one identifies it on step functions as multiplication by a function. Its integrals over intervals depend only on length by translation invariance, so the multiplier is constant. Common translation also gives the dependence on $j-k$, and testing inside $A$ fixes $m_0$.

If $(m_{j-k})$ were invertible, \eqref{scalarblocks} would give a frame on $(0,p)$, forcing density at least $p$ by Lemma~\ref{leak} and dilation. A nonzero null vector therefore gives cell values $c_j u$ of zero sampled norm for every $u$. Choosing $\ft u(\lambda)\ne0$ at each proposed site yields
$\sum_{j=0}^{p-1}c_j\ee^{-2\pi\ii j\lambda}=0$.
The sites lie in $r\le p-1$ distinct cosets $\Z+s_i$. Let $Q_i$ be the contribution of the $i$th coset on $(0,1)$. Then
\[
 \sum_{i=1}^r z_i^j Q_i(u)=m_j\norm u^2,\qquad 0\le j<r .
\]
Vandermonde inversion gives $Q_i(u)=w_i\norm u^2$ with $w_i>0$. Testing the individual modes $e_{n+s_i}$ fills every coset with constant mass $w_i$.

\emph{The arithmetic of the weights.}
Testing a function on $K_\ell$ against its translate by $L_\ell$ now forces
$\sum_i w_i z_i(z_i^p)^\ell=0$ for $0\le\ell<p$. Group by equal $z_i^p$. A second Vandermonde inversion gives $\sum w_i z_i=0$ in each group. After rotation the phases within a group are distinct $p$th roots of unity. An odd regular polygon has no antipodal pair, so positive cancellation needs at least three terms. This proves the weighted lower bound.

For a common mass per occurrence the aggregate masses are rationally proportional. A nonzero polynomial with rational coefficients of degree at most $p-1$ vanishing at a primitive $p$th root must be a multiple of $1+x+\cdots+x^{p-1}$, by Eisenstein after translation. All $p$ terms must occur. This contradicts $r<p$. A list of occurrence density below $p$ would also have distinct-site density below $p$, so $\Dm(1)\ge p$. The two constructions and \eqref{rightlim} now give the sampling costs in \eqref{primeR}.

\lead{The two packing costs.}
Put $q=(p-1)/2$, $N=(p-1)q+1$ and $P=p(p-1)+2$. We show that $\tp=P/N$ and $\latt=p$. Since $S$ is open, $U_S=S-S$.

Packing centers must avoid $U_{\Omega_p}$ in their nonzero differences. The lattice $p\Z$ works. A smaller positive step would have to be an integer $a<p$. Choose $1\le b\le p-1$ with $ab\equiv1\pmod p$. Then $ab$ is a forbidden difference by \eqref{primeconditions}. This proves the lattice formula.

\lead{An upper bound on center density.}
Every gap between successive centers is at least two, and any nonintegral gap is at least $p$. We show that any $N$ successive gaps span at least $P$. First suppose they are all integers. For $0\le k\le p-1$, each block of $kq+1$ gaps spans at least $kp+2$. The case $k=0$ is the minimum spacing. By induction the first $(k-1)q+1$ gaps span at least $(k-1)p+2$ and the remaining $q$ contribute at least $2q=p-1$. The sum is at least $kp+1$. Equality is forbidden, and integrality proves the induction step. Take $k=p-1$.

If one gap is nonintegral, it contributes at least $p$. Of the remaining $N-1$ gaps, at least $q+1$ consecutive ones lie on the same side of it, since $(N-1)/2=q^2\ge q+1$. They cannot all equal two, as their sum would be $p+1$. Thus one further gap is at least three. The full span is at least $p+2(N-1)+1=P$. Grouping consecutive gaps in blocks of $N$ bounds the upper density by $N/P$.

\lead{A periodic packing attaining the bound.}
Set $x_i=\lfloor iP/N\rfloor$ for $i\in\Z$. Then $x_{i+N}=x_i+P$. For $0\le k\le p-1$ we have
\[
 kq\,P/N=kp-k/N,\qquad (kq+1)P/N=kp+2+(p-1-k)/N .
\]
A difference of indices $j$ gives a spacing between $\lfloor jP/N\rfloor$ and $\lceil jP/N\rceil$. Thus at most $kq$ steps span at most $kp$, while at least $kq+1$ steps span at least $kp+2$. All differences are integral and none equals $kp+1$. This proves attainment.

Finally $\cos(\pi/p)>1-5/p^2>p/(p+2)$ for $p\ge5$. Hence
$1+\sec(\pi/p)<2+2/p<P/N<3$. This completes the chain of strict inequalities.
\end{proof}

\noindent For $p=5$ an optimal packing has nine centers per period of length $22$, at residues
\[
 0,2,4,7,9,12,14,17,19.
\]

Along the family $\fbnd=2+O(p^{-2})$, $\tp=2+2/p+O(p^{-2})$ and $\ri^{\wt}=3$, while $\ri^{\un}=\latt\to\infty$.

In particular there is no finite universal $M$ and tolerance function $\theta(\kappa)\ge1$ tending to one as $\kappa\downarrow1$ for which $\Du(\theta(\kappa))\le M\D(\kappa)$ near one for all $S$. Fix $p>3M$ and take the lower limit in this inequality.

\subsection{Failure of both comparisons without convexity}\label{sec:nonconvex}
For bounded finite unions of boxes, $\tp=1$ still means translational tiling. To see attainment, for each $j$ take a packing and a large cube in which the uncovered proportion is less than $j^{-d-2}$. Averaging over subcubes gives a cube of side $j$ with uncovered volume tending to zero. Move its center to zero. The uniformly separated centers have a locally convergent subsequence. On compact sets the covering sums converge in $L^1$ by boundedness of the tile and continuity of translations. The limit tiles almost everywhere.

Zhang \cite[Corollaries~3.5 and~4.5]{Zhang} constructs planar unions of unit squares giving both a nonspectral tile $S_-$ and a spectral nontile $S_+$. By \eqref{corner} and \eqref{fork},
\[
 \fbnd(S_-)=\tp(S_-)=1<\ri^{\wt}(S_-),\qquad
 \fbnd(S_+)=\ri^{\wt}(S_+)=\ri^{\un}(S_+)=1<\tp(S_+).
\]
Both strict orders persist with all five costs strictly above one. In every square replace the horizontal unit interval by
$[0,(1-\epsilon)/2]\cup[(1+\epsilon)/2,1]$, where $0<\epsilon<1/3$. The open difference set of the two pieces is still $(-1,1)$, hence $U_S$ is unchanged for the whole union. Theorem~\ref{five} therefore multiplies all five quantities by $(1-\epsilon)^{-1}$. In one family $\tp$ tends to one while $\ri^{\wt}$ stays bounded away from one. In the other family the roles are reversed. Consequently no uniform modulus of control in either direction can hold for this class of sets.

\section{Convexity, symmetry and affine extrema}\label{sec:convex}
A convex body has no internal gaps. In particular its open difference set is the interior of its difference body. The absolute costs in Theorem~\ref{five} see this body, whereas their normalizations also see the volume of the original set.

\subsection{Central symmetrization}\label{sec:symmetrize}
Let $C_K=(K-K)/2$ and let $A$ denote any of the five costs. Then
\begin{equation}\label{affinefactor}
 A(K)=\frac{|C_K|}{|K|}A(C_K).
\end{equation}

Kolountzakis \cite{Ksym} proved that a spectral convex body must be centrally symmetric. Formula~\eqref{affinefactor} gives a quantitative obstruction at isometry. Among convex bodies with fixed difference body the centrally symmetric representative minimizes all five quantities, uniquely up to translation, by the equality case of Brunn--Minkowski. The common Parseval measures in Theorem~\ref{five} concern isometry. In fact, \eqref{upper} and the density lower bound imply $\Dc_K(\kappa)\to|K|$ as $\kappa\to\infty$. Thus equality of the two absolute weighted curves for $K$ and $C_K$ would force $K$ to be centrally symmetric up to translation.

There is a class of convex bodies on which the five costs agree even at positive redundancy. If $C_K$ tiles by a lattice, \eqref{symm} gives
\[
 \fbnd(K)=\ri^{\wt}(K)=\ri^{\un}(K)=\tp(K)=\latt(K)=\frac{|C_K|}{|K|}.
\]

The two factors in \eqref{affinefactor} distinguish the cost of the volume change under symmetrization from the cost already present on a centrally symmetric body. The next family varies only the former.

\subsection{The planar range}
\begin{thm}\label{planarrange}
For a planar convex body $K$,
\begin{equation}\label{planarinterval}
 1\le \fbnd(K)\le \ri^{\wt}(K)\le \ri^{\un}(K)\le \tp(K)=\latt(K)\le 3/2 .
\end{equation}
Each invariant takes every value in $[1,3/2]$ and equals $3/2$ precisely for triangles.
\end{thm}
\begin{proof}
The planar translative packing theorem gives $\tp=\latt$ \cite{FT}. F\'ary's theorem \cite{Fary} gives $\Delta_{\rm lat}\ge2/3$ with equality only for triangles. Apply \eqref{fork}.
By affine invariance it suffices to consider $\Delta=\operatorname{conv}\{(0,0),(1,0),(0,1)\}$. For $0\le s\le1$ let
\[
 K_s=a\Delta+b(-\Delta),\qquad a=(1+s)/2,\qquad b=(1-s)/2.
\]
All these bodies have difference body $\Delta-\Delta=2K_0$. The hexagon $K_0$ is given by $|x|,|y|,|x+y|\le1/2$. It tiles by the lattice generated by $(1,-1/2)$ and $(1/2,1/2)$. Indeed the doubled coordinates of a lattice vector are integers congruent modulo three. In the interior of $2K_0$ they would lie in $\{-1,0,1\}$ and hence agree, with the sum constraint forcing both to vanish. The lattice determinant equals the hexagon area $3/4$, proving tiling.

The set $K_s=[-b,a]^2\cap\{-b\le x+y\le a\}$ has area $1-(a^2+b^2)/2=(3-s^2)/4$. By \eqref{symm} all five absolute costs are constant. All five relative costs at $K_0$ equal one, so
\begin{equation}\label{interpolation}
 \fbnd(K_s)=\ri^{\wt}(K_s)=\ri^{\un}(K_s)=\tp(K_s)=\latt(K_s)=\frac3{3-s^2}.
\end{equation}
Taking $s=1$ gives the maximum, and varying $s$ fills the interval.
\end{proof}

\begin{figure}[htbp]
\centering
\begin{tikzpicture}[x=1cm,y=1cm]
\foreach \s/\tx/\lab/\val in {0/0/0/1,0.5/4.45/{1/2}/{12/11},1/8.9/1/{3/2}}{
 \pgfmathsetmacro{\aa}{(1+\s)/2}
 \pgfmathsetmacro{\bb}{(1-\s)/2}
 \begin{scope}[shift={(\tx,0)}]
 \begin{scope}[scale=1.85]
 \draw[ink!45,densely dashed,thin] (-.5,-.5) rectangle (.5,.5);
 \begin{scope}[shift={({-\s/2},{-\s/2})}]
 \filldraw[fill=pine!12,draw=pine,line width=.85pt,line join=round]
    (-\bb,0)--(0,-\bb)--(\aa,-\bb)--(\aa,0)--(0,\aa)--(-\bb,\aa)--cycle;
 \end{scope}
 \end{scope}
 \node[ink] at (0,-1.31) {\small $s=\lab\qquad \ri=\val$};
 \end{scope}
}
\end{tikzpicture}
\caption{A fixed difference body along the family $K_s$. The sets are translated to fit the same unit square. The absolute sampling density remains $3/4$ while the area decreases from $3/4$ to $1/2$.}
\label{fig:affine}
\end{figure}
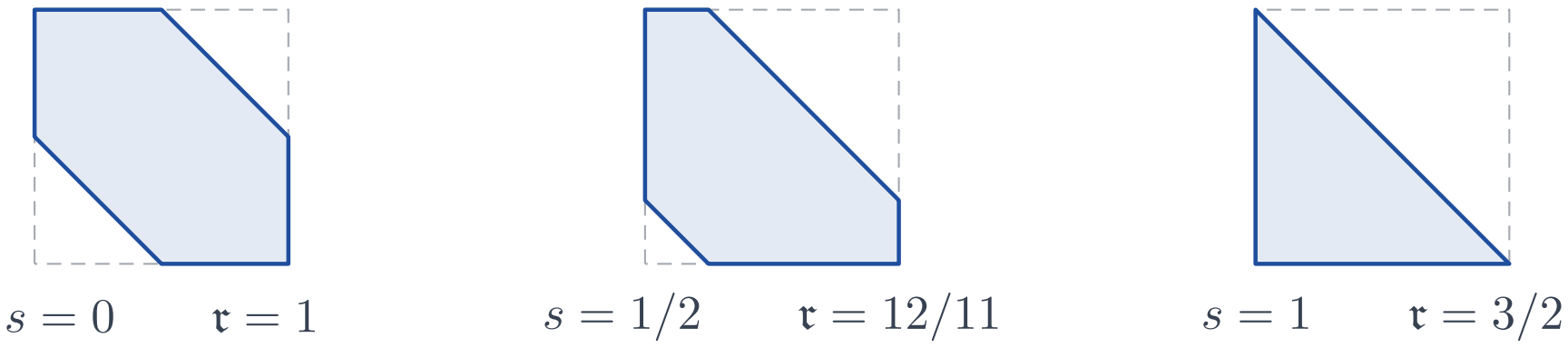

\subsection{A strict inequality under convexity}\label{sec:ballstrict}
On the three-dimensional ball $B$ one has
\begin{equation}\label{ballsep}
 \fbnd(B)<1.285131,\qquad \ri^{\un}(B)\ge1.28580,
 \qquad \fbnd(B)<\ri(B).
\end{equation}
The first two bounds have been verified by computer-assisted certificates, using a dual Fourier measure for the first and a three-point obstruction for the second. The additional constraint has a simple origin. Write $u_x=|B|^{-1/2}e_x$ on $B$. A finite Bessel family $(u_x)_{x\in X}$ of bound $b$ satisfies, for any distinct $y,z\in X$ and $v=(y+z)/2$,
\[
 \sum_{x\in X\setminus\{y,z\}}|\ip{u_x}{u_v}|^2
 \le b-2|\ip{u_y}{u_v}|^2 .
\]
The two selected sites consume part of the Bessel bound at their midpoint and restrict the positions of all remaining sites. The two numerical bounds give $\fbnd(B)<\ri^{\un}(B)$, and the equality case of \eqref{varineq} gives the strict weighted inequality. The numerical lower bound $1.28580$ here applies to equal weights. Theorem~\ref{prime} gives a purely analytic separation without convexity.

For $V=|B|$ this means $\LP_{\full}(B,1)=V \ri(B)>V \fbnd(B)=\LP_{\Fou}(B,1)$. The strict gap survives the optimization over positive weights.

\section{A quantitative Fuglede problem}\label{sec:fuglede}
Two results behind the common minimum of our five costs use the same idea. A bounded spectral set weakly tiles its complement \cite[Theorem~1.5]{LM}. This means that its translates cover the complement exactly once when averaged against a positive measure. Equality of the Delsarte constant with the volume of the body leads to the same weak tiling \cite[proof of Theorem~6.4]{KLM}. For a convex body, such a weak tiling implies the existence of a tiling by translations \cite[Theorem~1.4]{KLMweak}. We ask what remains of this connection at positive redundancy.

\subsection{Zero redundancy and its stability}
For a convex body $K$ we have
\begin{equation}\label{commontilers}
 \fbnd=1\iff \ri^{\wt}=1\iff \ri^{\un}=1\iff \tp=1\iff \latt=1
 \iff K\text{ tiles by translations}.
\end{equation}
Indeed $\ri^{\wt}=1$ means spectrality by \eqref{corner}. The convex Fuglede theorem \cite{LM} gives a translational tile, and such a tile admits a lattice tiling by the Venkov--McMullen theorem \cite{McMullen,Venkov}. The Fourier implication $\fbnd=1$ uses the Delsarte equality theorem of Kolountzakis, Lev and Matolcsi \cite[Theorem 6.4]{KLM}. The remaining implications follow from \eqref{fork}.

The Fourier step requires identifying $\fbnd(K)$ with the Delsarte constant of $\operatorname{int}(K-K)$ divided by $|K|$. To compare test classes, first shrink an integrable continuous Delsarte test by a factor $s<1$. Its positive part is supported in $s(K-K)$. Multiply by expanding smooth compactly supported nonnegative positive definite cutoffs tending to one, then convolve with a nonnegative positive definite smooth approximate identity supported in a sufficiently small ball. Both kernels may be made from autocorrelations of nonnegative bumps. These operations preserve Fourier positivity and the required exterior sign. The integral and the value at zero converge to their initial values as the regularizations are removed and $s\uparrow1$. The lower bound one also follows from the autocorrelation of $\one_K$.

\newpage
\begin{prop}[Stability of the minimum]\label{tilestability}
For a sequence of convex bodies $K_j$ in a fixed dimension $d$, the following three conditions are equivalent.
\begin{enumerate}
 \item $\latt(K_j)\to1$.
 \item $\fbnd(K_j)\to1$.
 \item There are convex translational tiles $T_j$, points $x_j\in\operatorname{int}T_j$ and numbers $\delta_j\to0$ in $[0,1)$ such that
 \[
 (1-\delta_j)(T_j-x_j)\subset K_j-x_j
 \subset(1+\delta_j)(T_j-x_j).
 \]
\end{enumerate}
\end{prop}
\begin{proof}
All five absolute costs are monotone under inclusion by restriction of frames, the sign constraint on Fourier tests and the exclusion condition on packing centers. They are homogeneous of degree $d$. Hence all five normalized invariants are continuous under Hausdorff convergence to a convex body with interior, by squeezing between small dilates about an interior point. The inclusions in (3) give $\latt(K_j)\le((1+\delta_j)/(1-\delta_j))^d$, and (1) implies (2) by \eqref{fork}.

For the converse normalize a largest-volume inscribed simplex of each $K_j$ to the same fixed simplex. Every barycentric coordinate of every point of the normalized body has modulus at most one, as is seen by replacing a vertex of the simplex by that point. Thus the bodies lie in a fixed compact set and contain a common ball. Every subsequence has a Hausdorff convergent subsequence by compactness of the support functions. Under (2) every limit is a tile by \eqref{commontilers}. On such a subsequence the limit tile gives the claimed inclusions with errors tending to zero, and pulling back by the affine maps preserves them. Consequently the infimal error tends to zero on the original sequence. Choose errors within $1/j$ of the infima. A sufficiently large box about an interior point gives some admissible error below one for each individual body.
\end{proof}
By \eqref{fork} the same criterion holds for convergence of any one of the five invariants to one. It gives no rate for the approximation by tiles. In particular the full weighted curve converges uniformly to one after normalization, since
$\sup_{\kappa\ge1}(\Dc_K(\kappa)/|K|-1)=\ri(K)-1$.

\subsection{Comparison of the two excesses}\label{sec:twoexcess}
For a convex body $K$, $\ri(K)-1$ counts the extra samples per degree of freedom needed for exact norm preservation. The excess $\tp(K)-1$ measures the unused volume per unit of packed volume in an optimal translative packing.

Equation~\eqref{commontilers} identifies their zero sets. Proposition~\ref{tilestability} gives more. For any two costs $A,B$ among the five and fixed dimension $d$,
\[
 \sup\{B(K)-1: K\subset\R^d\text{ a convex body},\ A(K)\le1+t\}
 \longrightarrow0\quad(t\downarrow0).
\]
In particular, near-perfect translative packing forces near-isometric sampling at small redundancy, and conversely. The rate is unknown to us.

\newpage
In the plane $\ri\le \ri^{\un}\le \tp=\latt$. In any fixed dimension, away from the common minimum the ratio of the two excesses is bounded above and below by compactness. Central symmetrization reduces the remaining comparison to centrally symmetric bodies. Indeed, setting $a=|C_K|/|K|\ge1$, we have for $A=\ri,\tp$
\[
 A(K)-1=(a-1)+a\big(A(C_K)-1\big).
\]
This preserves either ordering and any two-sided estimate with $c_d\le1\le C_d$. There is a related question about weights. Does $\ri=\ri^{\un}$ hold for convex bodies? By \eqref{varineq}, a counterexample requires $\fbnd<\ri<\ri^{\un}\le \latt$.

For the two equal intervals of Part~II the sharp constants in the comparison of the excesses are one and two, by \eqref{packingbands}. In that family their ratio even determines the optimal basis ratio off alignment. For convex bodies we arrive at the following question.

\begin{question}[Quantitative Fuglede problem]\label{q:fuglede}
Does $\ri(K)=\tp(K)$ hold for convex bodies at positive redundancy? If equality fails, is either ordering universal? Do constants $0<c_d\le C_d<\infty$ exist such that
\[
 c_d(\tp(K)-1)\le \ri(K)-1\le C_d(\tp(K)-1)?
\]
What are the sharp moduli of comparison near one?
\end{question}

\subsection{Comparisons among the five costs}\label{sec:comparison}
On convex bodies in fixed dimension all five costs have the same minimizing sequences. They can differ elsewhere. For the three-dimensional ball $B$, \eqref{ballsep} and the Kepler theorem \cite{Hales} give
\[
 \fbnd(B)<\ri^{\wt}(B),\qquad
 \fbnd(B)<1.285131<\sqrt{18}/\pi=\tp(B)=\latt(B).
\]

Without convexity $S_-$ and $S_+$ separate sampling from packing even at the minimum. The two sampling costs still attain one on exactly the spectral sets, by \eqref{corner} and Theorem~\ref{five}. Theorem~\ref{prime} rules out a uniform linear bound,
\[
 \frac{\ri^{\un}(\Omega_p)-1}{\ri^{\wt}(\Omega_p)-1}=\frac{p-1}{2}\longrightarrow\infty .
\]
Here $\ri^{\wt}$ stays at three. One limit question in Table~\ref{tab:control} remains. For finite unions of boxes in fixed dimension, does $\ri^{\wt}\to1$ imply $\ri^{\un}\to1$?

\clearpage
\begingroup
\captionsetup{hypcap=false}
\newcommand{\rw}{\ri^{\wt}}
\newcommand{\ru}{\ri^{\un}}
\newcommand{\comparisonhead}[1]{\multicolumn{4}{@{}l}{\color{sea}\bfseries #1}\\[1pt]}
\newcommand{\examplehead}[1]{\multicolumn{7}{@{}l}{\color{sea}\bfseries #1}\\[1pt]}
\newcommand{\unsettled}{\textcolor{ochre}{\textbf{?}}}
\newcommand{\otherall}{all four}
\pdfbookmark[2]{Comparison tables}{comparison-tables}
\noindent{\large\bfseries The five affine invariants at a glance}\par\smallskip
\noindent
$\fbnd$ is the Fourier bound, $\rw$ and $\ru$ are the weighted and equal-weight isometric costs, and $\tp$ and $\latt$ are the translative and lattice packing costs. Theorem~\ref{five} gives
\[
 1\le\fbnd\le\rw\le\ru\le\latt,\qquad
 1\le\fbnd\le\tp\le\latt,\qquad
 \fbnd=\rw\ \Longrightarrow\ \rw=\ru.
\]

\captionof{table}{\textbf{Three levels of control.} Fix $A$ in the first column and read across to find the other costs $B$ it controls. We ask which implications hold in every fixed dimension, with $C_d$ independent of the set. A question mark indicates a comparison left open here.}\label{tab:control}
\smallskip
\noindent\begin{minipage}{\linewidth}
\small\renewcommand{\arraystretch}{1.14}
\setlength{\tabcolsep}{4pt}
\begin{tabular*}{\linewidth}{@{\extracolsep{\fill}}lccc@{}}
\toprule
Given $A$ & $A=1\Rightarrow B=1$ & $A\to1\Rightarrow B\to1$ & $B-1\le C_d(A-1)$ \\
\midrule
\comparisonhead{Convex bodies}
Any $A$, fixed $d$ & \otherall & \otherall & every $B\le A$ in \eqref{fork}\\
$\tp$ in the plane & \otherall & \otherall & \otherall\\
\addlinespace[2pt]
\multicolumn{4}{@{}l}{Planar order\quad $\fbnd\le\rw\le\ru\le\tp=\latt\le3/2$ \quad (Theorem~\ref{planarrange}).}\\
\multicolumn{4}{@{}l}{Open here\quad $\rw=\ru$ \unsettled\qquad $\rw=\tp$ \unsettled\qquad $\rw-1\asymp_d\tp-1$ \unsettled\quad (Section~\ref{sec:twoexcess}).}\\
\midrule
\comparisonhead{Without convexity \normalfont\color{sea}(finite unions of boxes)}
$\fbnd$ & none & none & none\\
$\rw$ & $\fbnd,\ru$ & $\fbnd$, \ $\ru$ \unsettled & $\fbnd$\\
$\ru$ & $\fbnd,\rw$ & $\fbnd,\rw$ & $\fbnd,\rw$\\
$\tp$ & $\fbnd$ & $\fbnd$ & $\fbnd$\\
$\latt$ & \otherall & \otherall & \otherall\\
\bottomrule
\end{tabular*}
\end{minipage}

\smallskip
{\small\noindent For convex bodies see \eqref{commontilers} and Proposition~\ref{tilestability}. In the second block, all omitted implications fail. Table~\ref{tab:examples} gives the counterexamples $S_-$, $S_+$ and $S_{1/2}$ at the minimum. For $\Omega_p$, the ratio $(\ru-1)/(\rw-1)=(p-1)/2$ is unbounded.\par}
\medskip

\captionof{table}{\textbf{Examples and separating inequalities.} Entries are values or bounds. The prime family satisfies $\fbnd<\tp<\rw=3<\ru=\latt=p$. The row for $\Omega_5$ illustrates all three strict inequalities.}\label{tab:examples}
\smallskip
\noindent\begin{minipage}{\linewidth}
\small\renewcommand{\arraystretch}{1.18}
\setlength{\tabcolsep}{3pt}
\begin{tabular*}{\linewidth}{@{\extracolsep{\fill}}lcccccl@{}}
\toprule
Set & $\fbnd$ & $\rw$ & $\ru$ & $\tp$ & $\latt$ & Source\\
\midrule
\examplehead{Convex bodies}
Translational tile & $1$ & $1$ & $1$ & $1$ & $1$ & \eqref{commontilers}\\
Triangle $\Delta$ & $3/2$ & $3/2$ & $3/2$ & $3/2$ & $3/2$ & Thm.~\ref{planarrange}\\
Ball $B\subset\R^3$ & $<1.285131$ & $>\fbnd$ & $\ge1.28580$ & $\sqrt{18}/\pi$ & $\sqrt{18}/\pi$ & \eqref{ballsep}, \cite{Hales}\\
\midrule
\examplehead{Nonconvex sets}
Four rectangles $E$ & $3/2$ & $3/2$ & $3/2$ & $3/2$ & $3/2$ & Prop.~\ref{samefive}\\
Two bands $S_{1/2}$ & $1$ & $1$ & $1$ & $1$ & $3/2$ & \S\ref{sec:twolattice}\\
Two bands $S_{3/4}$ & $\le9/8$ & $7/6$ & $7/6$ & $9/8$ & $7/4$ & \S\ref{sec:twolattice}\\
Prime case $\Omega_5$ & $\le\sqrt5$ & $3$ & $5$ & $22/9$ & $5$ & Thm.~\ref{prime}\\
Nonspectral tile $S_-$ & $1$ & $>1$ & $>1$ & $1$ & $>1$ & \S\ref{sec:nonconvex}\\
Spectral nontile $S_+$ & $1$ & $1$ & $1$ & $>1$ & $>1$ & \S\ref{sec:nonconvex}\\
\bottomrule
\end{tabular*}
\end{minipage}

\smallskip
{\small\noindent The two strict orders between sampling and packing in the last two rows persist with all five costs above one after the strip deletion in Section~\ref{sec:nonconvex}.

\smallskip\noindent
\emph{Critical density.} The two sets in Section~\ref{sec:unequal} agree in all five costs and first reach critical density at ratios three and four. In Figure~\ref{fig:pair} the union of rectangles admits an exponential Riesz basis, whereas the triangle admits none.\par}
\endgroup

\clearpage\phantomsection

\end{document}